\documentclass[12pt,fleqn,reqno]{article}
\usepackage{epsfig,amssymb,latexsym,amsmath,pifont,multicol,mathtools,amsmath,verbatim,amsthm,float,lipsum}
\usepackage{caption} 
\usepackage[utf8]{inputenc}
\usepackage[T1]{fontenc}

\usepackage[varg]{txfonts}
\let\mathbb=\varmathbb

\usepackage[sans]{dsfont}
\let\mathbb=\mathds

\usepackage[left=2.5cm, right=2.5cm, top=2.5cm, bottom=2.5cm]{geometry}

\usepackage[%
cal=euler,
bb=fourier,
scr=zapfc,
]
{mathalfa}

\usepackage[font=small,labelfont=bf]{caption}
\usepackage{subfigure}
\usepackage{graphicx}
\graphicspath{{Figures/}} 
\usepackage{acronym}
\usepackage{latexsym}
\usepackage{paralist}
\usepackage{wasysym}
\usepackage{xspace}
\usepackage{framed}
\usepackage{palatino,pxfonts}
\usepackage{authblk}
\usepackage{enumitem}
\usepackage{microtype}
\usepackage[numbers,sort&compress]{natbib}

\usepackage[dvipsnames,svgnames]{xcolor}
\colorlet{MyBlue}{DodgerBlue!75!Black}
\colorlet{MyGreen}{DarkGreen!95!Black}

\usepackage{hyperref}
\hypersetup{
colorlinks=true,
linktocpage=true,
pdfstartview=FitH,
breaklinks=true,
pdfpagemode=UseNone,
pageanchor=true,
pdfpagemode=UseOutlines,
plainpages=false,
bookmarksnumbered,
bookmarksopen=false,
bookmarksopenlevel=1,
hypertexnames=true,
pdfhighlight=/O,
urlcolor=MyBlue!60!black,linkcolor=MyBlue!70!black,citecolor=DarkGreen!70!black, 
pdftitle={},
pdfauthor={},
pdfsubject={},
pdfkeywords={},
pdfcreator={pdfLaTeX},
pdfproducer={LaTeX with hyperref}
}

\numberwithin{equation}{section}  
\usepackage[sort&compress,capitalize,nameinlink]{cleveref}
\crefname{example}{Ex.}{Exs.}

\crefrangeformat{equation}{\upshape(#3#1#4)\textendash(#5#2#6)}

\ifdefined\AddToHook
  \AddToHook{env/lemma/begin}{\crefalias{theorem}{lemma}}
  \AddToHook{env/corollary/begin}{\crefalias{theorem}{corollary}}
  \AddToHook{env/proposition/begin}{\crefalias{theorem}{proposition}}
  \AddToHook{env/fact/begin}{\crefalias{theorem}{fact}}
  \AddToHook{env/definition/begin}{\crefalias{theorem}{definition}}
\fi
\crefname{fact}{Fact}{Facts}

\usepackage{multirow}

\usepackage{physics}
\usepackage{float}
\newcommand{\eps}{\varepsilon}
\DeclareMathOperator*{\argmin}{argmin}

\DeclareMathOperator{\conv}{Conv}

\DeclareMathOperator{\diag}{diag}

\DeclareMathOperator{\dist}{dist}

\DeclareMathOperator{\dom}{dom}

\DeclareMathOperator{\Id}{Id}

\newcommand{\ce}{\mathtt{e}}

\DeclareMathOperator{\prox}{prox}
\newcommand{\bA}{{\mathbf A}}
\newcommand{\bB}{{\mathbf B}}

\newcommand{\bI}{{\mathbf I}}
\newcommand{\bP}{{\mathbf P}}
\newcommand{\bX}{\mathbf{X}}

\newcommand{\B}{\mathbb{B}}

\newcommand{\bK}{\mathbf{K}}

\newcommand{\bU}{\mathbf{U}}

\renewcommand{\emptyset}{\varnothing}
\newcommand{\eqdef}{\triangleq}

\newcommand{\scrB}{\mathcal{B}}

\newcommand{\scrE}{\mathcal{E}}
\newcommand{\scrF}{\mathcal{F}}
\newcommand{\scrG}{\mathcal{G}}
\newcommand{\scrH}{\mathcal{H}}

\newcommand{\scrL}{\mathcal{L}}

\newcommand{\scrN}{\mathcal{N}}

\newcommand{\scrP}{\mathcal{P}}

\newcommand{\scrS}{\mathcal{S}}

\newcommand{\scrX}{\mathcal{X}}
\newcommand{\scrY}{\mathcal{Y}}

\newcommand{\setE}{\mathsf{E}}

\newcommand{\setX}{\mathsf{X}}
\newcommand{\setY}{\mathsf{Y}}
\newcommand{\setW}{\mathsf{W}}
\renewcommand{\Pr}{\mathbb{P}}
\newcommand{\Ex}{\mathbb{E}}

\newcommand{\Normal}{\mathsf{N}}
\newcommand{\Uniform}{\mathsf{U}}

\newcommand{\Ber}{{\mathtt{Ber}}}

\newcommand{\R}{\mathbb{R}}

\newcommand{\sphere}{\mathbb{S}}

\newcommand{\bC}{{\mathbf{C}}}

\newcommand{\ball}{\mathbb{B}}

\DeclareMathOperator{\Opt}{Opt}							
\DeclareMathOperator{\lip}{lip}								

\DeclareMathOperator{\BiLZOSVRG}{\texttt{BiLZOSVRG}}
\DeclareMathOperator{\BiLZOSPIDER}{\texttt{BiLZOSPIDER}}

\usepackage{algorithm}
\usepackage{algpseudocode}								

\theoremstyle{plain}
\newtheorem{theorem}{Theorem}
\newtheorem{corollary}[theorem]{Corollary}
\newtheorem*{corollary*}{Corollary}
\newtheorem{lemma}[theorem]{Lemma}
\newtheorem{proposition}[theorem]{Proposition}

\theoremstyle{definition}
\newtheorem{definition}[theorem]{Definition}
\newtheorem*{definition*}{Definition}
\newtheorem*{problem*}{Problem}
\newtheorem{assumption}{Assumption}

\theoremstyle{remark}
\newtheorem{remark}{Remark}
\newtheorem*{remark*}{Remark}
\newtheorem*{notation*}{Notational remark}

\numberwithin{theorem}{section}
\numberwithin{remark}{section}
\numberwithin{example}{section}

\DeclarePairedDelimiter\inner{\langle}{\rangle}
\newcommand{\SP}[2]{\left( #1, #2 \right)}

\title{Stochastic variance reduction methods for bilevel learning in inverse problems}
\date{\today}

\author[1]{\small Andrea Ebner}
\author[2]{\small Mathias Staudigl}
\author[3]{\small Quoc Tran-Dinh}
\author[4]{\small Simon Weissmann}

\affil[1]{\footnotesize Interdisciplinary Center for Scientific Computing, University of Heidelberg, Im Neuenheimer Feld 205, 69120
Heidelberg, Germany, \href{mailto:andrea.ebner@uni-heidelberg.de}{andrea.ebner@uni-heidelberg.de}}
\affil[2]{\footnotesize Vienna University of Economics and Business, Department of Business Analytics and Decision Sciences, Welthandelsplatz 1, 1020 Wien, Austria\\
\href{mailto:mathias.staudigl@wu.ac.at}{mathias.staudigl@wu.ac.at}}
\affil[3]{\footnotesize The University of North Carolina at Chapel Hill (UNC), Department of Statistics and Operations Research, 318 Hanes Hall, Chapel Hill, NC 27599-3260, USA\\
\href{mailto:quoctd@email.unc.edu}{quoctd@email.unc.edu}}
\affil[4]{\footnotesize Mannheim University, Department of Mathematics, B6 26, 68159 Mannheim\\
\href{mailto:simon.weissmann@uni-mannheim.de}{simon.weissmann@uni-mannheim.de}}

\begin{document}

\maketitle
\begin{abstract}
    We study the data-driven selection of regularization parameters in
variational methods for inverse problems, formulated as a finite-sum
bilevel optimization problem. The upper-level loss is defined only
implicitly through the reconstruction operator, and is in general
neither smooth nor convex. We propose two variance-reduced
zeroth-order proximal methods, $\BiLZOSVRG$ and $\BiLZOSPIDER$, which use
only function values, each requiring one possibly inexact lower-level
reconstruction, and need neither hypergradients nor differentiability
of the reconstruction operator. Assuming only Lipschitz continuity of
the component losses, we derive explicit parameter choices and
non-asymptotic complexity bounds, first for a smoothed surrogate and
then, after a single proximal postprocessing step, for a composite
Goldstein stationarity measure of the original problem. We show that
these bounds are preserved up to constants under inexact, possibly
biased, lower-level solutions of controlled accuracy, and give
computable stopping criteria for strongly convex lower-level problems.
Numerical experiments on a bilevel ridge problem and on source inversion
for the Laplace equation show that, for a smooth upper-level loss, both
methods reach substantially higher accuracy than tuned zeroth-order
stochastic gradient descent within the same budget of lower-level
solves. For a nonsmooth loss, the SVRG variant retains an advantage,
whereas the recursive variant does not.
\end{abstract}

\section{Introduction}
\label{sec:Intro}
%

In this paper, we are interested in developing an integrated approach coupling variational regularization techniques in inverse problems with data-driven selection of model features which are fundamental to the effective reconstruction of images. To set the scene, we are concerned with inverse problems of the form 
$$
Y=\bK_{w}(X)+\ce,
$$
in which the pair $(X,Y)$ is a random variable taking values in separable Banach spaces $\setX$ and $\setY$, each endowed with Borel $\sigma$-algebras $\scrX$ and $\scrY$, respectively. The elements in $\setX$ represent model parameters and the elements in $\setY$ represent data.  The random pair $(X,Y)$ has joint law $\mu\in\scrP(\setX\times\setY)$. $\bK_{w}:\setX\to\setY$ is the forward operator and $\ce$ is a $\scrY$-valued observational noise term with law $\rho$. The parameter $w\in\setE$ might affect the shape of the forward operator, as is typical in applications of experimental design \cite{Rainforth2024}.  

Given a loss function $L:\setY\times\setY\to\R$ and a regularizer $\varphi_{w}:\setX\to\bar{\R}$, the reconstruction problem for a given realization of an observation $\{Y=y\}$ is given by 
\begin{equation}\label{eq:variational}
h(y,w)\in\argmin_{x\in\setX}\{ L(\bK_{w}(x),y)+\varphi_{w}(x)\}.
\end{equation}
Assuming that the above solution is attainable for almost every realization $y\in\setY$, we obtain in this way the \emph{reconstruction operator} $h_{w}(\bullet)\equiv h(\bullet,w):\setY\to\setX$. The power of this reconstruction operator to recover unobserved model parameters typically depends on the choice of the hyperparameters $w\in\setE$.

Our goal in this paper is to learn an optimal set of parameters $w\in\setE$ jointly with the reconstruction operator $h_{w}$. In the statistical setting of inverse problems \cite{DataInverse}, this means that we are solving the stochastic bilevel optimization problem 
\begin{equation}\label{eq:SO}
\min_{w\in\setE} \Ex_{(X,Y)\sim\mu}[f(h(Y,w),X)]+R(w)\quad \text{s.t. }h(y,w)\text{ solves \eqref{eq:variational} $\mu^{Y}$-a.e.\ $y\in\setY$.}
\end{equation}
An effective solution method for this problem has recently been developed in \cite{Staudigl:2025aa}, adopting a computationally costly Monte Carlo variance reduction strategy. Still within the statistical setting, the recent paper \cite{chada2026multilevel} refined this approach to a multilevel Monte Carlo setting. In many practical settings of inverse problems, the statistical formulation needs to be replaced by its empirical counterpart, and we have to learn the model parameters given a fixed sample of images. We then naturally arrive at a finite-sum formulation of the bilevel learning problem, which reads 
\begin{equation}\label{eq:FSO}
\begin{split}
 & \min_{w\in\setE}\left\{\frac1N\sum_{i=1}^{N}f(h_{i}(w),x_{i})+R(w)\right\}\\
\text{s.t.: } & h_{i}(w)\equiv h(y_{i},w) \in \argmin_{x}\{ L(\bK_{w}(x),y_{i}) +\varphi_{w}(x)\}\quad \forall i=1,\ldots,N.
\end{split}
\end{equation}
In this problem formulation, the data points $(x_{1},y_{1}),\ldots,(x_{N},y_{N})$ are i.i.d.\ copies of the random pair $(X,Y)$. Bilevel learning problems of this type have received some attention recently in mathematical imaging \cite{Holler:2018aa,hintermuller2022dualization,Kunisch:2013aa,Ehrhardt:2021ab,Ehrhardt:2024aa}. However, none of these existing approaches exploits the finite-sum structure explicitly. One of our goals in this paper is to adopt modern variance-reduction techniques, mainly developed within machine learning, to solve the large-$N$ case in a computationally efficient manner. However, a couple of obstacles have to be overcome to make this approach work. First, the bilevel learning problem \eqref{eq:FSO} is generically nonsmooth and nonconvex. Second, if the sample size $N$ is large, evaluating search directions for the \emph{implicitly defined} upper-level problem
$$
\min_{w\in\setE}\Psi(w)\eqdef \frac{1}{N}\sum_{i=1}^{N}f_{i}(w)+R(w),\quad\text{ where }f_{i}(w)\equiv f(h_{i}(w),x_{i}),\ 1\leq i\leq N,
$$
becomes in practice a severe computational bottleneck. Indeed, evaluating the function $f_{i}(w)$ requires first an evaluation of the reconstruction operator $h_{i}(w)$ on the data point $(x_{i},y_{i})$, which requires solving the lower-level variational regularization problem \eqref{eq:variational}. Additionally, the computation of an effective search direction usually requires the construction of a numerical gradient approximation of the mappings $f_{i}$, which requires access to an implicit function theorem. While the literature on bilevel optimization has worked out powerful mathematical tools delivering generalized calculus rules \cite{Bolte:2022aa,BolteMorseMOR2025}, coupling these methods with stochastic algorithms and variance reduction methods is a challenge per se, so we take a different route in this work.

\subsection{Contributions}
\label{sec:contributions}

We consider the composite finite-sum problem \eqref{eq:Psi}, in which each component $f_i$ is defined implicitly through the solution of a lower-level variational problem and is assumed to be Lipschitz continuous, but neither differentiable nor convex. Our algorithms use only function values of the components, i.e., one (possibly inexact) lower-level reconstruction per evaluation. In particular, they require neither hypergradients nor differentiability of the reconstruction operator. Our main contributions are as follows.

\begin{enumerate}[label=(\roman*),leftmargin=2em]
\item \textbf{Variance-reduced zeroth-order proximal methods.} We propose two methods, \allowbreak{}$\BiLZOSVRG$ and $\BiLZOSPIDER$. The second uses a loopless recursive estimator with Bernoulli refresh in the spirit of SPIDER/PAGE. Both estimate gradients of the smoothed objective by central (two-point) finite differences along $m\leq d$ orthonormal random directions. The directions are uniformly distributed on the unit sphere of a general Euclidean space with Riesz map $\bB$, which accounts for discretization-dependent inner products. A proximal step handles the convex regularizer $R$, which may be extended-valued and encode constraints.

\item \textbf{Complexity under Lipschitz continuity only.} We derive explicit parameter choices and total query bounds, counting all snapshot evaluations, for every sample size $N\geq1$. With smoothing radius $\delta$, the bounds are of order $O(d\eps^{-2}+d^{3/2}\delta^{-1}\eps^{-10/3})$ for $\BiLZOSVRG$ and $O(d\eps^{-2}+d^{3/2}\delta^{-1}\eps^{-3})$ for $\BiLZOSPIDER$, provided the batch sizes prescribed by the analysis do not exceed $N$ (see \cref{sec:proofs}). The analysis separates the variance due to data sampling from the variance due to random directions (\cref{lem:incrementvariance}). It shows that the directional variance persists even when the full data set is used, which explains why our snapshots consist of independent index--direction draws rather than full data sweeps.
The dimension factor $d^{3/2}$ relies on the central differences: their second moment is smaller by a factor of order $d$ than the worst case of one-sided differences, by the Poincar\'e inequality on the sphere (\cref{prop:Factsg,rem:centraldifferences}).

\item \textbf{Composite Goldstein stationarity.} A single proximal postprocessing step, whose cost is of the order of one snapshot, turns the guarantees for the smoothed problem into a bound on the expected composite Goldstein residual,
$\Ex\big[\dist\big(0,\partial_\delta F(\widehat W)+\partial R(\widehat W)\big)^2\big]\leq\eps^2$
(\cref{def:compositeGoldstein,cor:Goldsteincomplexity}). This holds for extended-valued $R$, where the Goldstein subdifferential of the full objective is not the appropriate object.

\item \textbf{Inexact lower-level solutions.} We allow the reconstructions, and hence the function values, to be computed only approximately. The accuracy requirement is a moment bound on the reconstruction error, which may be biased and correlated across calls. We show that all complexity bounds are preserved up to constants if the accuracy satisfies $\beta=O(\delta\eps/(C_f\sqrt d))$ for $\BiLZOSVRG$ and $\beta=O(\delta\theta\eps/(C_f\sqrt d))$ for $\BiLZOSPIDER$ (\cref{prop:inexactSVRG,thm:inexactSpider,cor:inexactGoldstein}). The extra factor $\theta$ reflects the accumulation of biased errors between refreshes of the recursive estimator. For strongly convex lower-level problems, we give computable stopping criteria that certify the required accuracy. We also bound the total lower-level work, which grows only by logarithmic factors when the lower-level solver converges linearly.

\item \textbf{Application to bilevel learning.} We illustrate the methods on a bilevel ridge problem and on a PDE-constrained source inversion problem for the Laplace equation, in which one regularization weight per Karhunen--Lo\`eve mode is learned from training data (\cref{sec:numerics}).
\end{enumerate}

Learning regularization parameters from data leads to an optimization
problem that standard methods are not designed for: the objective is
nonsmooth and nonconvex, its gradient is unavailable or unreliable, and
every single function value requires the solution of a variational
problem, which in practice is solved only approximately. Our results
show that this problem can nevertheless be solved with rigorous
finite-time guarantees, using nothing but approximate reconstructions
from a fixed training set. No hypergradients, no differentiability of
the reconstruction operator, and no growing supply of fresh data are
needed. Existing variance-reduced methods for nonsmooth Lipschitz
problems assume exact function values
\cite{chen2023fasterGFM,Chen:2025ZOcomposite,kornowski2021oracle,ZONIPS18}. We remove this assumption and quantify
how accurately the lower-level problems have to be solved, so that
computational effort is spent only where the guarantees require it.
Variance reduction, nonsmooth regularizers and constraints, and
controlled lower-level errors are thus handled within a single
framework, which makes the methods directly applicable to bilevel
learning with nonsmooth reconstruction models. For the SPIDER variant, our bound matches the $d^{3/2}$ and
$\varepsilon^{-3}$ dependence of the closest variance-reduced method
for unconstrained problems with exact function values \cite{chen2023fasterGFM},
although a linear dependence on $d$ is attainable in that simpler
setting \cite{kornowski2024algorithm}. See Table \ref{tab:nonsmooth-comparison} for a detailed comparison between our complexity statements and the state of the art.

\begin{table}[t]
\centering
\small
\setlength{\tabcolsep}{4pt}
\renewcommand{\arraystretch}{1.25}
\begin{tabular}{p{0.30\linewidth}p{0.28\linewidth}p{0.32\linewidth}}
\hline
Method & Stationarity target & Zeroth-order query bound\\
\hline
SGFM~\cite{LinNIPS22} & Goldstein, $R=0$ & $O(d^{3/2}\delta^{-1}\eps^{-4})$\\
GFM+~\cite{chen2023fasterGFM} & Goldstein, $R=0$ & $O(d^{3/2}(1+\delta^{-1})\eps^{-3})$\\
Kornowski--Shamir~\cite{kornowski2024algorithm} & Mean Goldstein norm, $R=0$ & $O(d\delta^{-1}\eps^{-3})$\\
This work: SVRG & RMS composite Goldstein residual & $O(d\eps^{-2}+d^{3/2}\delta^{-1}\eps^{-10/3})$\\
This work: SPIDER & RMS composite Goldstein residual & $O(d\eps^{-2}+d^{3/2}\delta^{-1}\eps^{-3})$\\
\hline
\end{tabular}
\caption{Nonsmooth nonconvex comparisons. The stochastic literature rows use sample-function evaluations and allow a finite sum as a special case. The rates for this work include the postprocessing of Corollary~\ref{cor:Goldsteincomplexity}, with $\eta=\delta$ and $m=d$, and hold in the uncapped regimes explained below. They are upper bounds for different targets, not an assertion that these criteria are equivalent.}
\label{tab:nonsmooth-comparison}
\end{table}

\subsection{Related literature}
\label{sec:related}

\paragraph{Bilevel optimization.}
Bilevel optimization has attracted considerable attention in machine learning, with typical applications in hyperparameter selection and neural architecture search \cite{iDartsICML21}. Many of these models take the form
\begin{equation}\label{eq:B}\tag{BLO}
\min_{w}\; F(h(w),w)\quad\text{s.t.: } h(w)\in\argmin_{z} G(z,w),
\end{equation}
where $F(h,w)=\frac1N\sum_{i=1}^{N}F_{i}(h,w)$ and $G(z,w)=\frac{1}{N}\sum_{i=1}^{N}G_{i}(z,w)$ in the finite-sample case, and $F(h,w)=\Ex[F_{\xi}(h,w)]$, $G(z,w)=\Ex[G_{\zeta}(z,w)]$ in the fully stochastic case. In bilevel optimization, variance reduction is hampered by the difficulty of constructing unbiased hypergradient estimators. The SABA algorithm \cite{SABANIPS22} resolves this for unconstrained problems with smooth upper-level and strongly convex lower-level objectives, using Hessian--vector products. It does not apply to lower-level problems with nonsmooth regularizers. Zeroth-order methods for nondifferentiable, nonconvex hierarchical problems in a federated setting are studied in \cite{qiu2023zeroth}, and \cite{rando2026zoba} proposes a single-loop finite-difference method for the fully stochastic version of \eqref{eq:B}.

\paragraph{Zeroth-order optimization.}
Finite-sum problems arise routinely in machine learning, in particular within the empirical risk minimization framework, and are typically solved by first-order methods. When only function values are available, zeroth-order methods replace gradients by randomized finite-difference estimators, which are unbiased estimators of the gradient of a randomly smoothed surrogate of the objective. Compared with classical derivative-free methods \cite{Larson:2019aa}, randomized smoothing has a low per-iteration cost in high dimensions and admits non-asymptotic complexity guarantees without smoothness assumptions. This line of research goes back to \cite{NY83} and was further developed in \cite{Duchi:2015aa,Nesterov:2017wm}. For convex problems with two-point feedback, optimal complexity bounds were established in \cite{Duchi:2015aa} (up to logarithmic factors in the nonsmooth case) and in \cite{Shamir17} for convex Lipschitz functions. Randomized smoothing has since been used for convex, nonconvex, constrained and stochastic problems \cite{DuciSIOPT12,Ghadimi:2013aa,Balasubramanian:2022aa}; see \cite{SurveyZerothorderSP} for a survey with an emphasis on signal processing and machine learning. For nonsmooth nonconvex Lipschitz functions, $\eps$-stationary points cannot be found in finite time \cite{zhang2020complexity}, and finite-time guarantees are therefore formulated in terms of Goldstein stationarity \cite{Gold77,zhang2020complexity,davis2022gradient}. Zeroth-order methods for this setting were analyzed in \cite{LinNIPS22}, and structured orthogonal directions for nonsmooth problems were studied in \cite{rando2023optimal}.

\paragraph{Zeroth-order variance reduction.}
Variance reduction for nonconvex finite sums is well developed for first-order methods \cite{ReddiNIPS16,SPIDERNIPS18}. Zeroth-order SVRG variants based on two-point random, averaged random and coordinate-wise gradient estimators were proposed in \cite{ZONIPS18} and improved in \cite{ji2019improved}; a zeroth-order variant of SPIDER is already contained in \cite{SPIDERNIPS18}. Composite problems with a nonsmooth convex regularizer are treated in \cite{zhang2026zivr,rando2026structuredsvrg}. All of these works assume that the component functions have Lipschitz continuous gradients, which fails for implicitly defined losses with nonsmooth lower-level problems. Variance reduction for nonsmooth nonconvex Lipschitz components, based on randomized smoothing and Goldstein stationarity, was developed in \cite{chen2023fasterGFM,kornowski2024algorithm} for unconstrained problems and in \cite{Liu:2024ZOconstrained,Chen:2025ZOcomposite} for constrained and composite problems. These works assume exact function values.

\paragraph{Bilevel learning in inverse problems.}
Bilevel learning has become an active research topic in inverse problems and imaging over the last decade \cite{Kunisch:2013aa,Holler:2018aa,hintermuller2022dualization}. A key difficulty is the nonsmoothness of the lower-level variational problem. \cite{Kunisch:2013aa} smooth the lower-level problem and apply semismooth Newton methods, while \cite{Ochs2016} differentiate through the iterations of nonsmooth lower-level solvers. Derivative-free approaches avoid hypergradients altogether: \cite{Ehrhardt:2021ab} use model-based derivative-free optimization with dynamically controlled lower-level accuracy, and \cite{Ehrhardt:2024aa} analyze the effect of inexact lower-level solutions on hypergradients. Discrete-gradient methods were developed for variational imaging models in \cite{Grimm_2017} and extended to nonsmooth nonconvex objectives, with asymptotic convergence guarantees, in \cite{riis2022geometric}. A stochastic derivative-free approach based on randomized smoothing with increasing mini-batches was developed in \cite{Staudigl:2025aa}; the present paper replaces the mini-batch strategy by variance reduction for a fixed finite sample.

\subsection{Organization}
\cref{sec:Opt} introduces the problem class, the smoothing and the gradient estimators. The algorithms are presented in \cref{sec:algorithm} and analyzed in \cref{sec:proofs}. \cref{sec:goldstein} derives the composite Goldstein guarantees and compares them with the literature. \cref{sec:inexact} extends the analysis to inexact lower-level solutions, and \cref{sec:numerics} reports numerical experiments.

\subsection{Preliminaries and notation}
\label{sec:prelims}
%

For a finite-dimensional real vector space $\setE$, we denote by $\setE^{\ast}$ its dual space. The value of a linear function $s\in\setE^{\ast}$ at a point $x\in\setE$ is denoted by $s(x)\eqdef\inner{s,x}$. We endow the spaces $\setE$ and $\setE^{\ast}$ with the Euclidean norm 
$\norm{x}=\inner{\bB x, x}^{1/2}\equiv\SP{x}{x}^{1/2}$ and the dual norm $\norm{s}_{\ast}=\inner{s,\bB^{-1}s}^{1/2}$, where $\bB=\bB^{\ast}$ represents the Riesz isomorphism, i.e., a positive definite linear operator from $\setE$ to $\setE^{\ast}$. All metric notions on $\setE$ refer to the scalar product $\SP{\cdot}{\cdot}=\inner{\bB\cdot,\cdot}$. If $\setE=\R^{d}$, we set $\bB=\Id$, so that $\SP{x}{y}=x^{\top}y=\sum_{i}x_{i}y_{i}$ is the standard scalar product. 
Primal quantities (iterates, directions, gradients) are measured in $\norm{\cdot}$, dual quantities (derivatives, subgradients, gradient estimators) in $\norm{\cdot}_*$, and $\norm{\bB z}_*=\norm{z}$.
\begin{remark}
    For many problems considered in the context of finite-sum nonconvex minimization in finite dimensions, $\setE$ is identified with $\R^{d}$ and the Riesz map $\bB$ is the identity matrix. However, in discretizations of infinite-dimensional problems, the Riesz map often takes the form of a matrix which is a combination of appropriate problem-dependent discretized operators. Accounting for these discretization effects in the scalar product and the induced norm ensures correct scaling of the data.
\end{remark}
For a subset $C\subset\setE$, we define the distance of $x\in\setE$ to $C$ by $\dist(x,C)\eqdef \inf_{z\in C}\norm{x-z}$. The ball with center $x$ and radius $r>0$ is denoted as $\B(x,r)$. The convex hull of a set $X$ is denoted as $\conv(X)$. If $\Omega$ is a topological space, we denote by $\scrB(\Omega)$ the Borel $\sigma$-algebra.  In this paper, we consider functions with different levels of smoothness. We say that a function $h:\setE\to\R$ belongs to the class $\bC^{0,0}(\setE)$ if there exists a constant $\lip_{0}(h)>0$ such that 
\[
|{h(x_{1})-h(x_{2})}|\leq \lip_{0}(h)\norm{x_{1}-x_{2}}, \qquad\forall x_{1},x_{2}\in\setE.
\]
If $h$ belongs to the class $\bC^{1}(\setE)$, then we denote its derivative $Dh(x)\in\setE^{*}$ as the linear functional given by $Dh(x)[v]=\SP{\nabla h(x)}{v}$, i.e., $Dh(x)=\bB\nabla h(x)$. The gradient $\nabla h(x)\in\setE$ is the Riesz representation of the differential operator in the inner product space $\setE$. If $h\in\bC^{1,1}(\setE)$, then there exists a constant $\lip_{1}(h)$ such that 
\[
\norm{\nabla h(x_{1})-\nabla h(x_{2})}\leq \lip_{1}(h)\norm{x_{1}-x_{2}},\qquad \forall x_1,x_2\in\setE.
\]
For $h\in\bC^{1,1}(\setE)$, we have the Lipschitz descent lemma \cite[Lemma 1.2.3]{Nes18}
\begin{equation}\label{eq:descent}
\begin{split}
h(x_{1})+&\SP{\nabla h(x_{1})}{x_{2}-x_{1}}-\frac{\lip_{1}(h)}{2}\norm{x_{2}-x_{1}}^{2}\leq h(x_{2})\\
&\leq h(x_{1})+\SP{\nabla h(x_{1})}{x_{2}-x_{1}}+\frac{\lip_{1}(h)}{2}\norm{x_{2}-x_{1}}^2.
\end{split}\end{equation}
For extended real-valued convex functions $h:\setE\to[-\infty,\infty]$, we define its (effective) domain $\dom(h)=\{y\in\setE \,\vert\, h(y)<\infty\}$. The convex subdifferential is the set-valued mapping $\partial h(y)\eqdef \{v\in\setE^{\ast} \,\vert\, h(\tilde{y})\geq h(y)+\inner{v,\tilde{y}-y}\quad\forall \tilde{y}\in\setE\}$. Elements of the set $\partial h(y)$ are called subgradients, and the inequality defining the set is called the subgradient inequality. A convex function is called \emph{proper} if it has a nonempty domain and never attains the value $-\infty$. 

\begin{definition}
The proximal operator of a closed, convex and proper function $g:\setE\to(-\infty,\infty]$ is defined by  
\begin{equation}\label{eq:proxop}
\prox_{g}(x)\eqdef\argmin_{u\in\setE}\Big\{g(u)+\frac{1}{2}\norm{u-x}^{2} \Big\}.
\end{equation}
\end{definition}
The prox-operator is always 1-Lipschitz \cite{BauCom16} (nonexpansive w.r.t.\ the norm on $\setE$).
We also make use of the Pythagorean identity on the Euclidean space $\setE$ with scalar product $\SP{\cdot}{\cdot}\eqdef\inner{\bB\cdot,\cdot}$:
\begin{equation}\label{eq:Pythagoras}
2\SP{u-y}{x-y} =\Vert u-y \Vert^{2}-\norm{x-u}^{2}+\Vert x-y \Vert^{2}.
\end{equation}


\section{The optimization formulation}
\label{sec:Opt}
%
We denote by $F(w):=\frac{1}{N}\sum_{i=1}^{N}f_{i}(w)$, where each component function $f_{i}:\setE\to\R$ is implicitly defined by 
\[
f_{i}(w):= f(h(y_{i},w),x_{i}),\qquad 1\leq i\leq N.
\]
The generating mapping $(x_{1},x_{2})\mapsto f(x_{1},x_{2})$ is typically a function of tracking type, aiming to align the two inputs $x_{1}$ and $x_{2}$. In terms of this finite-sum representation of the implicitly defined upper-level problem, our aim is to minimize the composite objective function, which is then given by 
\begin{equation}\label{eq:Psi} 
\min_{w\in\setE}\{\Psi(w)\eqdef F(w)+R(w)\}. 
\end{equation}

\begin{assumption}\label{ass:composite}
The function $R:\setE\to(-\infty,+\infty]$ is proper, closed and convex, $w^0\in\dom(R)$, and $\Psi_{\Opt}:=\inf_{w\in\setE}\Psi(w)>-\infty$. 
\end{assumption}
Any closed convex feasibility constraint $w\in\setW$ is incorporated into $R$ through its indicator.

\begin{assumption}  \label{ass:hLip}
The reconstruction operator $h(y, w)$ is single-valued and defined on every point queried by the algorithms and their smoothing neighborhoods. For a given observation $y\in\setY$, the reconstruction operator $h(y,\bullet)$ is $\lip_{0}(h;y)$-Lipschitz continuous w.r.t.\ the hyperparameter $w$. 
\end{assumption}
In Sections~\ref{sec:algorithm}--\ref{sec:goldstein}, we assume that evaluations of the reconstruction operator $h$ are exact; Section~\ref{sec:inexact} replaces this evaluation requirement by a controlled inexact reconstruction oracle. Proximal steps remain exact throughout. 
The global Lipschitz requirement can be replaced by bounds on a region containing all iterates, perturbations and segments used in the analysis, provided such a region is established in advance. The inexact reconstruction extension is analyzed separately in Section~\ref{sec:inexact}.

\begin{assumption}\label{ass:DLip}
The tracking function $f:\setX\times\setX\to\R$ is $\lip_{0}(f;x_{2})$-Lipschitz continuous with respect to the first variable $x_{1}\in\setX$. 
\end{assumption}

The following proposition is an immediate consequence of the assumptions above.
\begin{proposition}\label{prop:f-Lipschitz}
Under Assumption \ref{ass:DLip} and Assumption \ref{ass:hLip}, the implicitly defined function $f_{i}:\setE\to\R$ is $L_i$-Lipschitz, where one may take $L_i=\lip_0(f;x_i)\lip_0(h;y_i)$ and write $\lip_0(f_i)=L_i$.
\end{proposition}

We note that the Lipschitz modulus of the function $f_{i}$ depends on the data sample on which we train our parameters $w$. We do not impose differentiability on the individual example $f_{i}$, as this would be too demanding for relevant classes of reconstruction operators. In particular, our aim is to derive finite-time guarantees for algorithms without making Lipschitz-gradient-type assumptions, as are commonly made in the literature.

\begin{definition}[Generalized gradient]
Let $f:\setE\to\R$ be a locally Lipschitz continuous function. The function 
\[
v\mapsto f'(x;v):= \limsup_{y\to x,\ t\downarrow0}t^{-1}(f(y+tv)-f(y))
\]
is called the Clarke directional derivative of $f$ at $x$. The set 
\[
\partial_{C}f(x):= \{v\in\setE^{*}\vert \inner{v,u}\leq f'(x;u)\quad \forall u\in\setE\}
\]
is the generalized gradient. 
\end{definition}
It is well known that, for a locally Lipschitz function, the Clarke directional derivative $f'(x;\bullet)$ is a sublinear continuous function, and hence $\partial_{C}f(x)$ is a nonempty, convex and compact subset of the dual space $\setE^{*}$ \cite{Clar90}. The generalized derivative is a natural candidate for testing whether a given candidate point $x\in\setE$ is an approximate solution to the optimization problem \eqref{eq:Psi}. This suggests the following definition of an approximate stationary point. 
\begin{definition}
Let $\eps>0$ and let $f$ be locally Lipschitz. A point $x\in\setE$ is $\eps$-stationary if $\dist(0,\partial_C f(x))\leq\eps$, where the distance is measured in $\norm{\cdot}_*$. For the extended-valued composite objective \eqref{eq:Psi}, we use the residual introduced in Section~\ref{sec:goldstein}.
\end{definition}
For nonsmooth nonconvex Lipschitz functions, such points cannot be found by any algorithm with a finite number of local oracle calls \cite{zhang2020complexity}. A natural relaxation is to look for a point that is $\delta$-close to an $\eps$-stationary point, i.e., a point $x$ for which there exists $y\in\ball(x,\delta)$ with $\dist(0,\partial_C f(y))\leq\eps$. However, Kornowski and Shamir \cite{kornowski2021oracle} showed that even this relaxed goal cannot be achieved efficiently in high dimensions when $\delta$ and $\eps$ are below certain absolute constants. These negative results motivate a weaker notion of stationarity, which replaces the subgradients at a single nearby point by convex combinations of subgradients from a whole neighborhood.
\begin{definition}[Goldstein subdifferential and Goldstein stationary point]
Let $f:\setE\to\R$ be a locally Lipschitz function and $\delta>0$ fixed. Using closed balls, the $\delta$-Goldstein subdifferential at $x$ is $\partial_{\delta}f(x)=\conv\left(\bigcup_{y\in\ball(x,\delta)}\partial_{C}f(y)\right)$. Given $\eps>0$, a point $x\in\setE$ is called a $(\delta,\eps)$-Goldstein stationary point if 
$\dist(0,\partial_{\delta}f(x))\leq \eps$. 
\end{definition} 

This stationarity notion can be traced back to the 1977 article \cite{Gold77}. In that work, Goldstein proposed a conceptual algorithm achieving descent by repeatedly moving in minimal-norm subgradient directions. Subsequent contributions by \cite{mahdavi2012effective,curtis2012sequential} turned this idea into implementable algorithms. In the context of derivative-free optimization, it received attention in recent work of \cite{LinNIPS22,LeiPongSIOPT25} and \cite{Staudigl:2025aa}.

\subsection{A smooth surrogate model}
Due to the lack of smoothness of the implicitly defined function, a direct application of gradient-based methods is infeasible in our model setting. Our approach therefore exploits the information conveyed by structured zeroth-order algorithms, coupled with stochastic variance reduction methods. These techniques have gained some popularity in optimization and machine learning and are closely related to the smoothing technique in mathematical programming \cite{Nes05,Nesterov:2017wm}. We associate with the Lipschitz program \eqref{eq:Psi} the smoothed version $F^{\eta}:\setE\to\bar{\R}$ of $F$ and define 
\begin{equation}\label{eq:Psismoothed}
    \Psi^{\eta}(w):= F^{\eta}(w)+R(w).
\end{equation}
The smooth part of this structured nonconvex problem is $F^{\eta}:=\frac{1}{N}\sum_{i=1}^{N}f_{i}^{\eta}$, in which each example $f_{i}$ is replaced by its spherically smoothed counterpart 
\begin{equation}\label{eq:smoothed_fi}
f_{i}^{\eta}(w):=\Ex_{u\sim \Uniform(\ball_{d}(\setE))}[f_{i}(w+\eta u)].
\end{equation}
This function involves the uniform distribution on the unit ball in the Euclidean space $\setE$, $\ball_{d}(\setE):=\{w\in\setE\;\vert\; \norm{w}\leq 1\}$. We set $\Psi^{\eta}_{\Opt}:=\inf_{w}\Psi^{\eta}(w)$. The smoothed gradient has some important structural properties, which we recall in the following proposition (cf.~\cite{LinNIPS22,kornowski2024algorithm}). 
\begin{proposition}\label{prop:Goldstein}
Let $f_i$ be $L_i$-Lipschitz continuous on $\setE$. Then the smoothed function $f_i^\eta$ defined in \eqref{eq:smoothed_fi} belongs to $\bC^{1,1}(\setE)$, with
\[
\nabla f_i^\eta(w)=\Ex\big[\nabla f_i(w+\eta u)\big],\qquad u\sim\Uniform(\ball_d(\setE)),
\]
where $\nabla f_i$ exists almost everywhere by Rademacher's theorem, and $\lip_1(f_i^\eta)\leq cL_i\sqrt d/\eta$ with the constant $c$ of \cref{prop:smoothgradlip}. Moreover,
\[
\bB\nabla f_i^\eta(w)\in\partial_\eta f_i(w)\qquad\text{for all }w\in\setE .
\]
\end{proposition}

\begin{proof}
Differentiability of $f_i^\eta$, the formula for its gradient and the Lipschitz bound are established in \cref{prop:smoothlemma,prop:smoothgradlip} in Appendix~\ref{app:smoothing}. It remains to prove the inclusion. Fix $w\in\setE$ and set
\[
K:=\bigcup_{y\in\ball(w,\eta)}\partial_C f_i(y),\qquad C:=\partial_\eta f_i(w)=\conv(K).
\]

\emph{Step 1: $C$ is nonempty, convex and compact.}
Since $f_i$ is $L_i$-Lipschitz, every $\partial_C f_i(y)$ is nonempty and contained in the dual ball $\{\xi\in\setE^*:\norm{\xi}_*\leq L_i\}$ \cite[Prop.~2.1.2]{Clar90}. Hence $K$ is bounded. To see that $K$ is closed, let $\xi_n\in\partial_C f_i(y_n)$ with $y_n\in\ball(w,\eta)$ and $\xi_n\to\xi$. Since $\ball(w,\eta)$ is compact, a subsequence satisfies $y_{n_k}\to y\in\ball(w,\eta)$. By the closedness of the graph of $\partial_C f_i$ \cite[Prop.~2.1.5]{Clar90}, $\xi\in\partial_C f_i(y)\subseteq K$. Thus $K$ is compact. In the finite-dimensional space $\setE^*$, the convex hull of a compact set is compact by Carath\'eodory's theorem, so $C$ is nonempty, convex and compact.

\emph{Step 2: $Df_i(w+\eta u)\in C$ for almost every $u\in\ball_d(\setE)$.}
By Rademacher's theorem, $f_i$ is differentiable outside a Lebesgue null set $\scrN\subseteq\setE$. Since $u\mapsto w+\eta u$ is affine and invertible, $\{u: w+\eta u\in\scrN\}$ is also a null set, and hence has measure zero under the uniform distribution on $\ball_d(\setE)$. Let $y=w+\eta u$ be a point of differentiability. For every $v\in\setE$,
\[
Df_i(y)[v]=\lim_{t\downarrow0}\frac{f_i(y+tv)-f_i(y)}{t}\leq\limsup_{y'\to y,\,t\downarrow0}\frac{f_i(y'+tv)-f_i(y')}{t}=f_i'(y;v),
\]
so $Df_i(y)\in\partial_C f_i(y)$ by the definition of the generalized gradient (see also \cite[Prop.~2.2.2]{Clar90}). Since $\norm{u}\leq1$, we have $y\in\ball(w,\eta)$, and therefore $Df_i(y)\in K\subseteq C$.

\emph{Step 3: Separation.}
Set $p:=\bB\nabla f_i^\eta(w)$ and suppose that $p\notin C$. Since $C$ is nonempty, convex and compact, the strict separation theorem in the finite-dimensional space $\setE^*$ yields $z\in\setE$ and $a\in\R$ with
\[
\inner{p,z}>a\geq\sup_{\xi\in C}\inner{\xi,z}.
\]

\emph{Step 4: Contradiction.}
By \cref{prop:smoothlemma}, $p=\bB\nabla f_i^\eta(w)=\Ex[\bB\nabla f_i(w+\eta u)]=\Ex[Df_i(w+\eta u)]$. The integrand is defined almost everywhere, bounded by $L_i$ in $\norm{\cdot}_*$, and measurable as an almost-everywhere limit of difference quotients. Hence
\[
\inner{p,z}=\Ex\big[\inner{Df_i(w+\eta u),z}\big]\leq a,
\]
because $\inner{Df_i(w+\eta u),z}\leq\sup_{\xi\in C}\inner{\xi,z}\leq a$ for almost every $u$ by Step~2. This contradicts $\inner{p,z}>a$. Therefore $p\in C=\partial_\eta f_i(w)$.
\end{proof}
\subsection{Zeroth-order gradient estimation}
Given an individual function $f_{i}$, we construct a zeroth-order (ZO) gradient estimator using random directions chosen from a uniform distribution on the sphere $\sphere_{d-1}(\setE):=\{w\in\setE\;\vert\; \norm{w}=1\}$. Given $m\leq d$ and a list of vectors $\bU=(u^{(1)},\ldots,u^{(m)})$, we define the linear map $T_{\bU}:\R^{m}\to \setE$ by $T_{\bU}x:=\sum_{\ell=1}^{m}u^{(\ell)}x_{\ell}$. Under Assumption~\ref{ass:directions}, $\bU$ is a frame and this map is an isometric embedding onto the span of $\bU$. Define the vector $\hat{\nabla}_{(\bU,\eta)}f_{i}(w)\in\R^{m}$ with $\ell$-th coordinate given by 
\begin{equation}\label{eq:1pdiff}
        [\hat{\nabla}_{(\bU,\eta)}f_{i}(w)]_{\ell}:= \frac{d}{2m \eta}[f_{i}(w+\eta u^{(\ell)})-f_{i}(w-\eta u^{(\ell)})]\qquad \forall \ell\in\{1,\ldots,m\}.
\end{equation}
These are two-point (central) differences along the frame directions; one estimate requires $2m$ function evaluations, namely $f_i(w\pm\eta u^{(\ell)})$, $\ell=1,\ldots,m$.
Note that 
\[
T_{\bU}\hat{\nabla}_{(\bU,\eta)}f_{i}(w)=\sum_{\ell=1}^{m}[\hat{\nabla}_{(\bU,\eta)}f_{i}(w)]_{\ell}u^{(\ell)}.
\]
Based on these constructions, we define the ZO gradient estimator of the function $f_{i}$ by 
\begin{equation}\label{eq:gradestimate}
    g_{i}^{\eta}(w,\bU):=\bB\cdot T_{\bU}\hat{\nabla}_{(\bU,\eta)}f_{i}(w)\in\setE^{*}.
\end{equation}
\begin{assumption}\label{ass:directions}
    The tuple $\bU=(u^{(1)},\ldots,u^{(m)})$ consists of $m$ vectors in $\setE$ satisfying 
    \begin{equation}\label{eq:orth}
        \SP{u^{(\ell)}}{u^{(k)}}=\delta_{\ell,k}\qquad \forall \ell,k=1,\ldots,m 
    \end{equation}
    and
    \begin{equation}\label{eq:uniform}
    u^{(\ell)}\sim \Uniform(\sphere_{d-1}(\setE))\qquad \forall \ell=1,\ldots,m.
    \end{equation} 
Here, $\delta_{\ell,k} = 1$ if $\ell=k$, and $\delta_{\ell,k}=0$ otherwise.    
\end{assumption}
Appendix \ref{app:smoothing} describes an implementable scheme for generating directions that satisfy the properties \eqref{eq:orth} and \eqref{eq:uniform}. The next proposition summarizes some basic properties of the gradient estimator \eqref{eq:gradestimate}.

\begin{proposition}\label{prop:Factsg}
Let $\bU=(u^{(1)},\ldots,u^{(m)})$ be the random element in $\setE^{m}\eqdef\prod_{i=1}^{m}\setE$ generated by Algorithm \ref{alg:Sampling} (cf.~Appendix~\ref{app:smoothing}). The gradient estimator $g_{i}^{\eta}(w,\mathbf U)=\bB\cdot T_{\bU}\hat{\nabla}_{(\bU,\eta)}f_{i}(w)$ constructed by \eqref{eq:gradestimate} enjoys the following properties:
\begin{itemize}
    \item[(i)] $\Ex_{\bU}[g_{i}^{\eta}(w,\bU)]=\bB\nabla f_{i}^{\eta}(w)$.
    \item[(ii)] With $L_i=\lip_0(f_i)$, $\norm{g_{i}^{\eta}(w,\bU)}^{2}_{*}\leq \frac{L_{i}^{2}d^{2}}{m}$ for every frame, and
    \[
    \Ex_{\bU}\norm{g_{i}^{\eta}(w,\bU)}^{2}_{*}\leq \frac{L_{i}^{2}d^{2}}{m(d-1)}\quad(d\geq2),\qquad\text{hence}\qquad \Ex_{\bU}\norm{g_{i}^{\eta}(w,\bU)}^{2}_{*}\leq \frac{2dL_{i}^{2}}{m}\quad(d\geq1).
    \]
    \item[(iii)] For $x,y\in\setE$ and every frame $\bU$, $\norm{g_{i}^{\eta}(x,\bU)-g_{i}^{\eta}(y,\bU)}_*^2\leq\frac{d^2L_i^2}{m\eta^2}\norm{x-y}^2$.
\end{itemize}
\end{proposition}
\begin{proof}
    See Appendix \ref{app:smoothing}.
\end{proof}

\section{The algorithms}
\label{sec:algorithm}
We develop two variance-reduced zeroth-order proximal methods for \eqref{eq:Psi}: an SVRG-type method with an outer loop of epochs, and a loopless SPIDER-type method in which the estimator is refreshed with probability $\theta$. Both combine two kinds of gradient estimates. A \emph{snapshot} is an averaged estimate of $\bB\nabla F^\eta$ at a reference point; it is computed rarely, but with many evaluations. Cheap \emph{increments} are computed at every iteration and track the change of the gradient between the reference point and the current iterate. In contrast to variance reduction for smooth finite sums, an exact snapshot is not available in our setting: even a sweep over all $N$ components leaves the randomness of the directions (cf.~\cref{lem:incrementvariance}). We therefore form snapshots from $S$ independent index--direction draws with replacement, where $S$ is chosen according to the target accuracy and may exceed $N$. The increments, on the other hand, are evaluated at both points with the same directions, so that their variance is proportional to the squared distance between the points and vanishes as the iterates converge.

Throughout, we fix a smoothing radius $\eta>0$, a frame size $1\leq m\leq d$ and an inner batch size $1\leq b\leq N$. All frames are generated by Algorithm~\ref{alg:Sampling}. Frames attached to different draws are independent, even if the same data index is drawn repeatedly, and each newly drawn random variable is independent of all information available before it is drawn. A \emph{snapshot} at a point $w$ uses independent indices $I_1,\ldots,I_S$, uniformly distributed on $[N]$, together with independent frames $\bU_1,\ldots,\bU_S$; thus $S$ counts index--frame draws and is not bounded by $N$. An \emph{inner batch} $\scrB$ is a uniformly distributed subset of $[N]$ of cardinality $b$, with independent frames for the selected indices.

\subsection{An SVRG-based zeroth-order bilevel algorithm}
At the beginning of epoch $t$, construct
\begin{equation}\label{eq:SVRG-Snapshot}
v^t=\frac1{S_t}\sum_{s=1}^{S_t}g^\eta_{I_s^t}(w_0^t,\bU_s^t).
\end{equation}
The snapshot is conditionally unbiased given all preceding epochs and $w_0^t$. During the epoch it is held fixed. For $k=0,\ldots,K-1$, sample an inner batch $\scrB_k^t$ and set
\begin{equation}\label{eq:V-SVRG}
V_{k+1}^t=v^t+\frac1b\sum_{j\in\scrB_k^t}
 \big[g_j^\eta(w_k^t,\bU_{k+1}^{t,j})-g_j^\eta(w_0^t,\bU_{k+1}^{t,j})\big].
\end{equation}
Let $\scrH^t$ contain all randomness from earlier epochs and the initial point. Define the pre-inner-sampling history by
\[
\scrF_k^t=\sigma\big(\scrH^t,v^t,
 (\scrB_r^t,(\bU_{r+1}^{t,j})_{j\in\scrB_r^t})_{0\leq r<k}\big).
\]
It contains $w_k^t$ and $w_0^t$, but not the current inner draws. Then
\[
\Ex[V_{k+1}^t\mid\scrF_k^t]
 =v^t+\bB\nabla F^\eta(w_k^t)-\bB\nabla F^\eta(w_0^t).
\]
Consequently, the snapshot error is a conditional bias within an epoch, whereas the centered inner increment has conditional mean zero.

\begin{algorithm}[t]
\caption{Bilevel zeroth-order SVRG algorithm ($\BiLZOSVRG$)}
\label{alg:LSVRG}
\begin{algorithmic}[1]
\Require $w^0\in\dom(R)$, integers $T,K,S_t\geq1$, $1\leq b\leq N$, $1\leq m\leq d$, and step sizes $\gamma_k>0$.
\State Set $w_0^0=w^0$.
\For{$t=0,\ldots,T-1$}
\State Draw $S_t$ independent index--frame pairs $(I^t_s, \bU^t_s)_{s=1}^{S_t}$ and construct $v^t$ by \eqref{eq:SVRG-Snapshot}.
\For{$k=0,\ldots,K-1$}
\State Draw a uniform subset $\scrB_k^t\subseteq[N]$ of size $b$, independently of $\scrF_k^t$.
\State For each $j\in\scrB_k^t$, generate an independent frame $\bU_{k+1}^{t,j}$.
\State Construct $V_{k+1}^t$ by \eqref{eq:V-SVRG}.
\State Set $w_{k+1}^t=\prox_{\gamma_k R}(w_k^t-\gamma_k\bB^{-1}V_{k+1}^t)$.
\EndFor
\State Set $w_0^{t+1}=w_K^t$.
\EndFor
\State Select $\kappa=(t,k)$ independently with law \eqref{eq:kappadistr}; output $W_\kappa=w_k^t$.
\end{algorithmic}
\end{algorithm}

\subsection{A zeroth-order SPIDER-based algorithm}
Let $\theta\in(0,1)$ be the refresh probability. First compute an independent snapshot at $w^0$. At later iterations, draw a fresh Bernoulli variable $z^t$ with success probability $\theta$. For a refresh, use
\begin{equation}\label{eq:Snapshot-Spider}
V^t=\frac1{S_t}\sum_{s=1}^{S_t}g_{I_s^t}^\eta(w^t,\bU_s^t),
\end{equation}
where the index--frame pairs are independent draws with replacement. At initialization, use the same formula with $t=0$. Otherwise, use the recursive increment
\begin{equation}\label{eq:Estimator-Spider}
V^t=V^{t-1}+\frac1b\sum_{j\in\scrB^t}
 \big[g_j^\eta(w^t,\bU_j^t)-g_j^\eta(w^{t-1},\bU_j^t)\big].
\end{equation}
Writing batch averages as $g_{\scrB^t}^\eta$ and snapshot averages as $g_{\scrS^t}^\eta$ (where $\scrS^t$ denotes a list of draws, including repetitions), this is
\begin{equation}\label{eq:LSARAH}
V^t=\begin{cases}
 g_{\scrS^t}^\eta(w^t,\bU^t),&z^t=1,\\
 V^{t-1}+g_{\scrB^t}^\eta(w^t,\bU^t)-g_{\scrB^t}^\eta(w^{t-1},\bU^t),&z^t=0.
\end{cases}
\end{equation}
For this algorithm, $\scrF_t$ denotes the history just before drawing $z^t$ and its associated batch and frames. It contains $w^0$ and all randomness used through iteration $t-1$, hence also $w^t,w^{t-1},V^{t-1}$. At $t=0$ it is $\sigma(w^0)$ before drawing the initial snapshot. The current coin and all current index--frame draws are independent of this history.

\begin{algorithm}[t]
\caption{Bilevel zeroth-order SPIDER algorithm ($\BiLZOSPIDER$)}
\label{alg:BilSpider}
\begin{algorithmic}[1]
\Require $w^0\in\dom(R)$, $T,S_t\geq1$, $\theta\in(0,1)$, $1\leq b\leq N$, $1\leq m\leq d$, and $\gamma_t>0$.
\State Construct $V^0$ by \eqref{eq:Snapshot-Spider} at $w^0$ using $S_0$ independent index--frame pairs $(I_s^t,\bU_s^t)_{s=1}^{S_0}$.
\State Set $w^1=\prox_{\gamma_0 R}(w^0-\gamma_0\bB^{-1}V^0)$.
\For{$t=1,\ldots,T-1$}
\State Draw $z^t\sim\Ber(\theta)$ independently of $\scrF_t$.
\If{$z^t=1$}
\State Draw $S_t$ independent index--frame pairs and construct $V^t$ by \eqref{eq:Snapshot-Spider}.
\Else
\State Draw a uniform subset $\scrB^t\subseteq[N]$ of size $b$, independently of $\scrF_t$.
\State For each $j\in\scrB^t$, generate an independent frame $\bU_j^t$.
\State Construct $V^t$ by \eqref{eq:Estimator-Spider}, reusing each frame at both points.
\EndIf
\State Set $w^{t+1}=\prox_{\gamma_t R}(w^t-\gamma_t\bB^{-1}V^t)$.
\EndFor
\State Select $\kappa$ independently with law \eqref{eq:output_law}; output $W_\kappa=w^\kappa$.
\end{algorithmic}
\end{algorithm}

\section{Convergence and complexity analysis}
\label{sec:proofs}

In this section, we first derive the basic energy bounds and variance estimates needed for the subsequent complexity analysis of the two proposed schemes. Estimates that apply to both algorithms are stated using uniform notation.

\subsection{A one-step energy inequality}

Both algorithms perform proximal steps of the form $w^{+}=\prox_{\gamma R}(w-\gamma\bB^{-1}V)$, where $V\in\setE^*$ is an estimate of $\bB\nabla F^\eta(w)$. We measure such steps by the mapping
\begin{equation}\label{eq:Gamma}
\Gamma_{\gamma}(w,v):=\frac{1}{\gamma}\Big(w-\prox_{\gamma R}\big(w-\gamma\bB^{-1}v\big)\Big),\qquad (w,v)\in\setE\times\setE^{*},
\end{equation}
so that $w^{+}=w-\gamma\,\Gamma_\gamma(w,V)$. With the exact smoothed gradient, it reduces to the prox-gradient mapping of the smoothed problem,
\begin{equation}\label{eq:proxgrad}
\scrG^{\eta}_{\gamma}(w):=\Gamma_\gamma\big(w,\bB\nabla F^\eta(w)\big)=\frac{1}{\gamma}\Big(w-\prox_{\gamma R}\big(w-\gamma\nabla F^{\eta}(w)\big)\Big).
\end{equation}
Since the proximal operator is non-expansive with respect to $\norm{\cdot}$ and $\norm{\bB^{-1}v}=\norm{v}_*$,
\begin{equation}\label{eq:GandGamma}
\norm{\scrG^{\eta}_{\gamma}(w)-\Gamma_{\gamma}(w,v)}\leq \norm{v-\bB\nabla F^{\eta}(w)}_{*}\qquad\forall (w,v)\in\setE\times\setE^{*}.
\end{equation}

\begin{lemma}\label{lem:one-step}
Let $w\in\dom(R)$, $V\in\setE^*$ and $\gamma>0$, and define
\[
w^{+}:=\prox_{\gamma R}\big(w-\gamma\bB^{-1}V\big),\qquad
\hat w:=\prox_{\gamma R}\big(w-\gamma\nabla F^{\eta}(w)\big).
\]
Then
\begin{equation}\label{eq:MainEnergy}
\begin{split}
\Psi^{\eta}(w^{+})\leq{}& \Psi^{\eta}(w)+\Big(\lip_1(F^\eta)-\frac{1}{2\gamma}\Big)\norm{\hat w-w}^{2}+\Big(\frac{\lip_1(F^\eta)}{2}-\frac{1}{2\gamma}\Big)\norm{w^{+}-w}^{2}\\
&+\frac{\gamma}{2}\norm{V-\bB\nabla F^{\eta}(w)}^{2}_{*}.
\end{split}
\end{equation}
Equivalently, since $\hat w-w=-\gamma\scrG^\eta_\gamma(w)$ and $w^{+}-w=-\gamma\Gamma_\gamma(w,V)$,
\begin{equation}\label{eq:MainEnergyG}
\begin{split}
\Psi^{\eta}(w^{+})\leq{}& \Psi^{\eta}(w)-\Big(\frac{\gamma}{2}-\gamma^{2}\lip_1(F^\eta)\Big)\norm{\scrG^{\eta}_{\gamma}(w)}^{2}-\Big(\frac{\gamma}{2}-\frac{\gamma^{2}\lip_1(F^\eta)}{2}\Big)\norm{\Gamma_{\gamma}(w,V)}^{2}\\
&+\frac{\gamma}{2}\norm{V-\bB\nabla F^{\eta}(w)}^{2}_{*}.
\end{split}
\end{equation}
\end{lemma}

In \cref{alg:LSVRG}, the lemma is applied with $(w,V,\gamma,w^{+})=(w_k^t,V_{k+1}^t,\gamma_k,w_{k+1}^t)$; in \cref{alg:BilSpider}, with $(w,V,\gamma,w^{+})=(w^t,V^t,\gamma_t,w^{t+1})$.

\begin{proof}
Note that $\hat w\in\dom(R)$. Applying \cref{lem:ProxBound2} with $\bar w=\hat w$, $z=w$ and $v=\bB\nabla F^{\eta}(w)$, the inner product vanishes and we obtain
\[
\Psi^{\eta}(\hat w)\leq \Psi^{\eta}(w)+\Big(\frac{\lip_1(F^\eta)}{2}-\frac{1}{\gamma}\Big)\norm{\hat w-w}^{2}.
\]
Applying \cref{lem:ProxBound2} with $\bar w=w^{+}$, $z=\hat w$ and $v=V$ gives
\begin{align*}
\Psi^{\eta}(w^{+})\leq{}& \Psi^{\eta}(\hat w)+\inner{\bB\nabla F^{\eta}(w)-V,\,w^{+}-\hat w}+\Big(\frac{\lip_1(F^\eta)}{2}-\frac{1}{2\gamma}\Big)\norm{w^{+}-w}^{2}\\
&+\Big(\frac{\lip_1(F^\eta)}{2}+\frac{1}{2\gamma}\Big)\norm{\hat w-w}^{2}-\frac{1}{2\gamma}\norm{w^{+}-\hat w}^{2}.
\end{align*}
By Young's inequality,
\[
\inner{\bB\nabla F^{\eta}(w)-V,\,w^{+}-\hat w}-\frac{1}{2\gamma}\norm{w^{+}-\hat w}^{2}\leq \frac{\gamma}{2}\norm{V-\bB\nabla F^{\eta}(w)}^{2}_{*}.
\]
Adding the two inequalities and using this bound yields \eqref{eq:MainEnergy}. Inserting $\norm{\hat w-w}=\gamma\norm{\scrG^\eta_\gamma(w)}$ and $\norm{w^{+}-w}=\gamma\norm{\Gamma_\gamma(w,V)}$ gives \eqref{eq:MainEnergyG}.
\end{proof}

\subsection{Variance estimates shared by both algorithms}

Throughout, we write $L_i:=\lip_0(f_i)$ and denote by $L:=\big(N^{-1}\sum_{i=1}^N L_i^2\big)^{1/2}$ the root mean square of the component Lipschitz constants. The two lemmas below are stated for deterministic points. Since every newly drawn index, batch and frame is independent of the information available before it is drawn, they also hold conditionally on any history with respect to which the points are measurable. This is how they are used in the analysis of both algorithms.

\begin{lemma}[Snapshot estimate]\label{lem:Snapshot-SVRG}
Let $\scrH$ be a $\sigma$-algebra, let $w$ be $\scrH$-measurable, and let $(I_s,\bU_s)_{s=1}^S$ be independent index--frame pairs that are independent of $\scrH$, with $I_s$ uniformly distributed on $[N]$. Then
\[
v:=\frac1S\sum_{s=1}^S g_{I_s}^\eta(w,\bU_s)
\]
satisfies
\begin{equation}\label{eq:snapshot}
\Ex[v\mid\scrH]=\bB\nabla F^\eta(w),\qquad
\Ex\big[\norm{v-\bB\nabla F^\eta(w)}_*^2\mid\scrH\big]\leq\frac{2dL^2}{mS}.
\end{equation}
\end{lemma}

\begin{proof}
Conditionally on $\scrH$, the summands $g_{I_s}^\eta(w,\bU_s)$ are independent and identically distributed. By \cref{prop:Factsg}(i) and since $I_s$ is uniform and independent of $\bU_s$,
\[
\Ex\big[g_{I_s}^\eta(w,\bU_s)\mid\scrH\big]=\frac1N\sum_{i=1}^N\bB\nabla f_i^\eta(w)=\bB\nabla F^\eta(w).
\]
This proves the first identity. For the second, the summands are independent with common conditional mean $\bB\nabla F^\eta(w)$, so the cross terms vanish. Since the variance is bounded by the second moment, \cref{prop:Factsg}(ii) gives
\begin{align*}
\Ex\big[\norm{v-\bB\nabla F^\eta(w)}_*^2\mid\scrH\big]
&=\frac1S\,\Ex\big[\norm{g_{I_1}^\eta(w,\bU_1)-\bB\nabla F^\eta(w)}_*^2\mid\scrH\big] \\
&\leq\frac1{SN}\sum_{i=1}^N\Ex_{\bU}\norm{g_i^\eta(w,\bU)}_*^2
\leq\frac{2dL^2}{mS}. \qedhere
\end{align*}
\end{proof}
Applied to the SVRG snapshot \eqref{eq:SVRG-Snapshot} and the history $\scrH^t$ of Section~\ref{sec:algorithm}, \cref{lem:Snapshot-SVRG} yields
\begin{equation}\label{eq:snapshotCompact}
\Ex\big[\norm{v^t-\bB\nabla F^\eta(w_0^t)}_*^2\mid\scrH^t\big]\leq\frac{2dL^2}{mS_t}.
\end{equation}
The same bound applies to the refresh steps of $\BiLZOSPIDER$ and to the postprocessing in Section~\ref{sec:goldstein}.

\begin{lemma}[Index and directional variance]\label{lem:incrementvariance}
Let $x,y\in\setE$ be fixed, let $\scrB\subseteq[N]$ be a uniformly distributed subset of cardinality $b$, and let $\bU_1,\ldots,\bU_N$ be independent frames, independent of $\scrB$. Define the paired differences
\[
D_i:=g_i^\eta(x,\bU_i)-g_i^\eta(y,\bU_i),\qquad i\in[N],
\]
in which the same frame is used at both points, and set $\mu_i:=\Ex D_i$, $\bar\mu:=N^{-1}\sum_{i}\mu_i$ and $q_i:=\Ex\norm{D_i-\mu_i}_*^2$. Then
\begin{equation}\label{eq:exactincrementvariance}
\Ex\Big\|\frac1b\sum_{i\in\scrB}D_i-\bar\mu\Big\|_*^2
=\underbrace{\frac1{bN}\sum_{i=1}^N q_i}_{\text{directional variance}}
+\underbrace{\frac{N-b}{b(N-1)}\,\frac1N\sum_{i=1}^N\norm{\mu_i-\bar\mu}_*^2}_{\text{index variance}},
\end{equation}
where the second term is absent if $N=1$. Moreover, for every $N\geq1$,
\begin{equation}\label{eq:incrementbound}
\Ex\Big\|\frac1b\sum_{i\in\scrB}D_i-\bar\mu\Big\|_*^2\leq\frac{d^2L^2}{\eta^2mb}\norm{x-y}^2.
\end{equation}
\end{lemma}

\begin{proof}
Let $X:=b^{-1}\sum_{i\in\scrB}D_i$. Conditionally on $\scrB$, the differences $D_i$, $i\in\scrB$, are independent with means $\mu_i$, since the frames are independent of each other and of $\scrB$. Hence
\[
\Ex[X\mid\scrB]=\frac1b\sum_{i\in\scrB}\mu_i,\qquad
\Ex\big[\norm{X-\Ex[X\mid\scrB]}_*^2\mid\scrB\big]=\frac1{b^2}\sum_{i\in\scrB}q_i .
\]
Since the cross term between $X-\Ex[X\mid\scrB]$ and $\Ex[X\mid\scrB]-\bar\mu$ has vanishing conditional expectation,
\[
\Ex\norm{X-\bar\mu}_*^2=\Ex\Big[\frac1{b^2}\sum_{i\in\scrB}q_i\Big]+\Ex\Big\|\frac1b\sum_{i\in\scrB}\mu_i-\bar\mu\Big\|_*^2 .
\]
Since $\Pr(i\in\scrB)=b/N$ for every $i$, the first term equals $(bN)^{-1}\sum_iq_i$. The second term equals the index variance by \cref{lem:subsetvariance} with $a_i=\mu_i$. If $N=1$, then $b=1$, $\mu_1=\bar\mu$, and the second term vanishes. This proves \eqref{eq:exactincrementvariance}.

For \eqref{eq:incrementbound}, write $\bU_i=(u^{(1)},\ldots,u^{(m)})$. Because the same frame is used at $x$ and $y$, orthonormality and the Lipschitz continuity of $f_i$ give
\[
\norm{D_i}_*^2
=\Big(\frac d{2m\eta}\Big)^2\sum_{\ell=1}^m
\big|f_i(x+\eta u^{(\ell)})-f_i(y+\eta u^{(\ell)})-f_i(x-\eta u^{(\ell)})+f_i(y-\eta u^{(\ell)})\big|^2
\leq\frac{d^2L_i^2}{m\eta^2}\norm{x-y}^2 .
\]
Using $(N-b)/(N-1)\leq1$, $\sum_i\norm{\mu_i-\bar\mu}_*^2\leq\sum_i\norm{\mu_i}_*^2$ and $q_i+\norm{\mu_i}_*^2=\Ex\norm{D_i}_*^2$, the right-hand side of \eqref{eq:exactincrementvariance} is bounded by
\[
\frac1{bN}\sum_{i=1}^N\Ex\norm{D_i}_*^2
\leq \frac{d^2}{\eta^2mb}\,\frac1N \sum_{i=1}^N L_i^2\,\norm{x-y}^2 
=\frac{d^2L^2}{\eta^2mb}\norm{x-y}^2. \qedhere
\]
\end{proof}

\begin{remark}
Decomposition \eqref{eq:exactincrementvariance} shows the structural difference to variance reduction for smooth finite sums. A full data batch ($b=N$) removes the index variance, but not the directional variance, which stems from the random frames. Consequently, the constant in \eqref{eq:incrementbound} does not vanish for $b=N$, and an exact snapshot is not available even after a sweep over all components. The shared frame at $x$ and $y$ is essential for \eqref{eq:incrementbound}: with independent frames at the two points, $\norm{D_i}_*$ would not be proportional to $\norm{x-y}$. Finally, all bounds depend on the component Lipschitz constants through their root mean square $L$, which may be considerably larger than $\lip_0(F)$.
\end{remark}

\subsection{\texorpdfstring{Complexity analysis of $\BiLZOSVRG$}{Complexity analysis of BiLZOSVRG}}

We assume $L>0$; otherwise all $f_i$ are constant and there is nothing to prove. By \cref{prop:smoothgradlip}, each $\nabla f_i^\eta$ is Lipschitz with constant $cL_i\sqrt d/\eta$, and since $N^{-1}\sum_iL_i\leq L$,
\[
\lip_1(F^\eta)\leq L_\eta:=\frac{cL\sqrt d}{\eta},
\]
where $c\geq1$ is the universal constant of \cref{prop:smoothgradlip}. For deterministic positive integers $S_t$, we define
\begin{equation}\label{eq:varianceconstants}
\sigma_t^2:=\frac{2dL^2}{mS_t},\qquad A:=\frac{d^2L^2}{\eta^2mb}.
\end{equation}
By \cref{lem:Snapshot-SVRG} and \eqref{eq:incrementbound}, $\sigma_t^2$ bounds the variance of the snapshot in epoch $t$, and $A\norm{x-y}^2$ bounds the variance of an inner increment between $x$ and $y$.

\begin{proposition}[Variance bound]\label{prop:Variancebound}
For all $t$ and $k=0,\ldots,K-1$, the estimator \eqref{eq:V-SVRG} satisfies
\begin{equation}\label{eq:VarBound-SVRG}
\Ex\big[\norm{V_{k+1}^t-\bB\nabla F^\eta(w_k^t)}_*^2\mid\scrF_k^t\big]
 \leq2\norm{v^t-\bB\nabla F^\eta(w_0^t)}_*^2
       +2A\norm{w_k^t-w_0^t}^2.
\end{equation}
\end{proposition}

\begin{proof}
Write the inner increment and its conditional mean as
\[
X_k^t:=\frac1b\sum_{j\in\scrB_k^t}\Big(g_j^\eta(w_k^t,\bU_{k+1}^{t,j})-g_j^\eta(w_0^t,\bU_{k+1}^{t,j})\Big),\qquad
\bar\mu_k^t:=\bB\nabla F^\eta(w_k^t)-\bB\nabla F^\eta(w_0^t).
\]
By \eqref{eq:V-SVRG}, the estimator error splits into the snapshot error and the centred increment,
\[
V_{k+1}^t-\bB\nabla F^\eta(w_k^t)=\big(v^t-\bB\nabla F^\eta(w_0^t)\big)+\big(X_k^t-\bar\mu_k^t\big).
\]
The first term is $\scrF_k^t$-measurable. Using $\norm{a+b}_*^2\leq2\norm{a}_*^2+2\norm{b}_*^2$, it remains to bound $\Ex[\norm{X_k^t-\bar\mu_k^t}_*^2\mid\scrF_k^t]$. The points $w_k^t$ and $w_0^t$ are $\scrF_k^t$-measurable, while the batch $\scrB_k^t$ and the frames $\bU_{k+1}^{t,j}$ are independent of $\scrF_k^t$ and of each other. Drawing frames only for the selected indices has the same distribution as drawing independent frames for all $j\in[N]$ and using those of the selected indices. By \cref{prop:Factsg}(i), the mean of the paired difference for index $j$ is $\bB\nabla f_j^\eta(w_k^t)-\bB\nabla f_j^\eta(w_0^t)$, whose average over $j$ is $\bar\mu_k^t$. Hence \cref{lem:incrementvariance} applies conditionally on $\scrF_k^t$ with $x=w_k^t$ and $y=w_0^t$, and \eqref{eq:incrementbound} yields
\[
\Ex\big[\norm{X_k^t-\bar\mu_k^t}_*^2\mid\scrF_k^t\big]\leq A\norm{w_k^t-w_0^t}^2 .
\]
This proves \eqref{eq:VarBound-SVRG}.
\end{proof}

\subsubsection{Lyapunov analysis}

For $k=0,\ldots,K-1$ we write $h_k:=\gamma_k/2-\gamma_k^2L_\eta$.

\begin{lemma}\label{lem:lyapunov-SVRG}
Let $\rho>0$, define $c_K:=0$ and
\begin{equation}\label{eq:c-recursive}
c_k:=(1+\rho)c_{k+1}+A\gamma_k\quad(k=K-1,\ldots,0),\qquad
\scrL_{t,k}^\eta:=\Psi^\eta(w_k^t)+c_k\norm{w_k^t-w_0^t}^2 .
\end{equation}
Then, for all $t$ and $k=0,\ldots,K-1$,
\begin{equation}\label{eq:Lk-SVRG}
\begin{split}
\Ex[\scrL_{t,k+1}^\eta\mid\scrF_k^t]
 \leq{}&\scrL_{t,k}^\eta
 -h_k\norm{\scrG_{\gamma_k}^\eta(w_k^t)}^2
 +\gamma_k\norm{v^t-\bB\nabla F^\eta(w_0^t)}_*^2\\
 &+\Big[(1+\rho^{-1})c_{k+1}+\frac{L_\eta}2-\frac1{2\gamma_k}\Big]
       \Ex\big[\norm{w_{k+1}^t-w_k^t}^2\mid\scrF_k^t\big].
\end{split}
\end{equation}
\end{lemma}

\begin{proof}
We apply \cref{lem:one-step} with $(w,V,\gamma,w^{+})=(w_k^t,V_{k+1}^t,\gamma_k,w_{k+1}^t)$. Since $\norm{\hat w-w}=\gamma_k\norm{\scrG^\eta_{\gamma_k}(w_k^t)}$ and the right-hand side of \eqref{eq:MainEnergy} is nondecreasing in $\lip_1(F^\eta)$, we may replace $\lip_1(F^\eta)$ by $L_\eta$ and obtain
\[
\Psi^\eta(w_{k+1}^t)\leq\Psi^\eta(w_k^t)-h_k\norm{\scrG^\eta_{\gamma_k}(w_k^t)}^2
+\Big(\frac{L_\eta}{2}-\frac1{2\gamma_k}\Big)\norm{w_{k+1}^t-w_k^t}^2
+\frac{\gamma_k}{2}\norm{V_{k+1}^t-\bB\nabla F^\eta(w_k^t)}_*^2 .
\]
The points $w_k^t$, $w_0^t$ and the snapshot $v^t$ are $\scrF_k^t$-measurable. Taking conditional expectations and using \eqref{eq:VarBound-SVRG},
\begin{align*}
\Ex[\Psi^\eta(w_{k+1}^t)\mid\scrF_k^t]\leq{}&\Psi^\eta(w_k^t)-h_k\norm{\scrG^\eta_{\gamma_k}(w_k^t)}^2
+\Big(\frac{L_\eta}{2}-\frac1{2\gamma_k}\Big)\Ex\big[\norm{w_{k+1}^t-w_k^t}^2\mid\scrF_k^t\big]\\
&+\gamma_k\norm{v^t-\bB\nabla F^\eta(w_0^t)}_*^2+A\gamma_k\norm{w_k^t-w_0^t}^2 .
\end{align*}
For the displacement term in $\scrL^\eta_{t,k+1}$ we use Young's inequality,
\[
\norm{w_{k+1}^t-w_0^t}^2\leq(1+\rho^{-1})\norm{w_{k+1}^t-w_k^t}^2+(1+\rho)\norm{w_k^t-w_0^t}^2 ,
\]
multiplied by $c_{k+1}\geq0$. Adding the two estimates, the coefficient of $\norm{w_k^t-w_0^t}^2$ becomes $(1+\rho)c_{k+1}+A\gamma_k=c_k$ by \eqref{eq:c-recursive}, which yields \eqref{eq:Lk-SVRG}.
\end{proof}

Unrolling \eqref{eq:c-recursive} from $c_K=0$ gives
\begin{equation}\label{eq:c-explicit}
c_k=A\sum_{j=0}^{K-k-1}(1+\rho)^j\gamma_{k+j}.
\end{equation}
We choose $\rho=1/K$ and assume
\begin{equation}\label{eq:SVRGstepsize}
0<\gamma_k\leq\gamma_0\leq
 \min\left\{\frac1{4L_\eta},\ \frac1{\sqrt{8(e-1)AK^2}}\right\},\qquad k=0,\ldots,K-1.
\end{equation}
Then $\gamma_kL_\eta\leq1/4$, hence $h_k\geq\gamma_k/4>0$. Moreover, by \eqref{eq:c-explicit} and $(1+1/K)^K\leq e$,
\[
c_k\leq A\gamma_0\sum_{j=0}^{K-1}\Big(1+\frac1K\Big)^j=A\gamma_0K\Big[\Big(1+\frac1K\Big)^K-1\Big]\leq(e-1)A\gamma_0K,
\]
and therefore $(1+\rho^{-1})c_{k+1}=(K+1)c_{k+1}\leq2(e-1)A\gamma_0K^2$. Multiplying the last coefficient in \eqref{eq:Lk-SVRG} by $\gamma_k\leq\gamma_0$, we find
\[
\gamma_k\Big[(1+\rho^{-1})c_{k+1}+\frac{L_\eta}2-\frac1{2\gamma_k}\Big]
\leq2(e-1)AK^2\gamma_0^2+\frac{\gamma_0L_\eta}{2}-\frac12\leq\frac14+\frac18-\frac12<0 .
\]
Thus, under \eqref{eq:SVRGstepsize}, the last term in \eqref{eq:Lk-SVRG} is nonpositive.

\begin{proposition}\label{prop:SVRGgap}
Let Algorithm~\ref{alg:LSVRG} be run with deterministic step sizes satisfying \eqref{eq:SVRGstepsize}, and let the output index $\kappa$ be drawn independently of all other random variables with
\begin{equation}\label{eq:kappadistr}
\Pr(\kappa=(t,k))=\frac{h_k}{T\sum_{r=0}^{K-1}h_r},\qquad 0\leq t<T,\ 0\leq k<K.
\end{equation}
With $\gamma_\kappa:=\gamma_k$ on the event $\{\kappa=(t,k)\}$,
\begin{equation}\label{eq:Gap-SVRG}
\Ex\norm{\scrG_{\gamma_\kappa}^\eta(W_\kappa)}^2
 \leq\frac{\Psi^\eta(w^0)-\Psi^\eta_{\Opt}
       +\sum_{t=0}^{T-1}\sigma_t^2\sum_{k=0}^{K-1}\gamma_k}
       {T\sum_{k=0}^{K-1}h_k}.
\end{equation}
\end{proposition}

\begin{proof}
Fix an epoch $t$. Since the snapshot error $v^t-\bB\nabla F^\eta(w_0^t)$ is $\scrF_k^t$-measurable and $\scrH^t\subseteq\scrF_k^t$, the tower property and \eqref{eq:snapshotCompact} give $\Ex\norm{v^t-\bB\nabla F^\eta(w_0^t)}_*^2\leq\sigma_t^2$. Taking total expectations in \eqref{eq:Lk-SVRG} and dropping the nonpositive last term, we obtain for $k=0,\ldots,K-1$
\[
\Ex\scrL^\eta_{t,k+1}\leq\Ex\scrL^\eta_{t,k}-h_k\,\Ex\norm{\scrG^\eta_{\gamma_k}(w_k^t)}^2+\gamma_k\sigma_t^2 .
\]
Summing over $k$ and using $\scrL^\eta_{t,0}=\Psi^\eta(w_0^t)$ (the displacement vanishes at $k=0$) and $\scrL^\eta_{t,K}=\Psi^\eta(w_K^t)=\Psi^\eta(w_0^{t+1})$ (since $c_K=0$), we get
\[
\sum_{k=0}^{K-1}h_k\,\Ex\norm{\scrG^\eta_{\gamma_k}(w_k^t)}^2\leq\Ex\Psi^\eta(w_0^t)-\Ex\Psi^\eta(w_0^{t+1})+\sigma_t^2\sum_{k=0}^{K-1}\gamma_k .
\]
Summing over $t=0,\ldots,T-1$, the right-hand side telescopes. Since $w_0^0=w^0$ and $\Psi^\eta(w_0^T)\geq\Psi^\eta_{\Opt}$, which is finite by \cref{lem:OptBound},
\[
\sum_{t=0}^{T-1}\sum_{k=0}^{K-1}h_k\,\Ex\norm{\scrG^\eta_{\gamma_k}(w_k^t)}^2\leq\Psi^\eta(w^0)-\Psi^\eta_{\Opt}+\sum_{t=0}^{T-1}\sigma_t^2\sum_{k=0}^{K-1}\gamma_k .
\]
Since $\kappa$ is independent of the iterates,
$\Ex\norm{\scrG_{\gamma_\kappa}^\eta(W_\kappa)}^2=\sum_{t,k}\Pr(\kappa=(t,k))\,\Ex\norm{\scrG^\eta_{\gamma_k}(w_k^t)}^2$. Inserting \eqref{eq:kappadistr} and the previous bound proves \eqref{eq:Gap-SVRG}.
\end{proof}

\subsubsection{Query complexity}

\begin{lemma}\label{lem:OptBound}
Let $\Delta_0:=\Psi(w^0)-\Psi_{\Opt}$, which is finite by \cref{ass:composite}. Then
\begin{equation}\label{eq:OptBound}
\Psi^\eta(w^0)-\Psi^\eta_{\Opt}\leq D_\eta:=\Delta_0+2\eta\lip_0(F).
\end{equation}
\end{lemma}

\begin{proof}
By \eqref{eq:Funcvalue}, $\abs{F^\eta(w)-F(w)}\leq\eta\lip_0(F)$ for all $w\in\setE$. Hence $\Psi^\eta(w^0)\leq\Psi(w^0)+\eta\lip_0(F)$, and $\Psi^\eta(w)\geq\Psi(w)-\eta\lip_0(F)\geq\Psi_{\Opt}-\eta\lip_0(F)$ for all $w$, so that $\Psi^\eta_{\Opt}\geq\Psi_{\Opt}-\eta\lip_0(F)$. Subtracting the two bounds gives \eqref{eq:OptBound}.
\end{proof}

\begin{theorem}[Complexity of $\BiLZOSVRG$]\label{thm:SVRGcomplexity}
Let $\eps>0$, let $1\leq m\leq d$, $1\leq b\leq N$ and $K\geq1$ be integers, and let $\gamma>0$ be a constant step size satisfying \eqref{eq:SVRGstepsize}. Run Algorithm~\ref{alg:LSVRG} with $\gamma_k\equiv\gamma$, $S_t\equiv S$ and
\[
S=\left\lceil\frac{16dL^2}{m\eps^2}\right\rceil,\qquad
T=\max\left\{\left\lceil\frac{8D_\eta}{K\gamma\eps^2}\right\rceil, 1\right\} .
\]
Then the output satisfies $\Ex\norm{\scrG_\gamma^\eta(W_\kappa)}^2\leq\eps^2$, and the total number of function evaluations, including all snapshots, is at most
\begin{equation}\label{eq:compl-SVRG}
\mathrm{Compl}_{\mathrm{SVRG}}\leq2m\,T\,(S+2Kb).
\end{equation}
\end{theorem}

\begin{proof}
Since $\gamma L_\eta\leq1/4$, the weights satisfy $h_k=h:=\gamma/2-\gamma^2L_\eta\geq\gamma/4$, and the output law \eqref{eq:kappadistr} is uniform. With $\sigma_t^2=\sigma^2=2dL^2/(mS)$, \cref{prop:SVRGgap} and \cref{lem:OptBound} give
\begin{equation}\label{eq:SVRGconstantgap}
\Ex\norm{\scrG_\gamma^\eta(W_\kappa)}^2
\leq\frac{D_\eta+TK\gamma\sigma^2}{TKh}
\leq\frac{4D_\eta}{TK\gamma}+\frac{8dL^2}{mS}.
\end{equation}
The choice of $T$ makes the first term at most $\eps^2/2$, and the choice of $S$ makes the second term at most $\eps^2/2$.
For the query count, note that one estimator $g_i^\eta(w,\bU)$ requires $2m$ function evaluations, namely $f_i(w\pm\eta u^{(\ell)})$, $\ell=1,\ldots,m$, and that one paired difference requires $4m$. Each epoch consists of one snapshot with $S$ estimators and $K$ inner iterations with $b$ paired differences each, i.e., at most $2m(S+2Kb)$ evaluations. Multiplying by the number $T$ of epochs gives \eqref{eq:compl-SVRG}.
\end{proof}

The theorem holds for every $N\geq1$. Note that $S$ counts independent index--frame draws and may exceed $N$.

\begin{corollary}[Explicit parameters]\label{cor:SVRGrates}
Let $0<\eps\leq L$ and choose
\[
K=\max\left\{\Big\lfloor\min\big\{\sqrt N,\,(L^2/\eps^2)^{1/3}\big\}\Big\rfloor, 1\right\},\qquad
m=d,\qquad b=K^2,\qquad
\gamma=\frac{c_0\,\eta}{L\sqrt d},
\]
with $c_0:=\min\{1/(4c),1/\sqrt{8(e-1)}\}$, together with $S$ and $T$ as in \cref{thm:SVRGcomplexity}. Then these parameters are admissible, and
\begin{equation}\label{eq:SVRGrate-general}
\mathrm{Compl}_{\mathrm{SVRG}}
 =O\left(d\left(1+\frac{D_\eta L\sqrt d}{K\eta\eps^2}\right)
                \left(\frac{L^2}{\eps^2}+K^3\right)\right).
\end{equation}
In particular:
\begin{enumerate}[label=(\alph*)]
\item if $(L^2/\eps^2)^{1/3}\leq\sqrt N$ (enough data), then
$\mathrm{Compl}_{\mathrm{SVRG}}=O\Big(\dfrac{dL^2}{\eps^2}+\dfrac{D_\eta L^{7/3}d^{3/2}}{\eta\,\eps^{10/3}}\Big)$;
\item if $\sqrt N<(L^2/\eps^2)^{1/3}$ (few data), then
$\mathrm{Compl}_{\mathrm{SVRG}}=O\Big(\dfrac{dL^2}{\eps^2}+\dfrac{D_\eta L^{3}d^{3/2}}{\sqrt N\,\eta\,\eps^{4}}\Big)$.
\end{enumerate}
\end{corollary}

\begin{proof}
\emph{Admissibility.} Since $K\leq\sqrt N$ or $K=1$, we have $1\leq b=K^2\leq N$. Since $c_0\leq1/(4c)$, $\gamma\leq\eta/(4cL\sqrt d)=1/(4L_\eta)$. With $m=d$ and $b=K^2$, we have $A=dL^2/(\eta^2K^2)$ and hence $8(e-1)AK^2=8(e-1)dL^2/\eta^2$; since $c_0\leq1/\sqrt{8(e-1)}$, the second condition in \eqref{eq:SVRGstepsize} holds as well.

\emph{Complexity.} With $m=d$ we have $S\leq1+16L^2/\eps^2\leq17L^2/\eps^2$ by $\eps\leq L$, and $T\leq1+8D_\eta L\sqrt d/(c_0K\eta\eps^2)$. Inserting these bounds into \eqref{eq:compl-SVRG} with $2m=2d$ and $Kb=K^3$ gives \eqref{eq:SVRGrate-general}.
In case (a), $K\geq\frac12(L^2/\eps^2)^{1/3}$, since $(L^2/\eps^2)^{1/3}\geq1$; hence $K^3\leq L^2/\eps^2$ and $1/K\leq2(\eps^2/L^2)^{1/3}$. Then \eqref{eq:SVRGrate-general} is of order $\frac{dL^2}{\eps^2}+d\cdot\frac{D_\eta L\sqrt d}{\eta\eps^2}\big(\frac{\eps^2}{L^2}\big)^{1/3}\frac{L^2}{\eps^2}$, which equals the claimed bound.
In case (b), $K=\lfloor\sqrt N\rfloor\geq\sqrt N/2$ and $K^3\leq N^{3/2}<L^2/\eps^2$, so \eqref{eq:SVRGrate-general} is of order $\frac{dL^2}{\eps^2}+d\cdot\frac{D_\eta L\sqrt d}{\sqrt N\eta\eps^2}\cdot\frac{L^2}{\eps^2}$.
\end{proof}

\subsection{\texorpdfstring{Analysis of $\BiLZOSPIDER$}{Analysis of BiLZOSPIDER}}
\subsubsection{Variance recursion}

We use the constants $\sigma_t^2=2dL^2/(mS_t)$ and $A=d^2L^2/(\eta^2mb)$ from \eqref{eq:varianceconstants}, where $S_t$ is the snapshot size used when the estimator is refreshed at iteration $t$. Let
\[
e_t:=V^t-\bB\nabla F^\eta(w^t),\qquad t\geq0,
\]
denote the estimation error. For $t\geq1$, the recursive branch of \eqref{eq:LSARAH} uses the increment and its mean
\[
X_t:=\frac1b\sum_{j\in\scrB^t}\Big(g_j^\eta(w^t,\bU_j^t)-g_j^\eta(w^{t-1},\bU_j^t)\Big),\qquad
\bar\mu_t:=\bB\nabla F^\eta(w^t)-\bB\nabla F^\eta(w^{t-1}).
\]
Only the branch selected by $z^t$ is generated.

\begin{lemma}\label{lem:LSARAH_bound}
For $t\geq1$,
\begin{equation}\label{eq:LSARAH_bound}
\Ex\big[\norm{e_t}_*^2\mid\scrF_t\big]
 \leq(1-\theta)\norm{e_{t-1}}_*^2
 +(1-\theta)A\norm{w^t-w^{t-1}}^2+\theta\sigma_t^2.
\end{equation}
At initialization, $\Ex\big[\norm{e_0}_*^2\mid\scrF_0\big]\leq\sigma_0^2$.
\end{lemma}

\begin{proof}
Let $t\geq1$ and let $\scrF_{t+1/2}:=\sigma(\scrF_t,z^t)$ denote the history after the coin of iteration $t$ has been drawn. Recall from Section~\ref{sec:algorithm} that $w^t$, $w^{t-1}$ and $V^{t-1}$, hence also $e_{t-1}$, are $\scrF_t$-measurable, and that the coin $z^t$ and the index--frame draws of iteration $t$ are independent of $\scrF_t$ and of each other.

\emph{Recursive branch ($z^t=0$).} By \eqref{eq:LSARAH},
\[
e_t=V^{t-1}+X_t-\bB\nabla F^\eta(w^t)=e_{t-1}+\big(X_t-\bar\mu_t\big).
\]
As in the proof of \cref{prop:Variancebound}, \cref{prop:Factsg}(i) and \cref{lem:incrementvariance} with $x=w^t$, $y=w^{t-1}$, applied conditionally on $\scrF_{t+1/2}$, give
\[
\Ex[X_t-\bar\mu_t\mid\scrF_{t+1/2}]=0,\qquad
\Ex\big[\norm{X_t-\bar\mu_t}_*^2\mid\scrF_{t+1/2}\big]\leq A\norm{w^t-w^{t-1}}^2 .
\]
Since $e_{t-1}$ is $\scrF_{t+1/2}$-measurable, the cross term vanishes, and on $\{z^t=0\}$
\[
\Ex\big[\norm{e_t}_*^2\mid\scrF_{t+1/2}\big]=\norm{e_{t-1}}_*^2+\Ex\big[\norm{X_t-\bar\mu_t}_*^2\mid\scrF_{t+1/2}\big]
\leq\norm{e_{t-1}}_*^2+A\norm{w^t-w^{t-1}}^2 .
\]

\emph{Refresh branch ($z^t=1$).} Here $V^t$ is a snapshot at the $\scrF_{t+1/2}$-measurable point $w^t$ with $S_t$ fresh index--frame pairs, so \cref{lem:Snapshot-SVRG} gives $\Ex[\norm{e_t}_*^2\mid\scrF_{t+1/2}]\leq\sigma_t^2$ on $\{z^t=1\}$.

\emph{Averaging over the coin.} Combining both branches,
\[
\Ex\big[\norm{e_t}_*^2\mid\scrF_{t+1/2}\big]\leq(1-z^t)\Big(\norm{e_{t-1}}_*^2+A\norm{w^t-w^{t-1}}^2\Big)+z^t\sigma_t^2 .
\]
Taking conditional expectations with respect to $\scrF_t\subseteq\scrF_{t+1/2}$ and using $\Ex[z^t\mid\scrF_t]=\theta$ yields \eqref{eq:LSARAH_bound}.

\emph{Initialization.} $V^0$ is a snapshot at the deterministic point $w^0$ with $S_0$ independent index--frame pairs, and $\scrF_0=\sigma(w^0)$. Hence \cref{lem:Snapshot-SVRG} gives $\Ex[\norm{e_0}_*^2\mid\scrF_0]\leq\sigma_0^2$.
\end{proof}

\subsubsection{Lyapunov analysis including initialization}

Throughout, the step sizes $(\gamma_t)_{t\geq0}$ are deterministic and non-increasing and satisfy
\begin{equation}\label{eq:SPIDERstepsize}
0<\gamma_t\leq\min\left\{\frac1{4L_\eta},\ \sqrt{\frac{3\theta}{4A(1-\theta)}}\right\}.
\end{equation}
We write $h_t:=\gamma_t/2-\gamma_t^2L_\eta$; since $\gamma_tL_\eta\leq1/4$, we have $h_t\geq\gamma_t/4>0$.

\begin{proposition}\label{prop:lyap-SPIDER}
For $t\geq1$ let $a_t:=\gamma_{t-1}(1-\theta)/(2\theta)$ and
\begin{equation}\label{eq:SPIDERenergy}
\scrL_t:=\Psi^\eta(w^t)+a_t\norm{e_{t-1}}_*^2+a_tA\norm{w^t-w^{t-1}}^2 .
\end{equation}
Then, for all $t\geq1$,
\begin{equation}\label{eq:SPIDER-Recursion}
\Ex[\scrL_{t+1}\mid\scrF_t]
 \leq\scrL_t-h_t\norm{\scrG_{\gamma_t}^\eta(w^t)}^2+\frac{\gamma_t\sigma_t^2}{2},
\end{equation}
and the initial step satisfies
\begin{equation}\label{eq:SPIDERinitialenergy}
\Ex\scrL_1\leq\Psi^\eta(w^0)-h_0\norm{\scrG_{\gamma_0}^\eta(w^0)}^2+\frac{\gamma_0\sigma_0^2}{2\theta}.
\end{equation}
\end{proposition}

\begin{proof}
\emph{Step 1: a pathwise estimate for all $t\geq0$.}
We apply \cref{lem:one-step} with $(w,V,\gamma,w^{+})=(w^t,V^t,\gamma_t,w^{t+1})$ and replace $\lip_1(F^\eta)$ by $L_\eta$. Using $\norm{\hat w-w}=\gamma_t\norm{\scrG^\eta_{\gamma_t}(w^t)}$ and $V^t-\bB\nabla F^\eta(w^t)=e_t$,
\[
\Psi^\eta(w^{t+1})\leq\Psi^\eta(w^t)-h_t\norm{\scrG^\eta_{\gamma_t}(w^t)}^2+\Big(\frac{L_\eta}{2}-\frac1{2\gamma_t}\Big)\norm{w^{t+1}-w^t}^2+\frac{\gamma_t}{2}\norm{e_t}_*^2 .
\]
Adding the memory terms $a_{t+1}\norm{e_t}_*^2+a_{t+1}A\norm{w^{t+1}-w^t}^2$ of $\scrL_{t+1}$ and using $\gamma_t/2+a_{t+1}=\gamma_t/(2\theta)$, we obtain
\begin{equation}\label{eq:SPIDERpathwise}
\scrL_{t+1}\leq\Psi^\eta(w^t)-h_t\norm{\scrG^\eta_{\gamma_t}(w^t)}^2+\frac{\gamma_t}{2\theta}\norm{e_t}_*^2+q_t\norm{w^{t+1}-w^t}^2,
\end{equation}
with
\[
q_t:=\frac{L_\eta}2-\frac1{2\gamma_t}+\frac{\gamma_t(1-\theta)A}{2\theta}.
\]
By \eqref{eq:SPIDERstepsize}, $\gamma_tq_t=\frac{\gamma_tL_\eta}{2}-\frac12+\frac{\gamma_t^2(1-\theta)A}{2\theta}\leq\frac18-\frac12+\frac38=0$, so the last term in \eqref{eq:SPIDERpathwise} can be dropped.

\emph{Step 2: the recursion for $t\geq1$.}
The point $w^t$ is $\scrF_t$-measurable, and so is $\scrG^\eta_{\gamma_t}(w^t)$. Taking conditional expectations in \eqref{eq:SPIDERpathwise} and applying \cref{lem:LSARAH_bound},
\[
\Ex[\scrL_{t+1}\mid\scrF_t]\leq\Psi^\eta(w^t)-h_t\norm{\scrG^\eta_{\gamma_t}(w^t)}^2
+\frac{\gamma_t(1-\theta)}{2\theta}\Big(\norm{e_{t-1}}_*^2+A\norm{w^t-w^{t-1}}^2\Big)+\frac{\gamma_t\sigma_t^2}{2}.
\]
Since $\gamma_t\leq\gamma_{t-1}$, the coefficient $\gamma_t(1-\theta)/(2\theta)$ is at most $a_t$, which gives \eqref{eq:SPIDER-Recursion}.

\emph{Step 3: the initial step.}
For $t=0$, the point $w^0$ is deterministic and $\Ex\norm{e_0}_*^2\leq\sigma_0^2$ by \cref{lem:LSARAH_bound}. Taking expectations in \eqref{eq:SPIDERpathwise} with $t=0$ yields \eqref{eq:SPIDERinitialenergy}.
\end{proof}

\begin{remark}
The energy $\scrL_t$ contains the \emph{previous} error $e_{t-1}$ rather than $e_t$, because $e_{t-1}$ is $\scrF_t$-measurable, whereas $e_t$ depends on the random draws of iteration $t$. This allows the recursion \eqref{eq:SPIDER-Recursion} to be stated conditionally on $\scrF_t$. The initial snapshot error enters with weight $\gamma_0/(2\theta)$ instead of $\gamma_0/2$, since it is not preceded by a Bernoulli refresh.
\end{remark}

\begin{proposition}\label{prop:SPIDERgap}
Let the output index $\kappa$ be drawn independently of all other random variables with
\begin{equation}\label{eq:output_law}
\Pr(\kappa=t)=\frac{h_t}{\sum_{s=0}^{T-1}h_s},\qquad 0\leq t<T,
\end{equation}
and set $W_\kappa:=w^\kappa$ and $\gamma_\kappa:=\gamma_t$ on $\{\kappa=t\}$. Then
\begin{equation}\label{eq:Gap-SPIDER}
\Ex\norm{\scrG_{\gamma_\kappa}^\eta(W_\kappa)}^2
 \leq\frac{D_\eta+\gamma_0\sigma_0^2/(2\theta)+\sum_{t=1}^{T-1}\gamma_t\sigma_t^2/2}
          {\sum_{t=0}^{T-1}h_t}.
\end{equation}
\end{proposition}

\begin{proof}
Taking total expectations in \eqref{eq:SPIDER-Recursion} and summing over $t=1,\ldots,T-1$ gives
\[
\Ex\scrL_T\leq\Ex\scrL_1-\sum_{t=1}^{T-1}h_t\,\Ex\norm{\scrG^\eta_{\gamma_t}(w^t)}^2+\sum_{t=1}^{T-1}\frac{\gamma_t\sigma_t^2}{2}.
\]
This also holds for $T=1$, with empty sums. Inserting \eqref{eq:SPIDERinitialenergy} and using $\scrL_T\geq\Psi^\eta(w^T)\geq\Psi^\eta_{\Opt}$ (since $a_T\geq0$), we obtain
\[
\sum_{t=0}^{T-1}h_t\,\Ex\norm{\scrG^\eta_{\gamma_t}(w^t)}^2\leq\Psi^\eta(w^0)-\Psi^\eta_{\Opt}+\frac{\gamma_0\sigma_0^2}{2\theta}+\sum_{t=1}^{T-1}\frac{\gamma_t\sigma_t^2}{2}.
\]
By \cref{lem:OptBound}, $\Psi^\eta(w^0)-\Psi^\eta_{\Opt}\leq D_\eta$. Since $\kappa$ is independent of the iterates, $\Ex\norm{\scrG_{\gamma_\kappa}^\eta(W_\kappa)}^2=\sum_{t=0}^{T-1}\Pr(\kappa=t)\,\Ex\norm{\scrG^\eta_{\gamma_t}(w^t)}^2$, and \eqref{eq:output_law} yields \eqref{eq:Gap-SPIDER}.
\end{proof}

\subsubsection{Query complexity}

\begin{theorem}[Complexity of $\BiLZOSPIDER$]\label{thm:SPIDERcomplexity}
Let $\eps>0$, let $1\leq m\leq d$ and $1\leq b\leq N$ be integers, $\theta\in(0,1)$, and let $\gamma>0$ be a constant step size satisfying \eqref{eq:SPIDERstepsize}. Run Algorithm~\ref{alg:BilSpider} with $\gamma_t\equiv\gamma$, $S_t\equiv S$ and
\[
S=\left\lceil\frac{16dL^2}{m\eps^2}\right\rceil,\qquad
T=\max\left\{\left\lceil\frac1\theta\right\rceil,\left\lceil\frac{8D_\eta}{\gamma\eps^2}\right\rceil \right\}.
\]
Then the output satisfies $\Ex\norm{\scrG_\gamma^\eta(W_\kappa)}^2\leq\eps^2$, and the expected total number of function evaluations, including the initial snapshot, is at most
\begin{equation}\label{eq:compl-SPIDER}
\mathrm{Compl}_{\mathrm{SPIDER}}\leq2m\Big[S+(T-1)\big(\theta S+2(1-\theta)b\big)\Big].
\end{equation}
\end{theorem}

\begin{proof}
Since $\gamma L_\eta\leq1/4$, we have $h_t=h\geq\gamma/4$, and the output law \eqref{eq:output_law} is uniform. With $\sigma^2:=2dL^2/(mS)$, \cref{prop:SPIDERgap} gives
\begin{equation}\label{eq:SPIDERconstantgap}
\Ex\norm{\scrG_\gamma^\eta(W_\kappa)}^2
\leq\frac{D_\eta+\frac{\gamma\sigma^2}{2\theta}+(T-1)\frac{\gamma\sigma^2}{2}}{Th}
\leq\frac{4D_\eta}{T\gamma}+2\sigma^2\Big(\frac1{\theta T}+\frac{T-1}{T}\Big).
\end{equation}
Since $T\geq1/\theta$, the bracket is at most $2$, so the second term is at most $4\sigma^2\leq\eps^2/2$ by the choice of $S$. The choice of $T$ makes the first term at most $\eps^2/2$.
For the query count, recall that one estimator requires $2m$ function evaluations and one paired difference $4m$. The initial snapshot costs $2mS$. In each of the iterations $t=1,\ldots,T-1$, a refresh costing $2mS$ occurs with probability $\theta$, and otherwise a recursive step costing $4mb$ is performed. Taking expectations gives \eqref{eq:compl-SPIDER}.
\end{proof}

As for $\BiLZOSVRG$, the theorem holds for every $N\geq1$, and the snapshot size $S$ may exceed $N$.

\begin{corollary}[Explicit parameters]\label{cor:SPIDERrates}
Let $0<\eps\leq L$ and choose
\[
m=d,\qquad b=\min\Big\{N,\Big\lceil\frac{L}{\eps}\Big\rceil\Big\},\qquad
\theta=\frac1{b+1},\qquad \gamma=\frac{\eta}{4cL\sqrt d},
\]
together with $S$ and $T$ as in \cref{thm:SPIDERcomplexity}. Then these parameters are admissible, and:
\begin{enumerate}[label=(\alph*)]
\item if $L/\eps\leq N$ (enough data), then
$\mathrm{Compl}_{\mathrm{SPIDER}}=O\Big(\dfrac{dL^2}{\eps^2}+\dfrac{D_\eta L^2d^{3/2}}{\eta\,\eps^3}\Big)$;
\item if $N<L/\eps$ (few data), then
$\mathrm{Compl}_{\mathrm{SPIDER}}=O\Big(\dfrac{dL^2}{\eps^2}+\dfrac{D_\eta L^3d^{3/2}}{N\,\eta\,\eps^4}\Big)$.
\end{enumerate}
\end{corollary}

\begin{proof}
\emph{Admissibility.} Clearly $1\leq b\leq N$. By definition, $\gamma=1/(4L_\eta)$. With $m=d$ we have $A=dL^2/(\eta^2b)$, and $(1-\theta)/\theta=b$. Hence $\gamma^2A(1-\theta)/\theta=1/(16c^2)\leq3/4$, which is the second condition in \eqref{eq:SPIDERstepsize}.

\emph{Complexity.} With $m=d$ and $\eps\leq L$, we have $S\leq17L^2/\eps^2$. Moreover, $\lceil1/\theta\rceil=b+1$, so $T\leq b+2+32cD_\eta L\sqrt d/(\eta\eps^2)$. With $\theta S\leq S/(b+1)$, \eqref{eq:compl-SPIDER} is of order
\[
d\Big[\frac{L^2}{\eps^2}+\Big(b+\frac{D_\eta L\sqrt d}{\eta\eps^2}\Big)\Big(\frac{L^2}{b\,\eps^2}+b\Big)\Big].
\]
In case (a), $b\asymp L/\eps$, so both $L^2/(b\eps^2)$ and $b$ are of order $L/\eps$, and the expression is of order $d\big[\frac{L^2}{\eps^2}+\frac{D_\eta\sqrt dL^2}{\eta\eps^3}\big]$.
In case (b), $b=N<L/\eps$, hence $b\leq L^2/(b\eps^2)$, and the expression is of order $d\big[\frac{L^2}{\eps^2}+\frac{D_\eta L\sqrt d}{\eta\eps^2}\cdot\frac{L^2}{N\eps^2}\big]$.
\end{proof}

\begin{remark}[Oracle model]
One query is one evaluation of a component $f_i$, i.e., one lower-level reconstruction. The bounds above assume exact reconstructions and do not include the cost of computing them; inexact reconstructions and the resulting lower-level work are treated in \cref{sec:inexact}. The postprocessing of \cref{sec:goldstein} adds the cost of one further snapshot.
\end{remark}

\begin{remark}[Relation to SARAH]
$\BiLZOSPIDER$ uses the recursive estimator of SARAH \cite{nguyen2017sarah} and its proximal variant \cite{Pham:2020ProxSARAH}, but differs in three respects. (i) The estimator is refreshed with probability $\theta$ rather than after a fixed number of inner steps, as in PAGE \cite{Li:2021PAGE}; this removes the inner loop length as a parameter. (ii) Component gradients are replaced by zeroth-order estimates of $\nabla f_i^\eta$, so that the method only requires function values of possibly nonsmooth components; the mean-squared smoothness needed for the recursion is provided by the smoothing, with constant $A\propto\eta^{-2}$, instead of being assumed. (iii) A refresh cannot compute an exact gradient: even a sweep over all $N$ components leaves the directional noise (\cref{lem:incrementvariance}). Our snapshots are therefore Monte Carlo averages of size $S$, and the bounds do not exhibit the $O(N+\sqrt N\eps^{-2})$ finite-sum complexity of SARAH-type methods for smooth problems. On the other hand, the cost of a refresh is independent of $N$, which matters when each component evaluation requires a lower-level solve and $N$ is large. In the regime of \cref{cor:SPIDERrates}(a), the resulting $\eps^{-3}$ dependence matches that of SARAH-type methods for stochastic (online) problems and improves on the $\eps^{-10/3}$ of $\BiLZOSVRG$ (\cref{cor:SVRGrates}). Moreover, \cref{sec:inexact} shows that the method tolerates inexact function values with explicitly controlled accuracy.
\end{remark}

\begin{remark}[Why central differences]\label{rem:centraldifferences}
The one-sided (forward) estimator with coordinates $\frac{d}{m\eta}[f_i(w+\eta u^{(\ell)})-f_i(w)]$ has the same mean $\bB\nabla f_i^\eta(w)$ and costs $m+1$ instead of $2m$ queries. Its second moment, however, cannot be bounded better than $d^2L_i^2/m$ under Lipschitz continuity alone: for $f_i(x)=\norm{x}$ and $w=0$, every coordinate equals $d/m$, so its squared norm is exactly $d^2/m$. The reason is the offset $\Ex f_i(w+\eta u)-f_i(w)$, which can be of order $L_i\eta$. The central differences $\Delta_i(w,\cdot)$ are odd functions of the direction and have no such offset, which gives the factor $1/(d-1)$ in \cref{prop:Factsg}(ii). Moreover, the paired forward increment involves four function values with the common offsets $f_i(x)$, $f_i(y)$, and its constant is $4d^2L_i^2/(m\eta^2)$, four times that of \cref{prop:Factsg}(iii). Repeating the analysis with the forward constants $\sigma_t^2=d^2L^2/(mS_t)$ and $A=4d^2L^2/(\eta^2mb)$ yields the dimension factors $d^{13/6}$ in \cref{cor:SVRGrates}(a) and $d^2$ in \cref{cor:SPIDERrates}(a), instead of $d^{3/2}$; the factor $2$ in the query count is immaterial. Two caveats apply. First, this compares upper bounds; we have no lower bound showing that the forward estimator needs the larger budget, and the worst case requires a kink of full strength within distance $\eta$ of the iterate. Second, the factor $d^{3/2}$ remains above the linear dependence of \cite{kornowski2024algorithm}.
\end{remark}

\section{Goldstein stationarity}
\label{sec:goldstein}
We now convert the guarantees for the smoothed gradient mapping into a stationarity statement for the original problem \eqref{eq:Psi}. Only $F$ is smoothed, while $R$ may be extended-valued, e.g., the indicator of a closed convex constraint set. We therefore combine the Goldstein subdifferential of $F$ with the convex subdifferential of $R$.

\begin{definition}[Composite Goldstein stationarity]\label{def:compositeGoldstein}
Let $\delta,\eps>0$. A random point $Z$ with values in $\dom(R)$ is an expected $(\delta,\eps)$-composite Goldstein stationary point of \eqref{eq:Psi} if
\begin{equation}\label{eq:compositeGoldstein}
\Ex\Big[\dist\big(0,\partial_\delta F(Z)+\partial R(Z)\big)^2\Big]\leq\eps^2,
\end{equation}
where the distance is measured in $\norm{\cdot}_*$, with the convention $\dist(0,\emptyset)=+\infty$.
\end{definition}

For $R=0$, this is expected Goldstein stationarity of $F$. As $\delta\downarrow0$, the sets $\partial_\delta F(z)$ decrease to $\partial_CF(z)$ by the upper semicontinuity of $\partial_CF$, so \eqref{eq:compositeGoldstein} approximates the usual stationarity condition $0\in\partial_CF(z)+\partial R(z)$ for composite problems. Since the guarantee holds in expectation, Markov's inequality yields $\dist\big(0,\partial_\delta F(Z)+\partial R(Z)\big)\leq\eps/\sqrt p$ with probability at least $1-p$ for every $p\in(0,1)$.

\begin{remark}[Relation to gradient-mapping criteria]\label{rem:GGSP}
For $z\in\dom(R)$, $g\in\setE^*$ and $\gamma>0$, the gradient mapping satisfies
\begin{equation}\label{eq:GammaBound}
\norm{\Gamma_\gamma(z,g)}\leq\dist\big(0,g+\partial R(z)\big).
\end{equation}
Indeed, let $s=g+v$ with $v\in\partial R(z)$ and set $z^+:=z-\gamma\Gamma_\gamma(z,g)$. Optimality of the proximal step gives $\bB\Gamma_\gamma(z,g)-g\in\partial R(z^+)$. By monotonicity of $\partial R$,
\[
\inner{\bB\Gamma_\gamma(z,g)-g-v,\;z^+-z}\geq0,
\quad\text{i.e.}\quad
\norm{\Gamma_\gamma(z,g)}^2\leq\inner{s,\Gamma_\gamma(z,g)}\leq\norm{s}_*\norm{\Gamma_\gamma(z,g)},
\]
where we used $z^+-z=-\gamma\Gamma_\gamma(z,g)$ and $\inner{\bB x,x}=\norm{x}^2$. Taking the infimum over $v\in\partial R(z)$ proves \eqref{eq:GammaBound}. Minimizing over $g\in\partial_\delta F(z)$, it follows that \eqref{eq:compositeGoldstein} implies  \[
\Ex\Big[\min_{g\in\partial_\delta F(Z)}\norm{\Gamma_\gamma(Z,g)}^2\Big]\leq\eps^2
\qquad\text{for every }\gamma>0.
\]
This is the generalized Goldstein stationarity used for constrained problems in \cite{Liu:2024ZOconstrained}. Thus \eqref{eq:compositeGoldstein} is at least as strong as that criterion.
\end{remark}

\subsection{Independent postprocessing}

Let $W_\kappa$ be the output of Algorithm~\ref{alg:LSVRG} or Algorithm~\ref{alg:BilSpider}, and let $\lambda:=\gamma_\kappa$ be the step size of the selected iteration. Since the step sizes are deterministic and bounded by $\gamma_0$, we have $0<\lambda\leq\gamma_0$ and $\lambda L_\eta\leq1/4$ by \eqref{eq:SVRGstepsize} or \eqref{eq:SPIDERstepsize}. We draw $Q\geq1$ indices $J_1,\ldots,J_Q$ uniformly from $[N]$ with replacement and frames $\bP_1,\ldots,\bP_Q$ of size $m$ from Algorithm~\ref{alg:Sampling}, all independent of each other, of the optimization history and of $\kappa$, and set
\begin{equation}\label{eq:postprocess}
\widehat v:=\frac1Q\sum_{s=1}^Q g_{J_s}^\eta(W_\kappa,\bP_s),\qquad
\widehat W:=\prox_{\lambda R}\big(W_\kappa-\lambda\bB^{-1}\widehat v\big).
\end{equation}

Applying \cref{lem:Snapshot-SVRG} conditionally on $\sigma(\text{history},\kappa)$, with respect to which $W_\kappa$ and $\lambda$ are measurable, the error $e:=\widehat v-\bB\nabla F^\eta(W_\kappa)$ satisfies
\begin{equation}\label{eq:postprocessvariance}
\Ex\big[\norm{e}_*^2\mid W_\kappa,\lambda\big]\leq\tau^2:=\frac{2dL^2}{mQ}.
\end{equation}
This error does not vanish as $\eta\to0$, but it is controlled by the number $Q$ of samples.

\begin{proposition}[Goldstein conversion]\label{prop:Goldsteinconversion}
Suppose that $\Ex\norm{\scrG_\lambda^\eta(W_\kappa)}^2\leq a^2$. Then $\widehat W\in\dom(R)$ and
\begin{align}
\Ex\Big[\dist\big(0,\partial_\eta F(\widehat W)+\partial R(\widehat W)\big)^2\Big]
 &\leq4a^2+12\tau^2,\label{eq:Goldsteinresidual}\\
\Ex\norm{W_\kappa-\widehat W}^2
 &\leq2\gamma_0^2\,(a^2+\tau^2).\label{eq:Goldsteindisplacement}
\end{align}
\end{proposition}

\begin{proof}
Write $W:=W_\kappa$ and $\Gamma:=\Gamma_\lambda(W,\widehat v)$, so that $\widehat W=W-\lambda\Gamma$. Clearly $\widehat W\in\dom(R)$.

\emph{Step 1: a residual in the composite Goldstein set.} The optimality condition of the proximal step in \eqref{eq:postprocess} reads $\bB\Gamma-\widehat v\in\partial R(\widehat W)$. Since $F$ is $\lip_0(F)$-Lipschitz, \cref{prop:Goldstein} applies to $F$ in place of $f_i$ and gives $\bB\nabla F^\eta(\widehat W)\in\partial_\eta F(\widehat W)$. Hence
\[
r:=\bB\Gamma-\widehat v+\bB\nabla F^\eta(\widehat W)\in\partial R(\widehat W)+\partial_\eta F(\widehat W),
\qquad
\dist\big(0,\partial_\eta F(\widehat W)+\partial R(\widehat W)\big)\leq\norm{r}_* .
\]

\emph{Step 2: bounding $r$.} Inserting $\widehat v=\bB\nabla F^\eta(W)+e$,
\[
r=\bB\Gamma-e+\big(\bB\nabla F^\eta(\widehat W)-\bB\nabla F^\eta(W)\big).
\]
Using $\norm{\bB\Gamma}_*=\norm{\Gamma}$, the Lipschitz continuity of $\nabla F^\eta$ with constant $L_\eta$, and $\norm{\widehat W-W}=\lambda\norm{\Gamma}$, we get
\[
\norm{r}_*\leq(1+\lambda L_\eta)\norm{\Gamma}+\norm{e}_* .
\]
By \eqref{eq:GandGamma}, $\norm{\Gamma}\leq\norm{\scrG^\eta_\lambda(W)}+\norm{e}_*$, and therefore
\[
\norm{r}_*\leq(1+\lambda L_\eta)\norm{\scrG^\eta_\lambda(W)}+(2+\lambda L_\eta)\norm{e}_* .
\]

\emph{Step 3: expectations.} Since $\lambda L_\eta\leq1/4$ and $(x+y)^2\leq2x^2+2y^2$,
\[
\norm{r}_*^2\leq2\Big(\frac54\Big)^2\norm{\scrG^\eta_\lambda(W)}^2+2\Big(\frac94\Big)^2\norm{e}_*^2
\leq4\norm{\scrG^\eta_\lambda(W)}^2+12\norm{e}_*^2 .
\]
Taking expectations and using $\Ex\norm{e}_*^2=\Ex\big[\Ex[\norm{e}_*^2\mid W,\lambda]\big]\leq\tau^2$ by \eqref{eq:postprocessvariance} proves \eqref{eq:Goldsteinresidual}.
Finally, $\norm{W-\widehat W}^2=\lambda^2\norm{\Gamma}^2\leq2\gamma_0^2\big(\norm{\scrG^\eta_\lambda(W)}^2+\norm{e}_*^2\big)$, and taking expectations gives \eqref{eq:Goldsteindisplacement}.
\end{proof}

\begin{corollary}\label{cor:Goldsteincomplexity}
Run $\BiLZOSVRG$ or $\BiLZOSPIDER$ with the parameters of \cref{thm:SVRGcomplexity} or \cref{thm:SPIDERcomplexity} for the tolerance $\eps/\sqrt8$, and postprocess with
\[
Q=\left\lceil\frac{48dL^2}{m\eps^2}\right\rceil .
\]
Then $\widehat W$ is an expected $(\eta,\eps)$-composite Goldstein stationary point, and $\Ex\norm{W_\kappa-\widehat W}^2\leq\gamma_0^2\eps^2/3$. The postprocessing requires $2mQ$ additional function evaluations.
\end{corollary}

\begin{proof}
The theorems give $a^2\leq\eps^2/8$, and the choice of $Q$ gives $\tau^2\leq\eps^2/24$. By \cref{prop:Goldsteinconversion}, the expected squared residual is at most $4\cdot\frac{\eps^2}8+12\cdot\frac{\eps^2}{24}=\eps^2$, and $\Ex\norm{W_\kappa-\widehat W}^2\leq2\gamma_0^2\big(\frac{\eps^2}8+\frac{\eps^2}{24}\big)=\frac{\gamma_0^2\eps^2}{3}$.
\end{proof}



\section{Inexact lower-level reconstruction}
\label{sec:inexact}
Throughout this section, the exact reconstructions $h_i(w):=h(Y_i,w)$ still define the objective $F$, but now we assume that the algorithms have access only to inexact implementations of them. The proximal operator of $R$ remains exact. We do not assume that the approximate reconstructions are differentiable or Lipschitz continuous in $w$. All queries lie in the set $\setW_\eta:=\dom(R)+\eta\ball$, since the iterates lie in $\dom(R)$ and the perturbations have length at most $\eta$.

\subsection{An inexact reconstruction oracle}

Following \cite{Staudigl:2025aa}, we measure the accuracy of the lower-level solver by a moment bound on the reconstruction error, averaged over the training sample.

\begin{definition}[Inexact reconstruction oracle]\label{def:inexactreconstruction}
Let $\beta\geq0$ and let $\scrH$ be the history before a new index and frame are drawn. An \emph{oracle with accuracy $\beta$} is a measurable map $(i,w,\zeta)\mapsto\widehat h_i(w;\zeta)\in\setX$, where $\zeta$ denotes the randomness of the solver, such that, conditionally on $\scrH$, $\zeta$ is independent of the index and frame drawn next, and
\begin{equation}\label{eq:reconstructioncontract}
\frac1N\sum_{i=1}^N\Ex\Big[\norm{\widehat h_i(w;\zeta)-h_i(w)}_{\setX}^2\,\Big|\,\scrH\Big]\leq\beta^2\qquad\text{for all }w\in\setW_\eta .
\end{equation}
\end{definition}

The map $\widehat h_i$ may depend on $\scrH$, so solvers may use warm starts from previous iterations. By Jensen's inequality, the $L^p$ accuracy bound of \cite{Staudigl:2025aa} with $p\geq2$ implies \eqref{eq:reconstructioncontract}. A simple sufficient condition is a certified bound $\norm{\widehat h_i(w;\zeta)-h_i(w)}_{\setX}\leq\beta$ at every queried pair $(i,w)$; see \cref{sec:inexact-work} for computable certificates. Note that \eqref{eq:reconstructioncontract} must hold uniformly in $w\in\setW_\eta$, because the query points are chosen adaptively.

Let $a_i:=\lip_0(f;x_i)$ and $C_f:=\max_ia_i$. The inexact loss values and gradient estimators are
\begin{equation}\label{eq:inexactloss}
\widehat f_i(w):=f\big(\widehat h_i(w;\zeta),x_i\big),\qquad
\widehat {g_i^{\eta}}(w,\bU):=\frac d{2m\eta}\sum_{\ell=1}^m\big[\widehat f_i(w+\eta u^{(\ell)})-\widehat f_i(w-\eta u^{(\ell)})\big]\bB u^{(\ell)} ,
\end{equation}
where each function value is obtained from a call to an oracle with the prescribed accuracy. The errors may be biased and correlated across calls. As in the exact case, the same frame is used at both points of an increment. If the accuracy changes between iterations, both points of an increment are evaluated with the current accuracy.

\begin{lemma}[Propagation of reconstruction errors]\label{lem:inexactframe}
Let $w$ with $w+\eta\ball\subseteq\setW_\eta$ be $\scrH$-measurable, let $I$ be uniform on $[N]$, and let $\bU$ be a frame, both independent of $\scrH$ and of the solver randomness. If all function values are computed by oracles with accuracy $\beta$, then
\begin{equation}\label{eq:inexactq}
\Ex\Big[\norm{\widehat {g_I^{\eta}}(w,\bU)-g_I^\eta(w,\bU)}_*^2\,\Big|\,\scrH\Big]\leq q(\beta)^2,\qquad q(\beta):=\frac{dC_f\beta}{\sqrt m\,\eta}.
\end{equation}
The same bound holds for the average over a snapshot or over a uniform inner batch. For a paired increment between two such points, the perturbation has conditional root mean square at most $2q(\beta)$.
\end{lemma}

\begin{proof}
\emph{Step 1: errors in function values.} Let $e_i(w'):=\widehat f_i(w')-f_i(w')$. Since $f(\cdot,X_i)$ is $a_i$-Lipschitz, $\abs{e_i(w')}\leq C_f\norm{\widehat h_i(w';\zeta)-h_i(w')}_{\setX}$. Let $w'$ be measurable with respect to $\sigma(\scrH,\bU)$ with values in $\setW_\eta$, such as $w\pm\eta u^{(\ell)}$. Since $\zeta$ is independent of $\bU$ given $\scrH$, we may freeze $w'$ and apply \eqref{eq:reconstructioncontract}:
\[
\frac1N\sum_{i=1}^N\Ex\big[\abs{e_i(w')}^2\mid\scrH,\bU\big]\leq C_f^2\beta^2 .
\]

\emph{Step 2: one estimator.} By orthonormality of the frame,
\begin{align*}
\norm{\widehat {g_i^{\eta}}(w,\bU)-g_i^\eta(w,\bU)}_*^2&=\Big(\frac d{2m\eta}\Big)^2\sum_{\ell=1}^m\abs{e_i(w+\eta u^{(\ell)})-e_i(w-\eta u^{(\ell)})}^2\\
&\leq\Big(\frac d{2m\eta}\Big)^2\sum_{\ell=1}^m2\Big(\abs{e_i(w+\eta u^{(\ell)})}^2+\abs{e_i(w-\eta u^{(\ell)})}^2\Big).
\end{align*}
Since $I$ is uniform and independent of $\scrH$, $\bU$ and $\zeta$, averaging over $I$ and applying Step~1 to each of the $2m$ terms gives
\[
\Ex\Big[\norm{\widehat {g_I^{\eta}}(w,\bU)-g_I^\eta(w,\bU)}_*^2\,\Big|\,\scrH\Big]\leq\Big(\frac d{2m\eta}\Big)^2\cdot m\cdot4C_f^2\beta^2=q(\beta)^2 .
\]

\emph{Step 3: averages.} For an average of $n$ estimators, Jensen's inequality gives $\norm{\frac1n\sum_sX_s}_*^2\leq\frac1n\sum_s\norm{X_s}_*^2$. For a snapshot, each index is uniform, so each term satisfies the bound of Step~2. For a uniform inner batch $\scrB$, independent of everything else, we have $\Ex[\frac1b\sum_{i\in\scrB}Y_i]=\frac1N\sum_{i=1}^N\Ex Y_i$ for any nonnegative $Y_i$, since $\Pr(i\in\scrB)=b/N$; this reduces the batch average to the case of a uniform index.

\emph{Step 4: increments.} The perturbation of a paired increment is the difference of the perturbations of two estimators at $x$ and $y$. By the triangle inequality in $L^2$, its conditional root mean square is at most $q(\beta)+q(\beta)=2q(\beta)$.
\end{proof}

The bound \eqref{eq:inexactq} has two features. First, it scales with $\eta^{-1}$: a smaller smoothing radius requires a more accurate lower-level solution. Second, it does not decrease with the batch size $S$ or $b$, because the reconstruction errors may be biased; averaging does not cancel them.

\subsection{Inexact SVRG}

We run Algorithm~\ref{alg:LSVRG} with every estimator replaced by its inexact version \eqref{eq:inexactloss}. In epoch $t$, the snapshot is computed with accuracy $\beta_t^{\rm s}$, and the inner increment of iteration $k$ with accuracy $\beta_{t,k}^{\rm i}$. These accuracies are deterministic, and we set
\[
B_{t,k}:=\big(q(\beta_t^{\rm s})+2q(\beta_{t,k}^{\rm i})\big)^2 .
\]
The constants $A$, $L_\eta$ and $\sigma_t^2$ refer to the exact functions $f_i$ as before. We denote the inexact snapshot and estimator by $\widehat {v^t}$ and $\widehat V_{k+1}^t$; the iterates $w_k^t$ are those generated with the inexact estimators.

\begin{proposition}\label{prop:inexactSVRG}
Under \eqref{eq:SVRGstepsize} and with the output law \eqref{eq:kappadistr}, the inexact iterates satisfy
\begin{equation}\label{eq:inexactSVRGgap}
\Ex\norm{\scrG_{\gamma_\kappa}^\eta(W_\kappa)}^2
 \leq\frac{D_\eta+\sum_{t=0}^{T-1}\sum_{k=0}^{K-1}\gamma_k\big(\sigma_t^2+B_{t,k}\big)}
          {T\sum_{k=0}^{K-1}h_k}.
\end{equation}
\end{proposition}

\begin{proof}
\emph{Step 1: exact comparison estimators.} Let $v^t$ and $V_{k+1}^t$ be the snapshot and estimator obtained from \eqref{eq:SVRG-Snapshot} and \eqref{eq:V-SVRG} with \emph{exact} function values, but with the same indices, batches, frames and base points $w_0^t$, $w_k^t$ as the algorithm. These are only used in the analysis. Since the base points lie in $\dom(R)$, all perturbed points lie in $\setW_\eta$. By \cref{lem:inexactframe}, the perturbation $r_{t,k}:=\widehat V_{k+1}^t-V_{k+1}^t$ consists of a snapshot perturbation with root mean square at most $q(\beta_t^{\rm s})$ and an increment perturbation with root mean square at most $2q(\beta_{t,k}^{\rm i})$. By the triangle inequality in $L^2$, $\Ex\norm{r_{t,k}}_*^2\leq B_{t,k}$.

\emph{Step 2: estimator error.} The exact estimator error splits into the snapshot error and the centered increment, as in the proof of \cref{prop:Variancebound}. The increment is drawn independently of $\scrF_k^t$, which now also contains the past solver randomness, so the cross term vanishes, and \cref{lem:Snapshot-SVRG} together with \eqref{eq:incrementbound} gives
\[
\Ex\norm{V_{k+1}^t-\bB\nabla F^\eta(w_k^t)}_*^2\leq\sigma_t^2+A\,\Ex\norm{w_k^t-w_0^t}^2 .
\]
With $\norm{x+y}_*^2\leq2\norm{x}_*^2+2\norm{y}_*^2$ and Step~1,
\[
\Ex\norm{\widehat V_{k+1}^t-\bB\nabla F^\eta(w_k^t)}_*^2\leq2\sigma_t^2+2A\,\Ex\norm{w_k^t-w_0^t}^2+2B_{t,k}.
\]

\emph{Step 3: Lyapunov argument.} \cref{lem:one-step} holds pathwise for any $V$, in particular for $\widehat V_{k+1}^t$. Taking total expectations and inserting Step~2,
\begin{align*}
\Ex\Psi^\eta(w_{k+1}^t)\leq{}&\Ex\Psi^\eta(w_k^t)-h_k\Ex\norm{\scrG^\eta_{\gamma_k}(w_k^t)}^2+\Big(\frac{L_\eta}2-\frac1{2\gamma_k}\Big)\Ex\norm{w_{k+1}^t-w_k^t}^2\\
&+A\gamma_k\Ex\norm{w_k^t-w_0^t}^2+\gamma_k\big(\sigma_t^2+B_{t,k}\big).
\end{align*}
This is the total-expectation form of the estimate in the proof of \cref{lem:lyapunov-SVRG}, with the additional term $\gamma_kB_{t,k}$. Since $c_k$ is deterministic, the same Young inequality for $\norm{w_{k+1}^t-w_0^t}^2$ and the choice of $c_k$ give
\[
\Ex\scrL^\eta_{t,k+1}\leq\Ex\scrL^\eta_{t,k}-h_k\Ex\norm{\scrG^\eta_{\gamma_k}(w_k^t)}^2+\gamma_k\big(\sigma_t^2+B_{t,k}\big),
\]
where the displacement term has been dropped by \eqref{eq:SVRGstepsize}. Summing over $k$ and $t$ and using the output law exactly as in the proof of \cref{prop:SVRGgap} yields \eqref{eq:inexactSVRGgap}.
\end{proof}

\begin{corollary}\label{cor:inexactSVRG}
Let $S_t\equiv S$, $\beta_t^{\rm s}=\beta_{t,k}^{\rm i}\equiv\beta$ and $\gamma_k\equiv\gamma$ satisfy \eqref{eq:SVRGstepsize}. Then
\begin{equation}\label{eq:inexactSVRGconstant}
\Ex\norm{\scrG_\gamma^\eta(W_\kappa)}^2\leq\frac{4D_\eta}{TK\gamma}+\frac{8dL^2}{mS}+36\,q(\beta)^2 .
\end{equation}
In particular, $\Ex\norm{\scrG_\gamma^\eta(W_\kappa)}^2\leq\eps^2$ if $m,b,K,\gamma$ are chosen as in \cref{thm:SVRGcomplexity} and
\begin{equation}\label{eq:inexactSVRGparameters}
S\geq\frac{32dL^2}{m\eps^2},\qquad
T\geq\frac{8D_\eta}{K\gamma\eps^2},\qquad
\beta\leq\frac{\eta\sqrt m\,\eps}{12\,dC_f}.
\end{equation}
The number of oracle calls is at most $2mT(S+2Kb)$, as in \eqref{eq:compl-SVRG}.
\end{corollary}

\begin{proof}
With constant parameters, $h_k\geq\gamma/4$ and $B_{t,k}=(3q(\beta))^2=9q(\beta)^2$, so \eqref{eq:inexactSVRGgap} gives \eqref{eq:inexactSVRGconstant}. Under \eqref{eq:inexactSVRGparameters}, the first term is at most $\eps^2/2$, the second at most $\eps^2/4$, and since $q(\beta)\leq\eps/12$, the third is at most $36\eps^2/144=\eps^2/4$.
\end{proof}

\subsection{Inexact SPIDER}

We run Algorithm~\ref{alg:BilSpider} with every estimator replaced by its inexact version \eqref{eq:inexactloss}, where all oracle calls in iteration $t$ (refresh or increment) use the deterministic accuracy $\beta_t$. Let $\widehat e_t:=\widehat V^t-\bB\nabla F^\eta(w^t)$ and define
\begin{equation}\label{eq:inexactSpiderconstants}
\vartheta:=\frac\theta2,\qquad
\widetilde\sigma_t^2:=4\sigma_t^2+\frac{20\,q(\beta_t)^2}{\theta^2}.
\end{equation}
The parameter $\vartheta$ only appears in the analysis; the algorithm still refreshes with probability $\theta$.

\begin{lemma}\label{lem:inexactSpiderVariance}
For $t\geq1$,
\begin{equation}\label{eq:inexactSpiderVariance}
\Ex\big[\norm{\widehat e_t}_*^2\mid\scrF_t\big]
 \leq(1-\vartheta)\norm{\widehat e_{t-1}}_*^2+(1-\vartheta)A\norm{w^t-w^{t-1}}^2+\vartheta\widetilde\sigma_t^2,
\end{equation}
and $\Ex\norm{\widehat e_0}_*^2\leq2\sigma_0^2+2q(\beta_0)^2\leq\widetilde\sigma_0^2$.
\end{lemma}

\begin{proof}
We use the notation of the proof of \cref{lem:LSARAH_bound}; here $\scrF_t$ also contains the past solver randomness.

\emph{Recursive branch ($z^t=0$).} Here $\widehat e_t=\widehat e_{t-1}+Z_t+P_t$, where $Z_t:=X_t-\bar\mu_t$ is the centered exact increment and $P_t$ its perturbation due to the inexact reconstructions. As in \cref{lem:LSARAH_bound}, $\Ex[Z_t\mid\scrF_{t+1/2}]=0$ and $\Ex[\norm{Z_t}_*^2\mid\scrF_{t+1/2}]\leq A\norm{w^t-w^{t-1}}^2$, and by \cref{lem:inexactframe}, $\Ex[\norm{P_t}_*^2\mid\scrF_{t+1/2}]\leq4q(\beta_t)^2$. Since $P_t$ may be biased and correlated with $Z_t$, we use
$\norm{a+b}_*^2\leq(1+\alpha)\norm{a}_*^2+(1+\alpha^{-1})\norm{b}_*^2$ with $a=\widehat e_{t-1}+Z_t$, $b=P_t$ and $\alpha:=\frac{\theta}{2(1-\theta)}$. Since the cross term in $\norm{a}_*^2$ vanishes as in \cref{lem:LSARAH_bound}, on $\{z^t=0\}$
\[
\Ex\big[\norm{\widehat e_t}_*^2\mid\scrF_{t+1/2}\big]\leq(1+\alpha)\Big(\norm{\widehat e_{t-1}}_*^2+A\norm{w^t-w^{t-1}}^2\Big)+4(1+\alpha^{-1})\,q(\beta_t)^2 .
\]

\emph{Refresh branch ($z^t=1$).} By \cref{lem:Snapshot-SVRG} and \cref{lem:inexactframe}, $\Ex[\norm{\widehat e_t}_*^2\mid\scrF_{t+1/2}]\leq2\sigma_t^2+2q(\beta_t)^2$.

\emph{Averaging over the coin.} Using $\Ex[z^t\mid\scrF_t]=\theta$,
$(1-\theta)(1+\alpha)=1-\vartheta$ and $(1-\theta)(1+\alpha^{-1})=(1-\theta)(2-\theta)/\theta\leq2/\theta$, we obtain \eqref{eq:inexactSpiderVariance}, since the additive terms are bounded by
\[
\frac8\theta\,q(\beta_t)^2+2\theta\sigma_t^2+2\theta\,q(\beta_t)^2\leq2\theta\sigma_t^2+\frac{10}{\theta}\,q(\beta_t)^2=\vartheta\widetilde\sigma_t^2 .
\]
The bound for $\widehat e_0$ follows in the same way as the refresh branch.
\end{proof}

\begin{theorem}\label{thm:inexactSpider}
Let the step sizes be deterministic, nonincreasing and satisfy
\begin{equation}\label{eq:inexactSpiderStep}
0<\gamma_t\leq\min\left\{\frac1{4L_\eta},\ \sqrt{\frac{3\vartheta}{4A(1-\vartheta)}}\right\}.
\end{equation}
With the output law \eqref{eq:output_law},
\begin{equation}\label{eq:inexactSpiderGap}
\Ex\norm{\scrG_{\gamma_\kappa}^\eta(W_\kappa)}^2
 \leq\frac{D_\eta+\gamma_0\widetilde\sigma_0^2/(2\vartheta)+\sum_{t=1}^{T-1}\gamma_t\widetilde\sigma_t^2/2}
          {\sum_{t=0}^{T-1}h_t}.
\end{equation}
\end{theorem}

\begin{proof}
We repeat the proof of \cref{prop:lyap-SPIDER} with $V^t$, $e_t$ and $\theta$ replaced by $\widehat V^t$, $\widehat e_t$ and $\vartheta$, i.e., with the energy
\[
\widehat\scrL_t:=\Psi^\eta(w^t)+\widehat a_t\norm{\widehat e_{t-1}}_*^2+\widehat a_tA\norm{w^t-w^{t-1}}^2,\qquad
\widehat a_t:=\frac{\gamma_{t-1}(1-\vartheta)}{2\vartheta}.
\]
Step~1 only uses \cref{lem:one-step}, which holds for any estimator, and yields \eqref{eq:SPIDERpathwise} with the displacement coefficient
\[
\widehat q_t:=\frac{L_\eta}2-\frac1{2\gamma_t}+\frac{\gamma_t(1-\vartheta)A}{2\vartheta}\leq0,
\]
where nonpositivity follows from \eqref{eq:inexactSpiderStep} exactly as for $q_t$. Steps~2 and~3 use \eqref{eq:inexactSpiderVariance} and $\Ex\norm{\widehat e_0}_*^2\leq\widetilde\sigma_0^2$ in place of \cref{lem:LSARAH_bound}, and give \eqref{eq:SPIDER-Recursion} and \eqref{eq:SPIDERinitialenergy} with $(\theta,\sigma_t^2)$ replaced by $(\vartheta,\widetilde\sigma_t^2)$. The proof of \cref{prop:SPIDERgap} then yields \eqref{eq:inexactSpiderGap}.
\end{proof}

\begin{corollary}\label{cor:inexactSpider}
Let $S_t\equiv S$, $\beta_t\equiv\beta$ and $\gamma_t\equiv\gamma$ satisfy \eqref{eq:inexactSpiderStep}. Then $\Ex\norm{\scrG_\gamma^\eta(W_\kappa)}^2\leq\eps^2$ if
\begin{equation}\label{eq:inexactSpiderParameters}
S\geq\frac{128dL^2}{m\eps^2},\qquad
T\geq\max\Big\{\frac2\theta,\ \frac{8D_\eta}{\gamma\eps^2}\Big\},\qquad
\beta\leq\frac{\eta\sqrt m\,\theta\,\eps}{20\,dC_f}.
\end{equation}
The choices $m=d$, $b=\min\{N,\lceil L/\eps\rceil\}$, $\theta=1/(b+1)$ and $\gamma=\eta/(4cL\sqrt d)$ of \cref{cor:SPIDERrates} satisfy \eqref{eq:inexactSpiderStep}. The expected number of oracle calls is bounded by \eqref{eq:compl-SPIDER}, so the rates of \cref{cor:SPIDERrates} remain valid up to constants.
\end{corollary}

\begin{proof}
As in the proof of \cref{thm:SPIDERcomplexity}, with $\vartheta$ and $\widetilde\sigma^2$ in place of $\theta$ and $\sigma^2$,
\begin{equation}\label{eq:inexactSpiderConstant}
\Ex\norm{\scrG_\gamma^\eta(W_\kappa)}^2\leq\frac{4D_\eta}{T\gamma}+2\widetilde\sigma^2\Big(\frac1{\vartheta T}+\frac{T-1}{T}\Big),\qquad
\widetilde\sigma^2=\frac{8dL^2}{mS}+\frac{20\,q(\beta)^2}{\theta^2}.
\end{equation}
Under \eqref{eq:inexactSpiderParameters}, $q(\beta)\leq\theta\eps/20$, so $\widetilde\sigma^2\leq\eps^2/16+\eps^2/20=9\eps^2/80$. Since $T\geq1/\vartheta$, the second term is at most $4\widetilde\sigma^2<\eps^2/2$; the first term is at most $\eps^2/2$.
For the explicit choices, $(1-\vartheta)/\vartheta=2b+1$ and, as in \cref{cor:SPIDERrates}, $\gamma^2A=1/(16c^2b)$; hence $\gamma^2A(1-\vartheta)/\vartheta=\frac{2b+1}{16c^2b}\leq\frac34$.
\end{proof}

\begin{remark}[Required accuracy]
Compared with \cref{cor:inexactSVRG}, the accuracy required by $\BiLZOSPIDER$ contains the additional factor $\theta$: reconstruction errors may be biased, and in the recursive estimator they accumulate between refreshes. For the explicit parameters with $m=d$ and enough data, this means $\beta=O(\eta\eps/(\sqrt d\,C_f))$ for $\BiLZOSVRG$, but $\beta=O(\eta\eps^2/(\sqrt d\,L\,C_f))$ for $\BiLZOSPIDER$. If the lower-level solver converges linearly, this only adds a logarithmic factor to the cost of each oracle call (\cref{sec:inexact-work}); for sublinearly convergent solvers, it may change which of the two methods is cheaper overall. We do not claim that the factor $\theta$ is necessary: removing it would require additional structure of the solver errors, e.g.\ that they are centered.
\end{remark}

\subsection{Composite stationarity from inexact reconstructions}

The postprocessing \eqref{eq:postprocess} can also be carried out with inexact reconstructions. We compute $\widehat v$ from $Q$ fresh index--frame pairs as in \eqref{eq:postprocess}, but with oracle calls of accuracy $\beta_{\rm p}$ in the sense of \cref{def:inexactreconstruction}, where the history is the complete optimization history together with $\kappa$. Splitting $\widehat v$ into the corresponding exact average and its perturbation, \cref{lem:Snapshot-SVRG}, \cref{lem:inexactframe} and $\norm{x+y}_*^2\leq2\norm{x}_*^2+2\norm{y}_*^2$ give
\begin{equation}\label{eq:inexactPostvariance}
\Ex\Big[\norm{\widehat v-\bB\nabla F^\eta(W_\kappa)}_*^2\,\Big|\,W_\kappa,\lambda\Big]
 \leq\tau_{\rm in}^2:=\frac{4dL^2}{mQ}+2q(\beta_{\rm p})^2 .
\end{equation}
The proof of \cref{prop:Goldsteinconversion} only uses this conditional mean-square bound on $e=\widehat v-\bB\nabla F^\eta(W_\kappa)$, so the proposition remains valid with $\tau^2$ replaced by $\tau_{\rm in}^2$. Note that the resulting guarantee concerns the \emph{exact} objective $F$, although only inexact reconstructions are evaluated.

\begin{corollary}\label{cor:inexactGoldstein}
Run the inexact $\BiLZOSVRG$ or $\BiLZOSPIDER$ with the parameters of \cref{cor:inexactSVRG} or \cref{cor:inexactSpider} for the tolerance $\eps/\sqrt8$, and postprocess with
\[
Q\geq\frac{192dL^2}{m\eps^2},\qquad
\beta_{\rm p}\leq\frac{\eta\sqrt m\,\eps}{4\sqrt6\,dC_f}.
\]
Then $\widehat W$ is an expected $(\eta,\eps)$-composite Goldstein stationary point of \eqref{eq:Psi}, and $\Ex\norm{W_\kappa-\widehat W}^2\leq\gamma_0^2\eps^2/3$. The postprocessing requires $2mQ$ additional oracle calls.
\end{corollary}

\begin{proof}
The optimization phase gives $a^2\leq\eps^2/8$, and the step size conditions imply $\lambda\leq\gamma_0$ and $\lambda L_\eta\leq1/4$. The choice of $\beta_{\rm p}$ gives $q(\beta_{\rm p})^2\leq\eps^2/96$, so $\tau_{\rm in}^2\leq\eps^2/48+\eps^2/48=\eps^2/24$ by \eqref{eq:inexactPostvariance}. The claims follow from \cref{prop:Goldsteinconversion} exactly as in the proof of \cref{cor:Goldsteincomplexity}.
\end{proof}

\subsection{Stopping criteria and lower-level work}
\label{sec:inexact-work}
The accuracy condition \eqref{eq:reconstructioncontract} concerns the distance to the exact reconstruction, which is not directly computable. Under strong convexity of the lower-level problem, it can be certified. Suppose that $\setX$ is a Hilbert space and that the lower-level objective $J_i(\cdot\,;w)\equiv L(\bK_{w}(\cdot),y_{i})+\varphi_{w}(\cdot)$ is $\mu$-strongly convex for all $i$ and $w\in\setW_\eta$, with minimizer $h_i(w)$. Then each of the conditions
\begin{equation}\label{eq:certificates}
J_i(\widehat h;w)-\min_xJ_i(x;w)\leq\frac{\mu\beta^2}{2}
\qquad\text{or}\qquad
\dist\big(0,\partial_xJ_i(\widehat h;w)\big)\leq\mu\beta
\end{equation}
implies $\norm{\widehat h-h_i(w)}_{\setX}\leq\beta$. The first follows from the quadratic growth $J_i(x;w)-J_i(h_i(w);w)\geq\frac\mu2\norm{x-h_i(w)}_{\setX}^2$. For the second, let $g\in\partial_xJ_i(\widehat h;w)$; since $0\in\partial_xJ_i(h_i(w);w)$, strong monotonicity gives $\mu\norm{\widehat h-h_i(w)}_{\setX}^2\leq\inner{g,\widehat h-h_i(w)}\leq\norm{g}\,\norm{\widehat h-h_i(w)}_{\setX}$. The objective gap in \eqref{eq:certificates} can be bounded by a computable primal--dual gap. If \eqref{eq:certificates} holds at every query, \eqref{eq:reconstructioncontract} is satisfied. The second criterion is the one used in \cref{sec:numerics}. Without strong convexity or a similar error bound, a small objective gap or a small difference between successive iterates does not certify the accuracy of a reconstruction.

\paragraph{Lower-level work.}
Let $C_{\rm rec}(\beta)$ be an upper bound on the work of the lower-level solver to reach accuracy $\beta$ at any query. Then the expected total lower-level work is at most
\[
\mathrm{Compl}_{\rm opt}\cdot C_{\rm rec}(\beta)+2mQ\cdot C_{\rm rec}(\beta_{\rm p}),
\]
where $\mathrm{Compl}_{\rm opt}$ is the number of oracle calls of the optimization phase from \cref{cor:inexactSVRG} or \cref{cor:inexactSpider}. If the solver converges linearly, i.e., its iterates satisfy $\norm{h_i^{(s)}(w)-h_i(w)}_{\setX}\leq D_x\rho^s$ with $\rho\in(0,1)$, then $\lceil\log(D_x/\beta)/\log(1/\rho)\rceil$ iterations suffice, so $C_{\rm rec}(\beta)=O(\log(1/\beta))$. For instance, accelerated proximal gradient methods for a $\mu$-strongly convex lower-level problem with $L_J$-smooth data term achieve $1/\log(1/\rho)=O(\sqrt{L_J/\mu})$. With the accuracies of \cref{cor:inexactSVRG,cor:inexactSpider} and $m=d$, the total lower-level work therefore exceeds the number of oracle calls only by a factor
\[
O\Big(\sqrt{L_J/\mu}\,\log\frac{D_x\sqrt d\,C_f}{\eta\,\eps}\Big)\quad\text{for }\BiLZOSVRG,
\quad
O\Big(\sqrt{L_J/\mu}\,\log\frac{D_x\sqrt d\,L\,C_f}{\eta\,\eps^2}\Big)\quad\text{for }\BiLZOSPIDER,
\]
where the second case uses the explicit parameters of \cref{cor:SPIDERrates} with enough data, so that $\theta\asymp\eps/L$. If the cost of the solver grows polynomially in $1/\beta$, the dependence of the total work on $\eps$ changes and must be accounted for separately.

\section{Numerical experiments}
\label{sec:numerics}
\subsection{A bilevel ridge problem in dimension \texorpdfstring{$d=30$}{d=30}}\label{sec:numerics-ridge}

The first example has a multi-dimensional upper-level variable, so that the frames of Algorithm~\ref{alg:Sampling} are genuinely random. Its lower-level problem is a weighted ridge regression with a closed-form solution,
\[
h^i(w)=\big(\bA^\top\bA+\diag(w)\big)^{-1}\bA^\top y_i,\qquad w\in[0.01,1]^{d},\quad d=30,
\]
where $\bA=\mathbf U\diag(\varsigma)\mathbf V^\top\in\R^{d\times d}$ has orthogonal factors from QR decompositions of Gaussian matrices and singular values $\varsigma$ geometrically spaced between $1$ and $0.05$. The training pairs are $y_i=\bA x_i+0.1\,\xi_i$ with independent $x_i\sim\Normal(0,\diag(1,2^{-2},\ldots,d^{-2}))$ and $\xi_i\sim\Normal(0,\bI_d)$, $i=1,\ldots,N$, and $N=10^4$ unless stated otherwise. We consider two upper-level losses: the smooth loss $f_i(w)=\norm{h^i(w)-x_i}^2/(2d)$, and the nonsmooth loss $f_i(w)=\norm{h^i(w)-x_i}_1/d$. In both cases, $R$ is the indicator of the box, so the proximal step is a projection; the $\ell_1$ term enters the algorithms only through function values. The functions $f_i$ are evaluated at the perturbed points $w\pm\eta u$ without projection, which is admissible since $\bA^\top\bA+\diag(w)$ stays positive definite for $\eta=10^{-2}$.

\paragraph{Protocol.}
All methods use the central estimator \eqref{eq:gradestimate} with a full frame $m=d=30$ (cost $60$ evaluations per component estimate, $120$ per paired increment), $\eta=10^{-2}$, $w^0=0.3\cdot\mathbf 1$, and a budget of $10^7$ component evaluations. Instead of the sufficient parameter rules of \cref{cor:SVRGrates,cor:SPIDERrates}, which are very conservative, we tune the parameters on data sets that are not used for evaluation. First, the best constant step $\alpha$ of zeroth-order SGD (ZO-SGD, batch size $8$) is determined; it is $\alpha=0.5$ for the squared loss and $\alpha=0.1$ for the $\ell_1$ loss. This step is then frozen, and the snapshot size $S$, the epoch length $K$ (refresh probability $\theta$ for $\BiLZOSPIDER$) and the inner batch size $b$ are searched on a grid. The resulting settings are $(b,S,K)=(1,8000,15000)$ for $\BiLZOSVRG$ and $(b,S,\theta)=(1,8000,10^{-4})$ for $\BiLZOSPIDER$ with the squared loss, and $(b,S,K)=(2,10^4,5000)$ and $(b,S,\theta)=(4,2000,1/125)$ with the $\ell_1$ loss. As baselines, we use ZO-SGD with constant step and with the decaying step $\gamma_0/\sqrt k$, with $\gamma_0$ tuned in the same way. The quality measure is the optimality gap $F(w)-F^\star$, computed exactly and not counted as queries, averaged over the last $10\%$ of the budget to reduce the noise of the last iterate. $F^\star$ is computed by L-BFGS-B, followed by projected subgradient steps for the $\ell_1$ loss. We report $20$ fresh data sets for each of two operators $\bA$ ($40$ runs), $3$ data sets for each of eight further operators that were not used for tuning, and the dependence on $N$ with frozen parameters. Paired comparisons use the same data set for all methods.

\begin{table}[htbp]
\centering\small\setlength{\tabcolsep}{4pt}
\resizebox{\linewidth}{!}{\begin{tabular}{llcccc}
\hline
loss & method & median gap & interquartile range & wins vs.\ best ZO-SGD & median, unseen operators\\
\hline
squared & $\BiLZOSVRG$ & $2.0\cdot10^{-6}$ & $1.3\cdot10^{-6}$--$9.1\cdot10^{-6}$ & 38/40 & $1.7\cdot10^{-6}$\\
 & $\BiLZOSPIDER$ & $2.5\cdot10^{-6}$ & $1.6\cdot10^{-6}$--$3.6\cdot10^{-6}$ & 40/40 & $3.7\cdot10^{-6}$\\
 & ZO-SGD, constant step & $1.2\cdot10^{-4}$ & $1.0\cdot10^{-4}$--$1.3\cdot10^{-4}$ & -- & $1.3\cdot10^{-4}$\\
 & ZO-SGD, $100/\sqrt k$ & $1.1\cdot10^{-4}$ & $8.9\cdot10^{-5}$--$1.5\cdot10^{-4}$ & -- & $1.2\cdot10^{-4}$\\
\hline
$\ell_1$ & $\BiLZOSVRG$ & $2.8\cdot10^{-5}$ & $1.9\cdot10^{-5}$--$4.7\cdot10^{-5}$ & 37/40 & $2.4\cdot10^{-5}$\\
 & $\BiLZOSPIDER$ & $9.5\cdot10^{-4}$ & $8.1\cdot10^{-4}$--$1.0\cdot10^{-3}$ & 0/40 & $1.0\cdot10^{-3}$\\
 & ZO-SGD, constant step & $2.4\cdot10^{-4}$ & $2.2\cdot10^{-4}$--$2.7\cdot10^{-4}$ & -- & $2.9\cdot10^{-4}$\\
 & ZO-SGD, $5/\sqrt k$ & $1.6\cdot10^{-4}$ & $1.5\cdot10^{-4}$--$1.7\cdot10^{-4}$ & -- & $1.7\cdot10^{-4}$\\
\hline
\end{tabular}}
\caption{Ridge problem, $d=30$, $N=10^4$: optimality gap averaged over the last $10\%$ of a budget of $10^7$ evaluations, $40$ runs on two operators, and the median over $24$ runs on eight operators not used for tuning. ``Wins'' counts paired runs below ZO-SGD with constant step (squared loss) or decaying step ($\ell_1$ loss), whichever is better for that loss.}
\label{tab:ridge}
\end{table}

\begin{figure}[htbp]
\centering
\includegraphics[width=\textwidth]{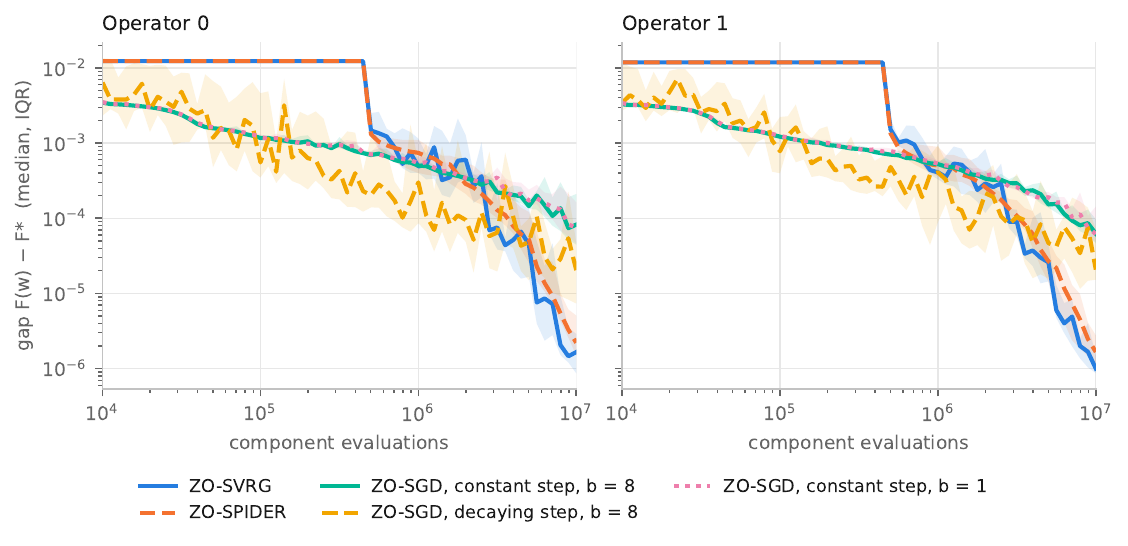}\\[1ex]
\includegraphics[width=\textwidth]{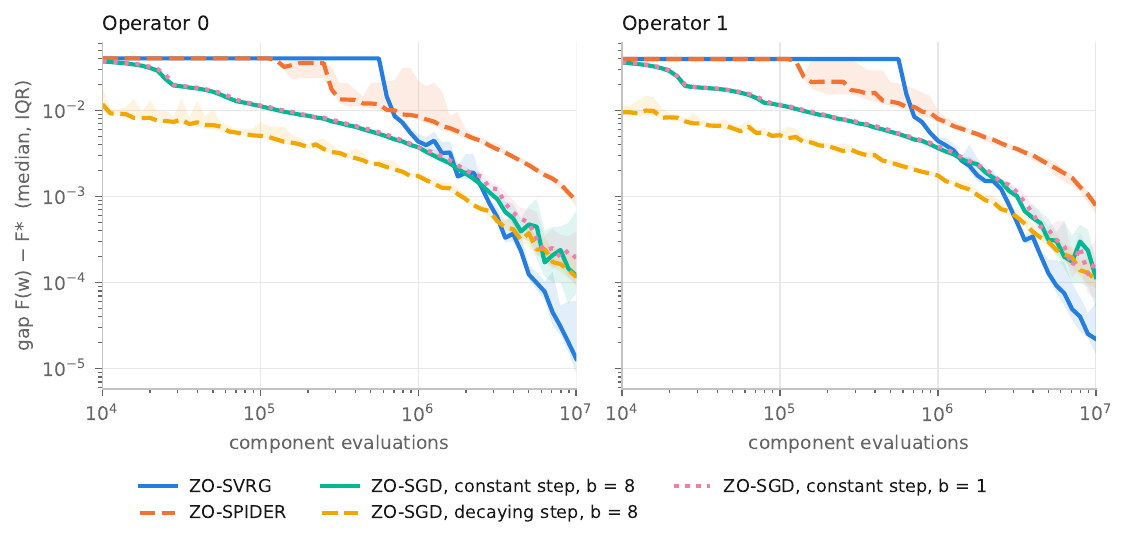}
\caption{Ridge problem: median optimality gap against function evaluations for the squared loss (top) and the $\ell_1$ loss (bottom), $20$ data sets per operator; bands are interquartile ranges. The variance-reduced methods are flat until their first snapshot is complete.}
\label{fig:ridge-convergence}
\end{figure}

\begin{figure}[htbp]
\centering
\includegraphics[width=0.49\textwidth]{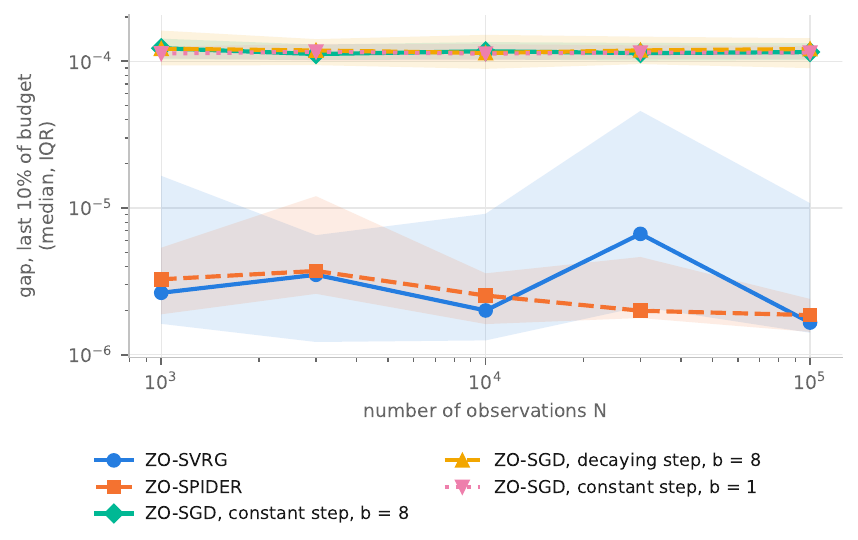}\hfill
\includegraphics[width=0.49\textwidth]{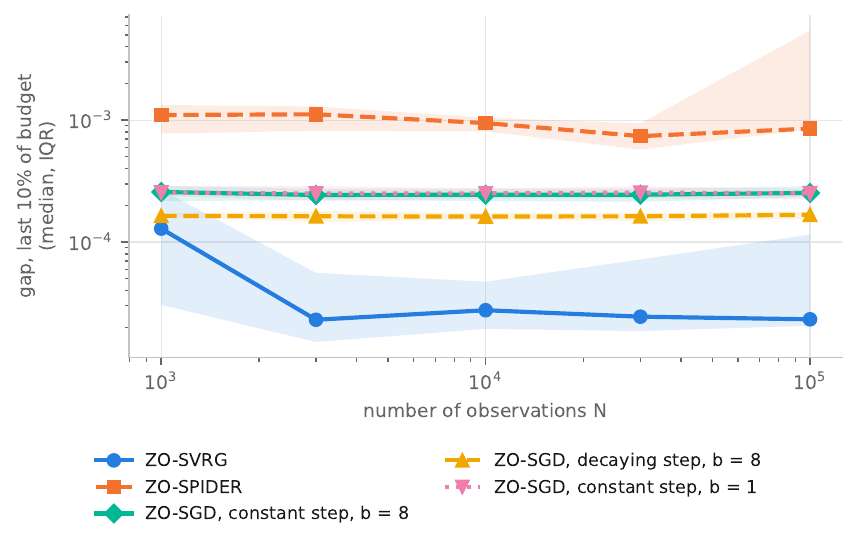}
\caption{Ridge problem: optimality gap against the sample size $N$ with frozen parameters, squared loss (left) and $\ell_1$ loss (right).}
\label{fig:ridge-N}
\end{figure}

\paragraph{Results.}
With the squared loss, both variance-reduced methods improve on ZO-SGD by a factor of about $50$ (Table~\ref{tab:ridge}, $p<10^{-10}$ in a paired Wilcoxon test). ZO-SGD stalls at a gap of about $10^{-4}$ whatever its step rule or batch size, whereas $\BiLZOSVRG$ and $\BiLZOSPIDER$ continue to decrease after paying for their first snapshot (Figure~\ref{fig:ridge-convergence}). The frozen parameters transfer to the eight unseen operators, with gains between $18$ and $143$ by operator median, and the gain does not depend on $N$ between $10^3$ and $10^5$ (Figure~\ref{fig:ridge-N}). The two variance-reduced methods are statistically tied.

With the $\ell_1$ loss, $\BiLZOSVRG$ improves on the best ZO-SGD (here the decaying step) by a factor of about $6$, and by about $9$ on the constant step; the gain persists on the unseen operators and for $N\geq3\cdot10^3$. At $N=10^3$ it disappears, since the frozen snapshot size $S=10^4$ is then large compared with $N$. $\BiLZOSPIDER$, in contrast, is worse than ZO-SGD in every run, and neither smaller steps nor any of the $63$ tested settings of $(b,S,\theta)$ changed this. A plausible explanation is that the recursive increments jump whenever a kink of $\abs{\cdot}$ lies between consecutive iterates, and the recursion accumulates these jumps between refreshes, whereas the SVRG increments are always taken with respect to the snapshot point. This is consistent with the constant $A\propto\eta^{-2}$ in \eqref{eq:incrementbound}, which here cannot be reduced by a larger $\eta$ because the perturbed points must remain in the domain of the unprojected loss.

These experiments use tuned rather than theoretical parameters, a single problem class and a single dimension; the frame size $m=d$ and the radius $\eta$ were not tuned.

\subsection{Source inversion for the Laplace equation}\label{sec:numerics-laplace}

The second example is a PDE-constrained imaging problem, the linear example of \cite[Sec.~4.1]{chada2022consistency}, lifted from one regularization parameter to one weight per Karhunen--Lo\`eve (KL) mode. We seek the source $u$ in
\[
-\Delta p=u\ \text{ in }X=[0,1]^2,\qquad p=0\ \text{ on }\partial X,
\]
from noisy point values of $p$.

\paragraph{Discretization and forward map.}
We use continuous piecewise linear finite elements $\psi_k$ on a uniform triangulation with $32\times32$ nodes; the $900$ interior nodes carry the unknowns. With the stiffness and mass matrices $K_{kl}=\int_X\nabla\psi_k\cdot\nabla\psi_l\,dx$ and $M_{kl}=\int_X\psi_k\psi_l\,dx$, the discrete solution for nodal source values $u\in\R^{900}$ is $p=K^{-1}Mu$. The solution is observed at $250$ points $x_1,\ldots,x_{250}$ drawn uniformly in $X$ (the \emph{sensor layout}). The matrix $O\in\R^{250\times900}$ of P1 interpolation, whose $k$-th row holds the barycentric coordinates of $x_k$ in its triangle, gives $Op=(p(x_1),\ldots,p(x_{250}))^\top$, and the forward operator is $\bA=OK^{-1}M$. The data are $y=\bA u+\xi$ with $\xi\sim\Normal(0,\gamma^2\bI)$, $\gamma=3\cdot10^{-3}$, about $3.5\%$ of the signal.

\paragraph{Prior and KL coordinates.}
As in \cite{chada2022consistency}, the prior covariance is $C_0=\beta(\tau^2I-\Delta)^{-\alpha}$ with $\beta=100$, $\tau=0.1$, $\alpha=2$ and the Dirichlet Laplacian. It is discretized through the generalized eigenproblem $K\varphi_i=\mu_i M\varphi_i$, $\varphi_i^\top M\varphi_j=\delta_{ij}$, $0<\mu_1\le\mu_2\le\cdots$, in which $C_0$ is diagonal with eigenvalues $\sigma_i=\beta(\tau^2+\mu_i)^{-\alpha}$. With $\Phi=[\varphi_1,\ldots,\varphi_d]$, a field is represented by its KL coefficients, $u=\Phi c$, $c\in\R^d$, and the $M$-orthonormality gives $\norm{c}=\norm{u}_{L^2(X)}$. Since $K^{-1}M\Phi=\Phi\diag(1/\mu)$, the forward map in these coordinates,
\[
\mathbf B=\bA\Phi=O\,\Phi\,\diag(1/\mu_1,\ldots,1/\mu_d)\in\R^{250\times d},
\]
is formed without any PDE solve, and $y=\mathbf Bc+\xi$.

\paragraph{Bilevel problem.}
In \cite{chada2022consistency}, the unknown has the distribution $\Normal(0,\lambda_\star^{-1}C_0)$ with a single scalar $\lambda_\star=0.1$ to be learned. We give every mode its own weight: the training fields have independent coefficients $c_i\sim\Normal(0,\sigma_i/w^\star_i)$, $i=1,\ldots,d$, with $w^\star_i=0.1\,e^{U_i}$, $U_i$ uniform on $[\log0.3,\log3]$. The lower-level problem is the Tikhonov problem $\min_c\frac1{2\gamma^2}\norm{\mathbf Bc-y}^2+\frac12\sum_i w_ic_i^2/\sigma_i$, with solution
\[
c(w;y)=\big(\mathbf G+\diag(w_1/\sigma_1,\ldots,w_d/\sigma_d)\big)^{-1}z,\qquad \mathbf G=\mathbf B^\top\mathbf B/\gamma^2,\quad z=\mathbf B^\top y/\gamma^2 .
\]
This is the reconstruction $(\bA^\top\Gamma^{-1}\bA+\lambda C_0^{-1})^{-1}\bA^\top\Gamma^{-1}y$ of \cite{chada2022consistency} in KL coordinates, with $\lambda C_0^{-1}$ replaced by $\diag(w_i/\sigma_i)$; $w_i\equiv\lambda$ recovers the original problem. Since point sensors couple all modes, $\mathbf G$ is dense; it is formed once, and $z_i$ once per training pair, so that each evaluation of $f_i$ costs one $d\times d$ Cholesky factorization. The upper level is $F(w)=\frac1N\sum_{i=1}^Nf_i(w)$ with $f_i(w)=\norm{c(w;y_i)-c_i}^2/(2d)$, the squared $L^2$ error of the reconstructed field, or the nonsmooth $f_i(w)=\norm{c(w;y_i)-c_i}_1/d$, and $R$ is the indicator of $[0.01,1]^d$. We take $d=30$ and $N=10^4$ unless stated otherwise.

\begin{figure}[htbp]
\centering
\includegraphics[width=0.40\textwidth]{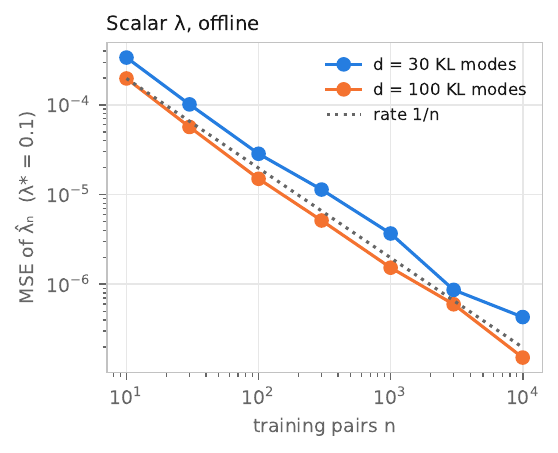}\hfill
\includegraphics[width=0.56\textwidth]{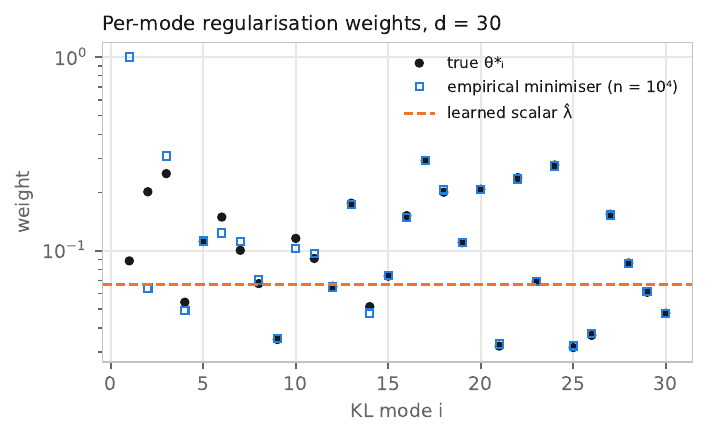}\\[1ex]
\includegraphics[width=\textwidth]{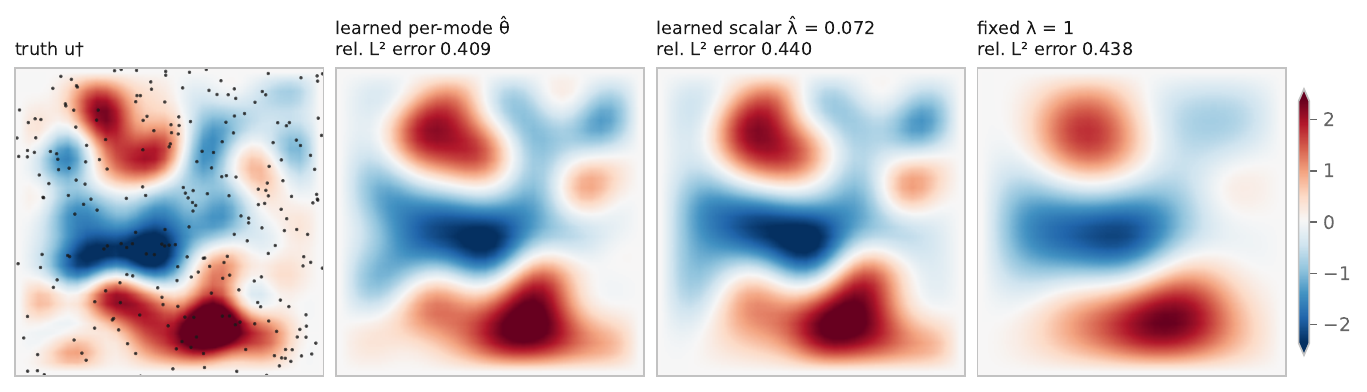}
\caption{Laplace source inversion. Top left: scalar case of \cite{chada2022consistency}, mean squared error of $\hat\lambda_N$. Top right: true and learned per-mode weights, $d=30$, $N=10^4$. Bottom: a test field ($d=100$, sensors as dots) and Tikhonov reconstructions with learned per-mode weights, learned scalar weight, and $\lambda=1$.}
\label{fig:laplace-problem}
\end{figure}

Two checks confirm the setup. With $w^\star_i\equiv0.1$ and a single scalar weight, the empirical minimizer $\hat\lambda_N$ has mean $0.1000$ at $N=10^4$, and its mean squared error decays like $1/N$, as predicted by \cite{chada2022consistency}. For the squared loss, $w^\star$ is the exact minimizer of the population loss, because Tikhonov regularization with the true prior precision yields the posterior mean; the empirical minimizer recovers $w^\star_i$ except for the lowest modes, which are determined by the data alone (Figure~\ref{fig:laplace-problem}).

\paragraph{Protocol.}
The protocol is that of Section~\ref{sec:numerics-ridge}: central estimator with a full frame $m=d$, budget $10^7$ lower-level solves including all snapshots, $w^0=0.3\cdot\mathbf 1$, and parameters tuned on data sets that are not used for evaluation, with the best constant ZO-SGD step frozen for the variance-reduced methods. We take $\eta=10^{-3}$, so that $\mathbf G+\diag((w\pm\eta u)/\sigma)$ remains positive definite on the box. For the squared loss, the tuned settings are $\alpha=1$ (ZO-SGD, batch size $8$), $(b,S,K)=(1,10^4,1.5\cdot10^4)$ for $\BiLZOSVRG$ and $(b,S,\theta)=(1,10^4,10^{-4})$ for $\BiLZOSPIDER$; ZO-SGD with the decaying step $100/\sqrt k$ is the strongest of $17$ ZO-SGD variants tried. For the $\ell_1$ loss, they are $\alpha=0.1$, $10/\sqrt k$, $(b,S,K)=(2,10^4,5000)$ and $(b,S,\theta)=(4,10^4,10^{-3})$. We report $20$ fresh data sets on each of two sensor layouts ($40$ paired runs) and $3$ data sets on each of eight further layouts, with new sensor positions and new true weights, that were not used for tuning ($24$ paired runs). Gaps are averaged over the last $10\%$ of the budget; ratios are geometric means of paired ratios with $95\%$ bootstrap intervals.

\begin{table}[htbp]
\centering\small
\begin{tabular}{llccc}
\hline
loss & comparison & ratio, layouts 0--1 & ratio, unseen layouts & wins\\
\hline
squared & $\BiLZOSVRG$ vs.\ ZO-SGD, constant & $3.75$ [$3.58$, $3.92$] & $3.65$ [$3.35$, $3.99$] & 64/64\\
 & $\BiLZOSVRG$ vs.\ ZO-SGD, $100/\sqrt k$ & $2.54$ [$2.42$, $2.65$] & $2.56$ [$2.37$, $2.76$] & 64/64\\
 & $\BiLZOSPIDER$ vs.\ ZO-SGD, constant & $3.32$ [$3.19$, $3.47$] & $3.56$ [$3.25$, $3.96$] & 64/64\\
 & $\BiLZOSPIDER$ vs.\ ZO-SGD, $100/\sqrt k$ & $2.25$ [$2.13$, $2.37$] & $2.50$ [$2.29$, $2.73$] & 64/64\\
\hline
$\ell_1$ & $\BiLZOSVRG$ vs.\ ZO-SGD, constant & $1.94$ [$1.81$, $2.07$] & $1.99$ [$1.82$, $2.18$] & 64/64\\
 & $\BiLZOSVRG$ vs.\ ZO-SGD, $10/\sqrt k$ & $1.29$ [$1.20$, $1.37$] & $1.33$ [$1.22$, $1.46$] & 56/64\\
\hline
\end{tabular}
\caption{Laplace source inversion, $d=30$, $N=10^4$: ratio of the ZO-SGD gap to the gap of the variance-reduced method on the same data set (geometric mean, $95\%$ bootstrap interval), and the number of paired runs won. Paired Wilcoxon tests give $p\le10^{-7}$ in every row. Median gaps, squared loss: $3.2\cdot10^{-7}$ ($\BiLZOSVRG$), $3.6\cdot10^{-7}$ ($\BiLZOSPIDER$), $1.2\cdot10^{-6}$ and $8.3\cdot10^{-7}$ (ZO-SGD, constant and decaying step), from an initial gap of $4.6\cdot10^{-4}$.}
\label{tab:laplace}
\end{table}

\begin{figure}[htbp]
\centering
\includegraphics[width=\textwidth]{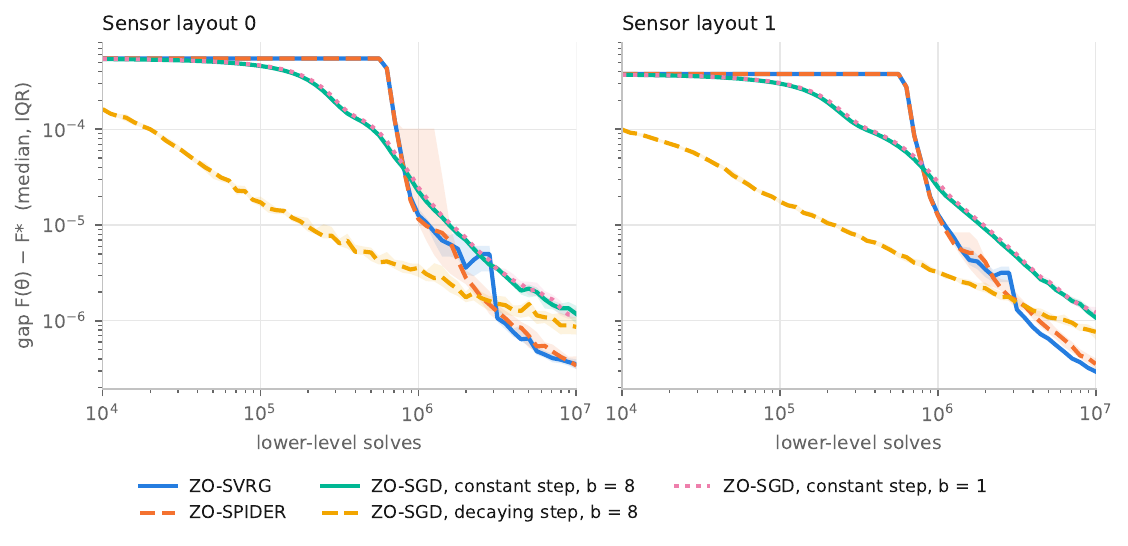}\\[1ex]
\includegraphics[width=\textwidth]{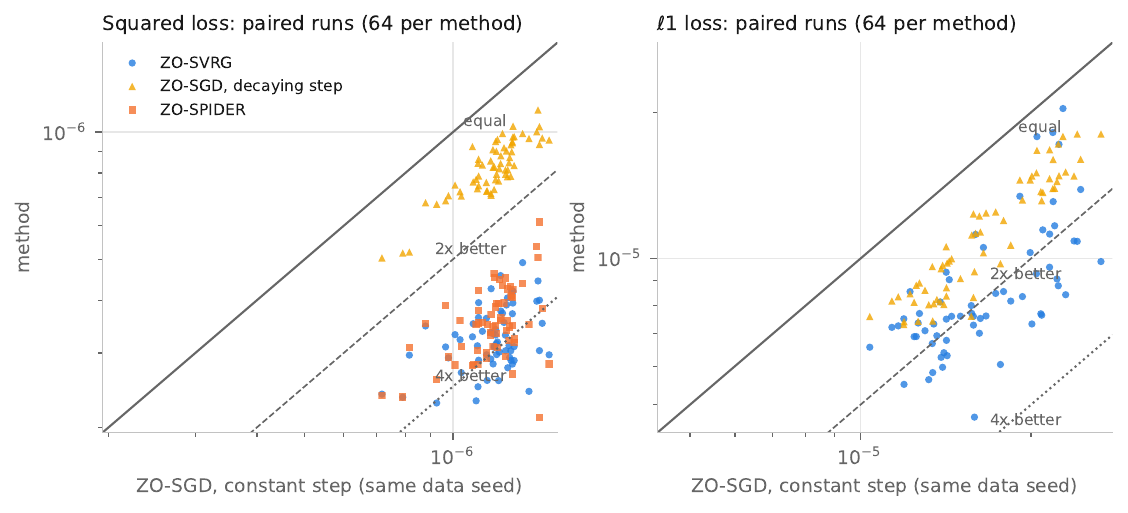}
\caption{Laplace source inversion. Top: median optimality gap against lower-level solves for the squared loss, $20$ data sets per sensor layout; bands are interquartile ranges. Bottom: every paired run on all ten layouts, gap of each method against ZO-SGD with constant step on the same data set; points below the solid line favor the method ($\BiLZOSPIDER$ omitted for the $\ell_1$ loss, where all its gaps exceed $10^{-4}$).}
\label{fig:laplace-convergence}
\end{figure}

\paragraph{Results.}
With the squared loss, both variance-reduced methods beat every ZO-SGD variant in every paired run (Table~\ref{tab:laplace}), on the tuning layouts and on the eight unseen ones, by a factor of $3.3$--$3.8$ against the constant step and $2.3$--$2.6$ against the decaying step; the smallest gain of $\BiLZOSVRG$ over the decaying step in any single pair is $1.7$. The gain is a gain in attainable accuracy (Figure~\ref{fig:laplace-convergence}): every variance-reduced run stays below a gap of $10^{-6}$ by the end of the budget, against $25\%$ of the runs of ZO-SGD with constant step and $80\%$ with decaying step, and no ZO-SGD run stays below $5\cdot10^{-7}$. For loose accuracies, ZO-SGD is cheaper, since the variance-reduced methods spend $6\cdot10^5$ solves on their first snapshot. At the frozen step, $20$ of the $27$ tested settings of $\BiLZOSVRG$ and $21$ of $27$ of $\BiLZOSPIDER$ beat the best constant-step ZO-SGD, so the result does not hinge on a particular setting.

The gain is much smaller than for the ridge problem, and the reason is the conditioning of the upper level: the Hessian of $F$ at the minimizer has eigenvalues between $5\cdot10^{-9}$ and $3.7\cdot10^{-2}$, because only modes in which data and prior are comparable influence the loss. Projected gradient descent with the exact gradient, the same step and the same number of iterations as $\BiLZOSVRG$ ($6\cdot10^4$) reaches a median gap of $2.1\cdot10^{-7}$, only a factor of $1.6$ below $\BiLZOSVRG$. Variance reduction thus removes almost all of the estimator noise, and what remains is deterministic optimization error along nearly flat directions. Consistently, the results do not depend on $N$ between $10^3$ and $10^5$; at $d=50$, $\BiLZOSVRG$ is still $3$ times better than the best ZO-SGD, whereas at $d=100$, the budget allows only $5\cdot10^4$ estimates, and all methods end within a factor of $1.3$ of each other.

With the $\ell_1$ loss, $\BiLZOSVRG$ gains a factor of about $2$ on the constant step and $1.3$ on the decaying step, while $\BiLZOSPIDER$ does not decrease the gap at all, as for the ridge problem.

\subsubsection{Inexact lower-level solutions}
To test the setting of \cref{sec:inexact-work}, we replace the Cholesky factorization by the conjugate gradient method, started from $c=0$ and stopped by the second certificate in \eqref{eq:certificates}. The lower-level objective $J_i(c;w)=\frac12c^\top(\mathbf G+\diag(w/\sigma))c-z_i^\top c$ is $\mu$-strongly convex on the query set with $\mu=\lambda_{\min}\big(\mathbf G+\diag((0.01-\eta)/\sigma)\big)\approx90$, so stopping as soon as $\norm{(\mathbf G+\diag(w/\sigma))c-z_i}\leq\mu\beta$ certifies $\norm{c-c(w;y_i)}\leq\beta$ at every query, and hence \eqref{eq:reconstructioncontract}. We run $\BiLZOSVRG$ and ZO-SGD with the tuned parameters of the exact case for $\beta\in\{10^{-1},\ldots,10^{-6}\}$ on $10$ data sets (two sensor layouts), with the same random indices and frames as the exact runs, and the same budget of $10^7$ lower-level solves; the typical size of $\norm{c}$ is between $1$ and $3$.

\begin{table}[htbp]
\centering\small
\begin{tabular}{lcccccc}
\hline
$\beta$ & $10^{-1}$ & $10^{-2}$ & $10^{-3}$ & $10^{-4}$ & $10^{-5}$ & $10^{-6}$\\
\hline
$\BiLZOSVRG$: gap / exact gap & $340$ & $2.04$ & $1.09$ & $1.004$ & $1.0004$ & $1.0000$\\
ZO-SGD: gap / exact gap & $5.3$ & $1.01$ & $1.006$ & $1.000$ & $1.000$ & $1.000$\\
CG iterations per solve & $11$ & $14$ & $17$ & $21$ & $23$ & $26$\\
\hline
\end{tabular}
\caption{Laplace source inversion with inexact lower-level solutions (CG with the certificate $\norm{\nabla_cJ_i}\leq\mu\beta$), $d=30$: final gap relative to the run with exact solves on the same data and random streams (geometric mean over $10$ data sets), and the mean number of CG iterations per lower-level solve. Exact gaps: $3.2\cdot10^{-7}$ ($\BiLZOSVRG$) and $1.2\cdot10^{-6}$ (ZO-SGD).}
\label{tab:laplace-inexact}
\end{table}

\begin{figure}[htbp]
\centering
\includegraphics[width=\textwidth]{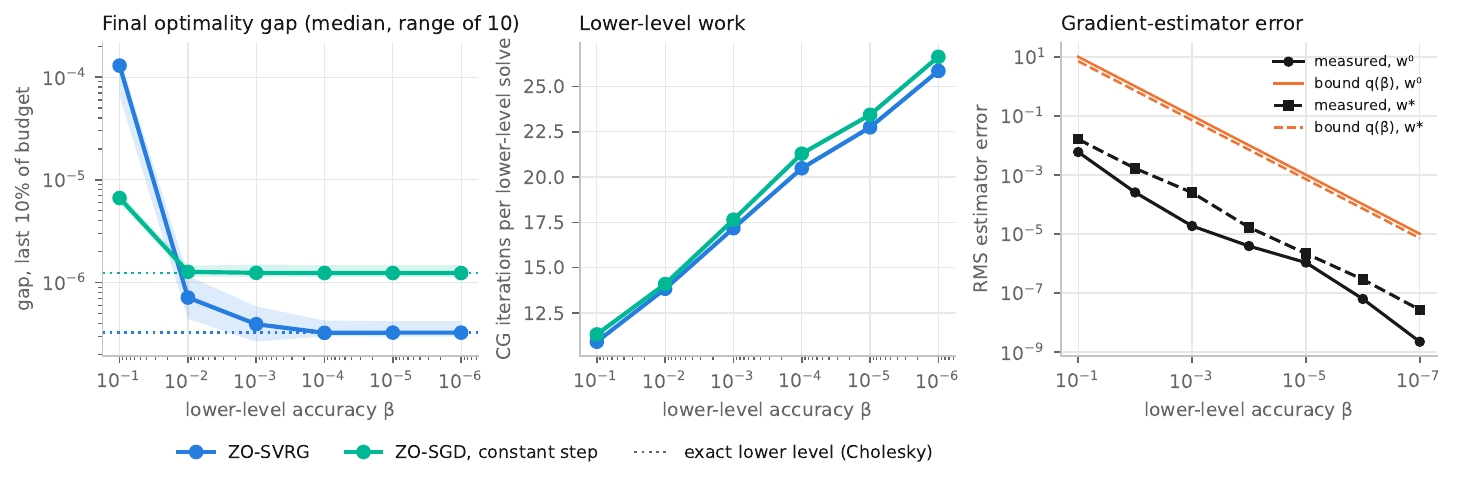}
\caption{Inexact lower-level solutions. Left: gap over the last $10\%$ of the budget against the certified accuracy $\beta$ (median and range of $10$ data sets; dotted: exact solves). Middle: CG iterations per lower-level solve. Right: root mean square error of a single central estimate with inexact solves, measured against the estimate with exact solves for the same index and frame, at $w^0$ and at the minimizer, and the bound $q(\beta)$ of \eqref{eq:inexactq} with the local Lipschitz constant of $f$.}
\label{fig:laplace-inexact}
\end{figure}

The results confirm the qualitative predictions of \cref{sec:inexact}. First, a moderate accuracy suffices: for $\beta\leq10^{-4}$, about $10^{-4}$ relative to $\norm{c}$, both methods are indistinguishable from the exact runs (Table~\ref{tab:laplace-inexact}, Figure~\ref{fig:laplace-inexact}). Second, the required accuracy depends on the target gap, as in \cref{cor:inexactSVRG}: ZO-SGD, which stalls at a gap of $1.2\cdot10^{-6}$, tolerates $\beta=10^{-2}$, whereas $\BiLZOSVRG$, which reaches $3.2\cdot10^{-7}$, loses a factor of $2$ there and needs $\beta\leq10^{-3}$. At $\beta=10^{-1}$, the reconstruction errors dominate and $\BiLZOSVRG$ is even worse than ZO-SGD, consistent with the factor $36\,q(\beta)^2$ in \eqref{eq:inexactSVRGconstant}, which comes from the snapshot and the paired increment and is not reduced by averaging. Third, the lower-level work grows only logarithmically: each decade of accuracy costs about three CG iterations, from $11$ at $\beta=10^{-1}$ to $26$ at $\beta=10^{-6}$, in line with $C_{\rm rec}(\beta)=O(\log(1/\beta))$. Finally, the bound $q(\beta)$ is very conservative here: the measured estimator errors are two to four orders of magnitude smaller, because the CG errors at the two points $w\pm\eta u$ are strongly correlated and largely cancel in the central difference. For this small lower-level problem, a direct solve is cheaper than CG (one Cholesky factorization costs about as much as six CG iterations); the experiment serves to check the theory, and the comparison would reverse for large lower-level problems where only iterative solvers are practical.

\section{Conclusion}
\label{sec:conclusion}

We develop derivative-free methods for finite-sum bilevel learning
problems whose components are Lipschitz continuous, but possibly
nonsmooth and nonconvex. Our main contributions are as follows.
\begin{enumerate}
\item[(i)] \textbf{Algorithms.} We propose BiLZOSVRG and BiLZOSPIDER, two
  variance-reduced proximal methods based on central differences along
  random orthonormal directions. They only require (approximate)
  lower-level reconstructions, and handle convex, possibly
  extended-valued regularizers.
\item[(ii)] \textbf{Complexity.} For smoothing radius $\delta$ and
  sufficiently large $N$, we prove query bounds of order
  $O(d\varepsilon^{-2}+d^{3/2}\delta^{-1}\varepsilon^{-10/3})$ for
  BiLZOSVRG and
  $O(d\varepsilon^{-2}+d^{3/2}\delta^{-1}\varepsilon^{-3})$ for
  BiLZOSPIDER, including all snapshot evaluations. One proximal
  postprocessing step yields composite Goldstein guarantees for the
  original problem.
\item[(iii)] \textbf{Inexact lower-level solutions.} We quantify the
  reconstruction accuracy under which these bounds are preserved up to
  constants, allowing biased and correlated errors, and give computable
  stopping criteria for strongly convex lower-level problems.
\item[(iv)] \textbf{Numerical evaluation.} On a bilevel ridge problem and a
  PDE-constrained source inversion problem, we compare both methods with
  tuned zeroth-order SGD under equal budgets, and identify when variance
  reduction pays off and when it does not.
\end{enumerate}

\paragraph{Notes}
The authors used Claude Opus 5.5 (Anthropic AI) to improve the writing of the paper and the implementations of the numerical experiments. The authors verified all the statements and take full responsibility for the content of this paper.

\bibliographystyle{plain}
\bibliography{mybib}

\newpage
\appendix
\section{Auxiliary results}
\label{app:aux}
\subsection{Sampling}
\label{app:sampling}
%

Let $[N]:=\{1,\ldots,N\}$ and let $\scrP_b(N):=\{S\subseteq[N]:\abs{S}=b\}$ denote the family of subsets of cardinality $b\in\{1,\ldots,N\}$. An inner batch is a random set $\scrB$ that is uniformly distributed on $\scrP_b(N)$, i.e.,
\[
\Pr(\scrB=S)=\binom{N}{b}^{-1}\qquad\text{for all }S\in\scrP_b(N).
\]
We write $\xi^i:=\mathds 1_{\scrB}(i)$ for the indicator that index $i$ is selected. Since $\binom{N-1}{b-1}$ of the $\binom Nb$ subsets contain a given index $i$, and $\binom{N-2}{b-2}$ contain two given indices $i\neq j$,
\begin{equation}\label{eq:inclusionprobabilities}
\pi:=\Pr(i\in\scrB)=\frac bN,\qquad
\pi_2:=\Pr(i\in\scrB,\,j\in\scrB)=\frac{b(b-1)}{N(N-1)}\quad(i\neq j,\ N>1).
\end{equation}
For $N=1$, the only inner batch is $\scrB=\{1\}$. Snapshots in Section~\ref{sec:algorithm} are formed differently, by independent draws with replacement; their number $S$ is therefore not bounded by $N$.

\begin{lemma}[Sampling without replacement]\label{lem:subsetvariance}
Let $N>1$, $1\leq b\leq N$, and $a_1,\ldots,a_N\in\setE^*$ with mean $\bar a:=N^{-1}\sum_{i=1}^Na_i$. If $\scrB$ is uniformly distributed on $\scrP_b(N)$, then
\[
\Ex\Big\|\frac1b\sum_{i\in\scrB}a_i-\bar a\Big\|_*^2=\frac{N-b}{b(N-1)}\cdot\frac1N\sum_{i=1}^N\norm{a_i-\bar a}_*^2 .
\]
\end{lemma}

\begin{proof}
Let $\inner{s,t}_*:=\inner{s,\bB^{-1}t}$ be the inner product on $\setE^*$ that induces $\norm{\cdot}_*$, and set $c_i:=a_i-\bar a$, so that $\sum_ic_i=0$. Since $\abs{\scrB}=b$, we have $\frac1b\sum_{i\in\scrB}a_i-\bar a=\frac1b\sum_{i=1}^N\xi^ic_i$. Expanding the square and using \eqref{eq:inclusionprobabilities},
\[
\Ex\Big\|\frac1b\sum_{i=1}^N\xi^ic_i\Big\|_*^2
=\frac1{b^2}\sum_{i,j=1}^N\Ex[\xi^i\xi^j]\inner{c_i,c_j}_*
=\frac1{b^2}\Big(\pi\sum_{i}\norm{c_i}_*^2+\pi_2\sum_{i\neq j}\inner{c_i,c_j}_*\Big).
\]
Since $\sum_{i\neq j}\inner{c_i,c_j}_*=\norm{\sum_ic_i}_*^2-\sum_i\norm{c_i}_*^2=-\sum_i\norm{c_i}_*^2$, the right-hand side equals $b^{-2}(\pi-\pi_2)\sum_i\norm{c_i}_*^2$. The claim follows from
$\pi-\pi_2=\frac bN\big(1-\frac{b-1}{N-1}\big)=\frac bN\cdot\frac{N-b}{N-1}$.
\end{proof}

\begin{remark}
The factor $(N-b)/(N-1)$ is the finite-population correction: it vanishes for a full batch $b=N$. For $b$ independent draws with replacement, the corresponding variance is $\frac1b\cdot\frac1N\sum_i\norm{a_i-\bar a}_*^2$, without this correction.
\end{remark}
\subsection{Proximal toolbox}
%

In this appendix, we collect basic inequalities for proximal steps; see, e.g., \cite{Beck:2017aa}. Throughout, the proximal operator \eqref{eq:proxop} is taken with respect to $\norm{\cdot}$, and we use $\inner{\bB a,b}=\SP{a}{b}$ for $a,b\in\setE$.

\begin{lemma}\label{lem:proxnonexp}
Let $f:\setE\to(-\infty,+\infty]$ be proper, closed and convex. Then, for all $x,y\in\setE$,
\begin{equation}\label{eq:ProxNonexp}
\SP{\prox_{f}(x)-\prox_{f}(y)}{x-y}\geq\norm{\prox_f(x)-\prox_f(y)}^{2},
\end{equation}
and consequently
\begin{equation}\label{eq:ProxLip}
\norm{\prox_f(x)-\prox_f(y)}\leq\norm{x-y}=\norm{\bB(x-y)}_{*}.
\end{equation}
\end{lemma}

\begin{proof}
Let $p_x:=\prox_f(x)$ and $p_y:=\prox_f(y)$. The optimality conditions read $\bB(x-p_x)\in\partial f(p_x)$ and $\bB(y-p_y)\in\partial f(p_y)$. By the subgradient inequality,
\[
f(p_y)\geq f(p_x)+\inner{\bB(x-p_x),p_y-p_x},\qquad
f(p_x)\geq f(p_y)+\inner{\bB(y-p_y),p_x-p_y}.
\]
Adding both inequalities gives $0\geq-\inner{\bB\big((x-y)-(p_x-p_y)\big),p_x-p_y}$, i.e., $\SP{x-y}{p_x-p_y}\geq\norm{p_x-p_y}^2$, which is \eqref{eq:ProxNonexp}. The Cauchy--Schwarz inequality yields
\[
\norm{p_x-p_y}^2\leq\norm{x-y}\norm{p_x-p_y},
\]
hence \eqref{eq:ProxLip}.
\end{proof}

\begin{lemma}\label{lem:ProxBound1}
Let $R:\setE\to(-\infty,+\infty]$ be proper, closed and convex, let $(w,v)\in\setE\times\setE^*$, $\gamma>0$, and $\bar w:=\prox_{\gamma R}(w-\gamma\bB^{-1}v)$. Then, for all $z\in\dom(R)$,
\begin{equation}\label{eq:ProxBound1}
R(\bar w)+\inner{v,\bar w-z}\leq R(z)+\frac{1}{2\gamma}\Big(\norm{z-w}^{2}-\norm{\bar w-w}^{2}-\norm{\bar w-z}^{2}\Big).
\end{equation}
\end{lemma}

\begin{proof}
The optimality condition of the proximal step reads $\frac1\gamma\bB(w-\bar w)-v\in\partial R(\bar w)$. Hence, by the subgradient inequality,
\[
R(z)\geq R(\bar w)+\frac1\gamma\SP{w-\bar w}{z-\bar w}-\inner{v,z-\bar w}.
\]
Inserting $2\SP{w-\bar w}{z-\bar w}=\norm{w-\bar w}^2+\norm{z-\bar w}^2-\norm{w-z}^2$ and rearranging gives \eqref{eq:ProxBound1}.
\end{proof}

The following lemma is the analogue of \cite[Lemma~2]{ReddiNIPS16} for the smoothed objective. 

\begin{lemma}\label{lem:ProxBound2}
Under the assumptions of \cref{lem:ProxBound1}, for all $z\in\dom(R)$,
\begin{equation}\label{eq:ProxBound2}
\begin{split}
\Psi^{\eta}(\bar w)\leq{}&\Psi^{\eta}(z)+\inner{\bB\nabla F^{\eta}(w)-v,\bar w-z}+\Big(\frac{\lip_1(F^{\eta})}{2}-\frac{1}{2\gamma}\Big)\norm{\bar w-w}^{2}\\
&+\Big(\frac{\lip_1(F^{\eta})}{2}+\frac{1}{2\gamma}\Big)\norm{z-w}^{2}-\frac{1}{2\gamma}\norm{\bar w-z}^{2}.
\end{split}
\end{equation}
\end{lemma}

\begin{proof}
The upper bound in \eqref{eq:descent} with $(x_1,x_2)=(w,\bar w)$ and the lower bound with $(x_1,x_2)=(w,z)$ give
\begin{align*}
F^{\eta}(\bar w)&\leq F^{\eta}(w)+\SP{\nabla F^{\eta}(w)}{\bar w-w}+\frac{\lip_1(F^{\eta})}{2}\norm{\bar w-w}^{2},\\
F^{\eta}(w)&\leq F^{\eta}(z)+\SP{\nabla F^{\eta}(w)}{w-z}+\frac{\lip_1(F^{\eta})}{2}\norm{z-w}^{2}.
\end{align*}
Adding both and using $\SP{\nabla F^\eta(w)}{\bar w-z}=\inner{\bB\nabla F^\eta(w),\bar w-z}$,
\[
F^{\eta}(\bar w)\leq F^{\eta}(z)+\inner{\bB\nabla F^{\eta}(w),\bar w-z}+\frac{\lip_1(F^{\eta})}{2}\Big(\norm{\bar w-w}^{2}+\norm{z-w}^{2}\Big).
\]
Adding \eqref{eq:ProxBound1} and using $\Psi^\eta=F^\eta+R$ yields \eqref{eq:ProxBound2}.
\end{proof}

\section{Smoothing}
\label{app:smoothing}
%
Recall that $\setE$ is a real vector space of dimension $d$ with scalar product $\SP{\cdot}{\cdot}=\inner{\bB\cdot,\cdot}$, unit ball $\ball_d(\setE):=\{x\in\setE:\norm{x}\leq1\}$ and unit sphere $\sphere_{d-1}(\setE):=\{x\in\setE:\norm{x}=1\}$. Lebesgue measure on $\setE$ is taken in orthonormal coordinates, and we write $V_d$ for the volume of $\ball_d(\setE)$.

\subsection{Construction of structured directions}

For the gradient estimator, we need $m$ orthonormal directions, each uniformly distributed on $\sphere_{d-1}(\setE)$. We generate them in $\R^d$ and transport them to $\setE$. Let $e_1,\ldots,e_d$ be an orthonormal basis of $\setE$ and define the linear map $T_\scrE:\R^d\to\setE$, $T_\scrE(x):=\sum_{i=1}^dx_ie_i$. Since the basis is orthonormal,
\begin{equation}\label{eq:Tisometry}
\SP{T_\scrE x}{T_\scrE y}=\sum_{i,j=1}^dx_iy_j\SP{e_i}{e_j}=x^\top y\qquad\forall x,y\in\R^d ,
\end{equation}
so $T_\scrE$ is a linear isometry from $\R^d$ with the Euclidean scalar product onto $\setE$. The directions are obtained from a random matrix in the orthogonal group $O(d)=\{\mathbf Q\in\R^{d\times d}:\mathbf Q^\top\mathbf Q=\bI_d\}$, see Algorithm~\ref{alg:Sampling}.

\begin{algorithm}
\caption{Sampling procedure on $\sphere_{d-1}(\setE)$}
\label{alg:Sampling}
\begin{algorithmic}[1]
\Require Dimension $d$; number of directions $m$ with $1\leq m\leq d$; orthonormal basis $(e_{1},\ldots,e_{d})$ of $\setE$ with respect to $\SP{\cdot}{\cdot}$.
\State Sample a random matrix $\bA=[a_{ij}]\in\R^{d\times d}$ with $a_{ij}\stackrel{\rm iid}{\sim}\Normal(0,1)$.
\State Compute a QR decomposition $\bA=\mathbf{Q}\mathbf{R}$ with $\mathbf{R}$ upper triangular and $\mathbf{Q}\in O(d)$.
\State Sign correction: $\mathbf{Q}\leftarrow \mathbf{Q}\diag[\textnormal{sign}(R_{ii})]$. Then $\mathbf{Q}$ is uniformly distributed over $O(d)$ \cite{Mezzadri2007}.
\State Let $\bX=[x^{(1)},\ldots,x^{(m)}]\in\R^{d\times m}$ consist of the first $m$ columns of $\mathbf{Q}$.
\State Transport to $\setE$: $u^{(\ell)}=T_{\scrE}(x^{(\ell)})$ for $\ell=1,\ldots,m$.
\State \Return $\bU=(u^{(1)},\ldots,u^{(m)})$.
\end{algorithmic}
\end{algorithm}

\begin{lemma}\label{lem:frameproperties}
The directions generated by Algorithm~\ref{alg:Sampling} satisfy
\begin{equation}\label{eq:Uort}
\SP{u^{(\ell)}}{u^{(k)}}=\delta_{\ell k},\qquad1\leq\ell,k\leq m,
\end{equation}
and each $u^{(\ell)}$ is uniformly distributed on $\sphere_{d-1}(\setE)$. In particular, $u^{(\ell)}\stackrel{d}{=}-u^{(\ell)}$.
\end{lemma}

\begin{proof}
Since $\bX^\top\bX=\bI_m$, \eqref{eq:Tisometry} gives $\SP{u^{(\ell)}}{u^{(k)}}=\big(x^{(\ell)}\big)^\top x^{(k)}=\delta_{\ell k}$.
The $\ell$-th column of $\mathbf Q$ is $x^{(\ell)}=\mathbf Qe_\ell$, where $e_\ell$ denotes the $\ell$-th unit vector of $\R^d$. Since $\mathbf Q$ is Haar-distributed, \cite[Theorem~3.7]{mattila1999geometry} shows that the law of $\mathbf Qe_\ell$ is the uniform distribution on the Euclidean unit sphere of $\R^d$. By \eqref{eq:Tisometry}, $T_\scrE$ maps this sphere isometrically onto $\sphere_{d-1}(\setE)$, so $u^{(\ell)}=T_\scrE(x^{(\ell)})$ is uniformly distributed on $\sphere_{d-1}(\setE)$. The last claim follows since the uniform distribution is invariant under $u\mapsto-u$.
\end{proof}

In particular, the frames of Algorithm~\ref{alg:Sampling} satisfy Assumption~\ref{ass:directions}. In practice, it suffices to orthonormalize the first $m$ columns of $\bA$: the QR decomposition is computed column by column, so this yields the same $\bX$ at cost $O(dm^2)$ instead of $O(d^3)$.

\subsection{Properties of the spherical smoothing}

Let $\nu$ and $\sigma$ denote the uniform probability measures on $\ball_d(\setE)$ and $\sphere_{d-1}(\setE)$. In orthonormal coordinates, the surface area of the unit sphere is $dV_d$, so $dS=dV_d\,d\sigma$. For a Lipschitz function $h:\setE\to\R$ and $\eta>0$, we define
\begin{equation}\label{eq:smoothing}
h^\eta(x):=\int_{\ball_d(\setE)}h(x+\eta u)\,d\nu(u)=\frac1{\eta^dV_d}\int_{\ball(x,\eta)}h(y)\,dy .
\end{equation}
All results below only use the values of $h$ on $x+\eta\ball_d(\setE)$ for the points $x$ involved.

\begin{lemma}\label{lem:smoothbasic}
If $h$ is $L_h$-Lipschitz, then for all $x,y\in\setE$,
\begin{equation}\label{eq:Funcvalue}
\abs{h^\eta(x)-h^\eta(y)}\leq L_h\norm{x-y},\qquad
\abs{h^\eta(x)-h(x)}\leq L_h\eta .
\end{equation}
\end{lemma}

\begin{proof}
Integrate $\abs{h(x+\eta u)-h(y+\eta u)}\leq L_h\norm{x-y}$ and $\abs{h(x+\eta u)-h(x)}\leq L_h\eta\norm{u}\leq L_h\eta$ with respect to the probability measure $\nu$.
\end{proof}

\begin{proposition}\label{prop:smoothlemma}
Let $h$ be $L_h$-Lipschitz. Then $h^\eta$ is continuously differentiable and
\begin{equation}\label{eq:normalizedsmoothinggradient}
\nabla h^\eta(w)=\int_{\ball_d(\setE)}\nabla h(w+\eta u)\,d\nu(u)
=\frac d\eta\int_{\sphere_{d-1}(\setE)}h(w+\eta z)\,z\,d\sigma(z),
\end{equation}
where $\nabla h$, which exists almost everywhere by Rademacher's theorem, may be defined arbitrarily on the null set where $h$ is not differentiable. Equivalently, $\bB\nabla h^\eta(w)=\frac d\eta\int h(w+\eta z)\bB z\,d\sigma(z)$.
\end{proposition}

\begin{proof}
By \eqref{eq:Tisometry}, we may work in orthonormal coordinates, i.e., $\setE=\R^d$ with the Euclidean scalar product; the gradient with respect to $\SP{\cdot}{\cdot}$ then corresponds to the Euclidean gradient.

\emph{Step 1: first formula.} By Rademacher's theorem, $h$ is differentiable outside a null set $\scrN$, and $\norm{\nabla h}\leq L_h$ on $\setE\setminus\scrN$. Fix $w$ and $v\in\setE$. For almost every $u\in\ball_d$, we have $w+\eta u\notin\scrN$, and then
\[
\frac{h(w+\eta u+tv)-h(w+\eta u)}{t}\to\SP{\nabla h(w+\eta u)}{v}\qquad(t\downarrow0).
\]
The difference quotients are bounded by $L_h\norm{v}$, so dominated convergence gives
\[
\lim_{t\downarrow0}\frac{h^\eta(w+tv)-h^\eta(w)}{t}=\SP{G(w)}{v},\qquad G(w):=\int_{\ball_d}\nabla h(w+\eta u)\,d\nu(u).
\]
Thus $h^\eta$ has directional derivatives that are linear in $v$. Moreover, $G$ is continuous: since $G(w)=(\eta^dV_d)^{-1}\int\nabla h(y)\mathds 1_{\ball(w,\eta)}(y)\,dy$ and $\norm{\nabla h}\leq L_h$,
\[
\norm{G(w)-G(w')}\leq\frac{L_h}{\eta^dV_d}\,\abs{\ball(w,\eta)\,\triangle\,\ball(w',\eta)},
\]
which tends to zero as $w'\to w$ by dominated convergence. A function with continuous, linear directional derivatives is continuously differentiable, so $h^\eta\in\bC^1$ with $\nabla h^\eta=G$.

\emph{Step 2: sphere formula.} Let $\varphi(u):=h(w+\eta u)$, which is $\eta L_h$-Lipschitz with $\nabla\varphi(u)=\eta\nabla h(w+\eta u)$ almost everywhere. We show the divergence identity
\begin{equation}\label{eq:divLipschitz}
\int_{\ball_d}\nabla\varphi(u)\,du=\int_{\sphere_{d-1}}\varphi(z)\,z\,dS(z).
\end{equation}
For smooth $\varphi$, this is the divergence theorem applied to the vector fields $\varphi e_j$, $j=1,\ldots,d$. For Lipschitz $\varphi$, let $\varphi_\eps:=\varphi*\rho_\eps$ with a standard mollifier $\rho_\eps$. Then $\varphi_\eps\to\varphi$ uniformly, $\nabla\varphi_\eps=(\nabla\varphi)*\rho_\eps\to\nabla\varphi$ almost everywhere (at Lebesgue points of $\nabla\varphi$), and $\norm{\nabla\varphi_\eps}\leq\eta L_h$. Passing to the limit in \eqref{eq:divLipschitz} for $\varphi_\eps$, by uniform and dominated convergence, proves \eqref{eq:divLipschitz}. Dividing by $\eta V_d$ and using $dS=dV_d\,d\sigma$ gives the second identity in \eqref{eq:normalizedsmoothinggradient}.
\end{proof}

\begin{proposition}\label{prop:smoothgradlip}
Let $h$ be $L_h$-Lipschitz. Then $h^\eta\in\bC^{1,1}(\setE)$ with
\begin{equation}\label{eq:boundgradsmooth}
\norm{\bB\nabla h^\eta(x)-\bB\nabla h^\eta(y)}_*=\norm{\nabla h^\eta(x)-\nabla h^\eta(y)}\leq\frac{cL_h\sqrt d}{\eta}\norm{x-y},\qquad c=2 .
\end{equation}
\end{proposition}

\begin{proof}
We work in orthonormal coordinates. By Step~1 of the previous proof,
\[
\norm{\nabla h^\eta(x)-\nabla h^\eta(y)}\leq\frac{L_h}{\eta^dV_d}\,\abs{\ball(x,\eta)\,\triangle\,\ball(y,\eta)}
=\frac{L_h}{V_d}\,\abs{\ball_d\,\triangle\,(\ball_d+r e)},
\]
where $r:=\norm{x-y}/\eta$ and $e:=(y-x)/\norm{y-x}$. Every line parallel to $e$ meets $\ball_d$ in a segment of some length $\ell$ and $\ball_d+re$ in the same segment shifted by $r$; their symmetric difference has length $2\min\{\ell,r\}\leq2r$. Lines not meeting $\ball_d$ do not meet $\ball_d+re$ either. The lines meeting $\ball_d$ are parametrized by the orthogonal projection of $\ball_d$ onto $e^\perp$, a $(d-1)$-dimensional unit ball of volume $V_{d-1}$. By Fubini's theorem, $\abs{\ball_d\triangle(\ball_d+re)}\leq2rV_{d-1}$. Finally, $V_{d-1}/V_d=\Gamma(\frac d2+1)/\big(\sqrt\pi\,\Gamma(\frac{d+1}2)\big)<\sqrt{(d+2)/(2\pi)}\leq\sqrt d$ by Gautschi's inequality, which gives \eqref{eq:boundgradsmooth}.
\end{proof}
A bound of the same order, with a different constant, was obtained in \cite[Lemma~8]{yousefian2012stochastic}.
\begin{proof}[Proof of \cref{prop:Factsg}]
By \eqref{eq:1pdiff} and \eqref{eq:gradestimate},
\[
g_i^\eta(w,\bU)=\frac{d}{2m\eta}\sum_{\ell=1}^m\Delta_i(w,u^{(\ell)})\,\bB u^{(\ell)},\qquad \Delta_i(w,u):=f_i(w+\eta u)-f_i(w-\eta u).
\]
(i) By \cref{lem:frameproperties}, each $u^{(\ell)}$ is uniformly distributed on $\sphere_{d-1}(\setE)$, and this law is invariant under $u\mapsto-u$. Hence $\Ex[f_i(w-\eta u^{(\ell)})\bB u^{(\ell)}]=-\Ex[f_i(w+\eta u^{(\ell)})\bB u^{(\ell)}]$, and by \eqref{eq:normalizedsmoothinggradient} with $h=f_i$,
\[
\Ex[\Delta_i(w,u^{(\ell)})\bB u^{(\ell)}]=2\,\Ex[f_i(w+\eta u^{(\ell)})\bB u^{(\ell)}]=\frac{2\eta}d\bB\nabla f_i^\eta(w).
\]
Summing over $\ell=1,\ldots,m$ gives
\[
\Ex_{\bU}\big[g_i^\eta(w,\bU)\big]=\frac{d}{2m\eta}\cdot m\cdot\frac{2\eta}d\,\bB\nabla f_i^\eta(w)=\bB\nabla f_i^\eta(w).
\]
(ii) Since $\norm{\bB z}_*=\norm{z}$ and the directions are orthonormal by \eqref{eq:Uort},
\begin{equation}\label{eq:centralnorm}
\norm{g_i^\eta(w,\bU)}_*^2=\Big(\frac{d}{2m\eta}\Big)^2\sum_{\ell=1}^m\Delta_i(w,u^{(\ell)})^2 .
\end{equation}
Since $\abs{\Delta_i(w,u)}\leq L_i\norm{2\eta u}=2L_i\eta$, the right-hand side is at most $(d/(2m\eta))^2m\,4L_i^2\eta^2=d^2L_i^2/m$, which is the pathwise bound. For the bound in expectation, let $d\geq2$. The map $u\mapsto\Delta_i(w,u)$ is $2L_i\eta$-Lipschitz on $\sphere_{d-1}(\setE)$ and odd, so its mean under the uniform law vanishes. The Poincar\'e inequality on the unit sphere, whose spectral gap is $d-1$ (see, e.g., \cite{ledoux2001concentration}), therefore gives
\[
\Ex\,\Delta_i(w,u^{(\ell)})^2=\operatorname{Var}\Delta_i(w,u^{(\ell)})\leq\frac{(2L_i\eta)^2}{d-1}.
\]
(The Lipschitz constant bounds the norm of the tangential gradient almost everywhere, by Rademacher's theorem.) Inserting this into \eqref{eq:centralnorm},
\[
\Ex_{\bU}\norm{g_i^\eta(w,\bU)}_*^2\leq\frac{d^2}{4m^2\eta^2}\cdot m\cdot\frac{4L_i^2\eta^2}{d-1}=\frac{d^2L_i^2}{m(d-1)} .
\]
Finally, $d^2/(d-1)\leq2d$ for $d\geq2$, and for $d=1$ the pathwise bound gives $d^2L_i^2/m\leq2dL_i^2/m$.

(iii) Let $h(u):=\Delta_i(x,u)-\Delta_i(y,u)$. Then
\[
\abs{h(u)}\leq\abs{f_i(x+\eta u)-f_i(y+\eta u)}+\abs{f_i(x-\eta u)-f_i(y-\eta u)}\leq2L_i\norm{x-y}.
\]
By orthonormality,
\[
\norm{g_i^\eta(x,\bU)-g_i^\eta(y,\bU)}_*^2=\Big(\frac d{2m\eta}\Big)^2\sum_{\ell=1}^m h(u^{(\ell)})^2\leq\frac{d^2L_i^2}{m\eta^2}\norm{x-y}^2 .
\]
\end{proof}


\end{document}